\documentclass[11pt,a4paper]{article}

\usepackage[T1]{fontenc}
\usepackage[utf8]{inputenc}
\usepackage{lmodern}
\usepackage[margin=28mm]{geometry}
\usepackage{mathtools,amssymb,amsthm}
\usepackage{graphicx}
\usepackage{microtype}
\usepackage{needspace}
\usepackage[numbers,sort&compress]{natbib}
\usepackage[hidelinks,unicode]{hyperref}
\hypersetup{
  pdftitle={Gaussian entropic transport and trajectory reconstruction in Hilbert space},
  pdfauthor={Nikitas Georgakis and Victor M. Panaretos},
  pdfkeywords={entropic optimal transport, Gaussian measures, Hilbert space,
    correlated references, relative entropy, trajectory reconstruction}
}

\numberwithin{equation}{section}
\theoremstyle{plain}
\newtheorem{theorem}{Theorem}[section]
\newtheorem{lemma}[theorem]{Lemma}
\newtheorem{proposition}[theorem]{Proposition}
\newtheorem{corollary}[theorem]{Corollary}
\theoremstyle{definition}

\newtheorem{example}[theorem]{Example}
\newtheorem{remark}[theorem]{Remark}

\newcommand{\cL}{\mathcal L}
\newcommand{\cS}{\mathcal S}
\newcommand{\N}{\mathcal N}
\newcommand{\KL}{\operatorname{KL}}
\newcommand{\Tr}{\operatorname{Tr}}
\newcommand{\Ran}{\operatorname{Ran}}
\newcommand{\op}{\mathrm{op}}
\newcommand{\eps}{\varepsilon}
\newcommand{\dd}{\,\mathrm d}
\newcommand{\detTwo}{\operatorname{det}_{2}}
\newcommand{\wh}[1]{\widehat{#1}}
\DeclarePairedDelimiter{\norm}{\lVert}{\rVert}
\DeclarePairedDelimiter{\abs}{\lvert}{\rvert}

\makeatletter
\newcommand{\headingstyle}{\normalfont\bfseries
  \rightskip\@flushglue \hyphenpenalty\@M \exhyphenpenalty\@M}
\renewcommand{\section}{%
  \Needspace{8\baselineskip}%
  \@startsection{section}{1}{\z@}%
  {-3.5ex \@plus -1ex \@minus -.2ex}{2.3ex \@plus .2ex}%
  {\headingstyle\Large}}
\renewcommand{\subsection}{%
  \if@nobreak\else\Needspace{6\baselineskip}\fi
  \@startsection{subsection}{2}{\z@}%
  {-3.25ex \@plus -1ex \@minus -.2ex}{1.5ex \@plus .2ex}%
  {\headingstyle\large}}
\makeatother

\title{\fontsize{18.5}{22}\selectfont\bfseries Gaussian entropic transport and\\
  trajectory reconstruction in Hilbert space}
\author{
\begin{tabular}{cc}
Nikitas Georgakis & Victor M. Panaretos \\[3pt]
\small\href{mailto:nikitas.georgakis@epfl.ch}
{\texttt{nikitas.georgakis@epfl.ch}}
&
\small\href{mailto:victor.panaretos@epfl.ch}
{\texttt{victor.panaretos@epfl.ch}} \\[8pt]
\multicolumn{2}{c}{\normalsize Institut de Math\'ematiques} \\
\multicolumn{2}{c}{\normalsize \'Ecole Polytechnique F\'ed\'erale de Lausanne}
\end{tabular}
}
\date{}

\begin{document}
\maketitle

\begin{abstract}
We study how to elicit a joint law governing the evolution of a random function when only its marginal laws at finitely many times are prescribed. This is the functional analogue of trajectory reconstruction, where only snapshots of an evolution can be inferred from data and one wishes to construct a compatible probability model. In our setting, the prescribed marginals are centred Gaussian measures with injective covariance operators on an infinite-dimensional separable Hilbert space. For each pair of such marginals, we consider quadratic entropic optimal transport with a non-product reference law that encapsulates the form of temporal dependence to be favoured. Since Gaussian references with the prescribed marginals can be singular with respect to their product, we first characterise the class of Gaussian couplings of finite relative entropy with respect to such a reference and show that the unique minimiser among all couplings is Gaussian. Its correlation operator is an explicit trace-class perturbation of that of the reference. The formula extends to suitable exponential tilts of a Gaussian reference. Moreover, the optimal coupling can be recovered as a limit of solutions to successively refined finite-dimensional problems. On a finite tree, assembling optimal couplings along the edges yields a unique optimiser whenever the reference is Markov on that tree with the prescribed marginal at every vertex. For a temporal grid, in particular, mixing the conditional bridges of the reference process according to the optimal grid law induces a law on paths. This law solves the dynamic Schrödinger problem for the path reference tilted by the quadratic grid cost. A case study with a Hilbert-valued Ornstein–Uhlenbeck reference reveals how the observation grid shapes the dynamics inherited by the reconstruction.


\end{abstract}

\section{Introduction}\label{subsec:intro-reference-matters}

Let $X_t$ be the state of a process taking values in a real separable Hilbert space
$H$, such as $L^2(D)$ for a spatial field on $D$. Suppose that its marginal laws at
times $t_1,\ldots,t_m$ are given, whether inferred from unpaired observations or
prescribed by a scientific model. We consider the problem of modelling the
evolution of the process when no further information is available on its dependence
across times, save perhaps for reference dynamics that might serve as a guide. Such
a problem arises, for instance, when specimens are sectioned
at successive stages of development. Each specimen then affords us
but a single \emph{snapshot} of its evolution, taken at one of
finitely many predetermined design times, yet that snapshot
comprises an entire spatial profile
(see Section~\ref{subsec:motivating-applications} for further examples). With a
sample of specimens at each stage, one can study how the distribution of the
profile changes over time. One might equally well wish to know whether a specimen
exhibiting a large fluctuation in a particular region at one stage is likely to
exhibit a similar fluctuation there at the next. Since sectioning precludes
observing the same specimen twice, even an arbitrarily large sample at each stage
leaves this question open. Indeed, consider a quantity as simple as the weighted
sum of readings along one trajectory,
\[
\sum_{j=1}^m w_j\langle X_{t_j},h\rangle,
\]
where the weights $w_j$ are fixed and $h\in H$ may, for example, be chosen to
average the field over the region of interest. The marginals determine the mean of
this sum and the variance of every summand. To obtain the variance of the sum
itself, one also needs the covariances between readings taken at different times.
Our aim is to elicit a joint law for the functions themselves, from which the
dependence between readings can be derived for any choice of $h$. This is the
functional analogue of the trajectory reconstruction problem.

As a first step towards inducing dynamics, consider two observation times, with
prescribed laws $\mu$ and $\nu$. A model for the evolution, even a provisional one,
may suggest how the states at these times ought to depend on one another. Let $Q$
be a reference law on $H\times H$ expressing this dependence. We select a coupling
of $\mu$ and $\nu$ by quadratic entropic optimal transport,
\begin{equation}\label{eq:first-objective}
\mathcal W_Q^\eps(\mu,\nu)
=
\inf_{\pi\in\Pi(\mu,\nu)}
\left\{
\int_{H\times H}\norm{x-y}^2\,\dd\pi(x,y)
+2\eps\KL(\pi\|Q)
\right\},
\end{equation}
where $\Pi(\mu,\nu)$ denotes the set of all couplings and $\eps>0$. The squared
distance favours couplings under which the two states are close in mean square,
favouring regular paths. The relative entropy assigns a cost to departing from the
dependence specified by $Q$. In Euclidean space, with nondegenerate Gaussian
marginals, one may vary the reference throughout the nondegenerate Gaussian family
and still optimise over precisely the same couplings of finite cost. In particular,
the independent coupling $\mu\otimes\nu$ is always available. In this setting
Freulon, Georgakis and Panaretos \cite{Freulon2025} reduce the optimisation to a
matrix problem and obtain a closed-form solution.

In infinite dimensions, however, two Gaussian laws can be equivalent at every
finite spatial resolution and mutually singular on the full space. Which couplings
have finite cost then depends on the choice of reference, calling for an
\emph{intrinsically functional} treatment. Consider the stationary
Ornstein--Uhlenbeck process on an infinite-dimensional Hilbert space $H$,
\[
\mathrm dZ_t=-\alpha Z_t\,\mathrm dt+(2\alpha A)^{1/2}\mathrm dW_t,
\qquad Z_0\sim\N(0,A),\qquad \alpha>0,
\]
where $A$ is an injective trace-class covariance operator and $W$ is a cylindrical
Wiener process independent of $Z_0$. At lag $\delta>0$ the cross-covariance is
$rA$, so every eigenmode has correlation $r=e^{-\alpha\delta}$, irrespective of its
variance
(see~\eqref{eq:trajectory-sde-covariances}--\eqref{eq:trajectory-sde-cross-covariance}
and~\eqref{eq:trajectory-sde-invariant-covariance}). On the first $n$ eigenmodes,
the pairwise law $\gamma_{rI_n}$ and the product $\gamma_{0,n}$ of its marginals
are equivalent, with
\begin{equation}\label{eq:intro-ou-entropy}
\KL(\gamma_{rI_n}\|\gamma_{0,n})=-\frac n2\log(1-r^2)\rightarrow\infty.
\end{equation}

For a single pair of states, the products of the standardised scores are i.i.d.\ across eigenmodes. Their average converges almost surely to $r$ under the Ornstein--Uhlenbeck law and to zero under the product law. The two references thus have identical time marginals and mutually singular joint laws. Since finite relative entropy entails absolute continuity, they admit no common finite-cost coupling for any $\eps>0$.

The purpose of this article is to carry out the programme of eliciting genuinely
functional dynamics, beginning with pairs of Gaussian marginals and passing from
the solution of the pairwise problem to a law on trajectories. Our first
contribution (Section~\ref{sec:setting}) is an explicit, closed-form solution of
\eqref{eq:first-objective} for a Gaussian reference that may be singular with
respect to the marginal product. For a pair of marginals with injective covariances \(A\) and \(B\) and a Gaussian reference with these marginals whose correlation operator \(R\) is strictly contractive,
Theorem~\ref{thm:main} establishes that the unique minimiser over all couplings is
itself Gaussian, with cross-covariance $A^{1/2}V_\eps B^{1/2}$ and correlation
\[
V_\eps=\left[\left(W_\eps W_\eps^*+\tfrac14 I\right)^{1/2}+\tfrac12 I\right]^{-1}W_\eps,
\qquad W_\eps=R(I-R^*R)^{-1}+\eps^{-1}A^{1/2}B^{1/2}.
\]
As part of establishing this result, we show that a Gaussian coupling with
correlation $V$ has finite relative entropy precisely when $\norm{V}_{\op}<1$ and
$V-R$ is Hilbert--Schmidt, and that, at the optimum, $V_\eps-R$ is trace class.

Our second contribution concerns the inverse problem of inducing a prescribed
correlation (Section~\ref{sec:design}). We show that the pairwise formula extends
to reference laws $Q$ obtained by a normalisable exponential tilt of the Gaussian
coupling $\gamma_R$ with the prescribed marginals and normalised correlation $R$.
The integrable marginal log-potentials leave the optimiser unchanged, while a
bounded bilinear interaction $\langle x,Ty\rangle$ adds $A^{1/2}TB^{1/2}$ to
$W_\eps$. For a fixed Gaussian core $\gamma_R$ and given $\eps>0$, this gives a
necessary and sufficient condition for a target correlation to be attained by
varying $T$ (Proposition~\ref{prop:exact-design}). Even when the target coupling
has finite relative entropy and its correlation differs from $R$ by a trace-class
operator, the required interaction can be unbounded in directions of small marginal
variance (Example~\ref{ex:unreachable-target}).

Section~\ref{sec:finite-limit} shows how to approximate the Hilbert-space optimiser
by a convergent sequence of matrix calculations. We project the marginal and
reference covariances before computing the normalised correlation. The optimal
cross-covariances of the projected problems are shown to converge in trace norm,
and the optimal couplings are shown to converge in quadratic Wasserstein distance
to the Hilbert-space solution.

Finally, with the pairwise problem resolved, we provide a Markovian solution to the
problem of trajectory reconstruction: through choice of a compatible reference that
is Markov on a time grid, or more generally on a finite tree, we can explicitly
construct a unique joint optimiser through the optimal edge couplings
(Section~\ref{sec:multimarginal}). On a fixed grid, mixing the conditional bridges
of the reference process according to the optimal grid law then solves the dynamic
Schr\"odinger problem for the path reference tilted by the quadratic grid cost
(Section~\ref{sec:process}). In Section~\ref{sec:illustrations} we revisit the stationary Ornstein–Uhlenbeck example. The reconstruction inherits the Markov property precisely at the times at which the stationary marginal is prescribed. Bisecting an interval and refitting changes the joint law of its endpoints, yet at fixed regularisation the fitted path laws converge in total variation to the reference as the mesh tends to zero.

\subsection{Relation to prior work}

Explicit formulae for Gaussian entropic transport in Euclidean space were obtained
in \cite{JanatiEtAl2020,MallastoGerolinMinh2022}. The direct antecedent of our work
is Freulon, Georgakis and Panaretos \cite{Freulon2025}, who treat correlated
Gaussian references in Euclidean space. On Hilbert space, Minh
\cite[Theorems~1--3]{Minh2023} solves the product-reference problem, allowing also
for degenerate marginal covariances, and Yun \cite{Yun2026} gives a spectral
formulation. For injective covariances, taking the reference to be the marginal
product recovers Minh's formula \cite[Theorem~3, Eq.~(16)]{Minh2023} with
regularisation parameter $2\eps$ in his convention. The inverse problem has
finite-dimensional antecedents in the recovery of interaction parameters from
cross-covariances \cite{BojilovGalichon2016} and of graphical dependence from
Gaussian marginals \cite{NaepelsFreulonPanaretos2026}. Related operator methods
arise in Gaussian approximation, covariance completion and functional graphical
modelling \cite{PinskiEtAl2015,PavonFerrante2013,WaghmareMasakPanaretos2023}.
Haasler and collaborators \cite{HaaslerRinghChenKarlsson2021,HaaslerEtAl2021} study
tree-structured multimarginal transport problems.
Lavenant, Zhang, Kim and Schiebinger~\cite{LavenantEtAl2024} reconstruct
trajectories by fitting a path law to sampled marginals, penalising its relative
entropy with respect to Brownian motion. The fitted law is obtained by gluing the
entropic optimal couplings of its marginals at consecutive observation times into a
Markov chain and joining successive states by Brownian bridges.
Sections~\ref{sec:multimarginal} and~\ref{sec:process} carry out the analogous
construction on Hilbert space, for prescribed Gaussian marginals and correlated
Gaussian references with the same marginals, where the optimal couplings are
explicit. Our passage from couplings to
paths uses the entropy-disintegration principle of L\'eonard \cite[Proposition~1
and Eq.~(72)]{Leonard2014} within the infinite-dimensional Schr\"odinger framework
of F\"ollmer and Gantert \cite{FollmerGantert1997}. For Gaussian bridges and their
control formulations see
\cite{AkyildizDelMoralMiguez2026,BunneEtAl2023,ChenGeorgiouPavon2016}, and for
Gaussian conditioning and bridges in Hilbert space see
\cite{DiNunnoEtAl2023,GoldysMaslowski2008,OwhadiScovel2015}.

\subsection{Motivation}
\label{subsec:motivating-applications}

\begin{figure}[htbp]
\centering
\includegraphics[width=.94\linewidth]{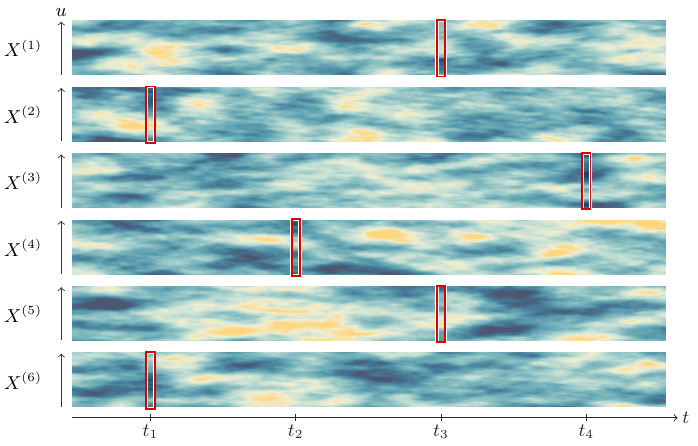}
\caption{Each strip depicts the evolution of a single individual.
Only the vertical profile $u\mapsto X^{(i)}_{t_j}(u)$ schematically outlined in
red is observed. We observe two individuals at $t_1$ and two at
$t_3$, yet no individual is observed twice.}
\label{fig:unpaired-profiles}
\end{figure}

In their study of cellular reprogramming,
Schiebinger et~al.~\cite{SchiebingerEtAl2019} used optimal transport to reconstruct
developmental trajectories from successive snapshots of a cell
population. This is an example of the context we are considering but with a finite-dimensional state space $H$. In the functional setting
(see, e.g.,~\cite{KimLeePark2020,PatileaSaidi2026}), a snapshot
of the population may itself comprise a sample of curves or fields.
In Figure~\ref{fig:unpaired-profiles}, the evolution we wish to
model unfolds horizontally along each strip. All we observe of
it is a single vertical section, yet this section is itself an
entire function of $u$, which we regard as a point in an
infinite-dimensional state space $H$. We draw on the studies below
to illustrate the kinds of questions that even exact knowledge
of the marginal laws would leave open.

\begin{itemize}
\item \emph{Embryonic development.}
Gene expression can be measured along the body axis of fixed
\emph{Drosophila} embryos~\cite{DubuisEtAl2013}. The question arises
whether an embryo exhibiting unusually high expression in a given
region at one stage tends to do so at the next.

\item \emph{Physical activity and ageing.}
Activity varies over the course of a day, and the daily profile
itself varies with age~\cite{XiaoEtAl2015}. We may ask how much
the change in morning activity between the ages of 60 and 70
varies from one individual to another.

\item \emph{Ground deformation.}
Satellite interferometry yields maps of ground
displacement~\cite{BortolottiEtAl2026}. Given the marginal laws
of the twelve monthly increments, one might wish to determine
the variance of the annual displacement averaged over a region
of interest.
\end{itemize}

\subsection{Background and notation}\label{subsec:notation}
On a real separable Hilbert space $E$, write $\langle\cdot,\cdot\rangle$
for the inner product and $\norm h=\langle h,h\rangle^{1/2}$ for its norm. Write
$\cL(E)$ for the space of bounded
linear operators. For $U\in\cL(E)$, the adjoint is characterized by
$\langle Uh,k\rangle=\langle h,U^*k\rangle$ for $h,k\in E$;
self-adjoint means $U=U^*$. Write $I$ for the identity,
$\ker U=\{h\in E:Uh=0\}$ and $\Ran U=U(E)$.
An operator $U\in\cL(E)$ is compact if every bounded sequence $(h_n)$
in $E$ has a subsequence $(h_{n_k})$ for which $(Uh_{n_k})$ converges in $E$.
For self-adjoint $U,V$, $U\geq V$ means
$\langle(U-V)h,h\rangle\geq0$ for every $h\in E$.
A self-adjoint $U$ is nonnegative if $U\geq0$, and positive if
$\langle Uh,h\rangle>0$ for every nonzero $h\in E$.
For $U\geq0$, $U^{1/2}$ denotes the unique nonnegative square root in $\cL(E)$.

Write $\cS_1(E),\cS_2(E)$ for the trace-class and Hilbert--Schmidt
ideals. On the corresponding spaces, the norms are
\[
\norm U_{\op}=\sup_{\norm h\leq1}\norm{Uh},\qquad
\norm U_{\cS_2}^2=\Tr(U^*U),\qquad
\norm U_{\cS_1}=\Tr\bigl((U^*U)^{1/2}\bigr).
\]
When $\norm U_{\op}<1$, we call $U$ a strict contraction. For $U\in\cS_1(E)$,
\[
\norm U_{\op}\leq\norm U_{\cS_2}\leq\norm U_{\cS_1}.
\]
If also $U\geq0$, then
\[
U^{1/2}\in\cS_2(E),\qquad
\norm{U^{1/2}}_{\cS_2}^2=\Tr U.
\]
For trace-class $U$ and any orthonormal basis $(e_k)$,
$\Tr U=\sum_k\langle Ue_k,e_k\rangle$; the Hilbert--Schmidt
inner product is $\langle U,V\rangle_{\cS_2}=\Tr(U^*V)$.

For a measure space $(\Omega,\mathcal A,\rho)$ and a Banach space $F$,
a strongly measurable function $f:\Omega\to F$ is Bochner integrable if
and only if
\[
\int_\Omega\norm{f(\omega)}_F\dd\rho(\omega)<\infty.
\]
Its integral is the limit in $F$ of the integrals of integrable simple
functions converging to $f$ in $L^1(\rho;F)$.

For $u,v\in E$, $(u\otimes v)h=\langle v,h\rangle u$.
A finite-second-moment law $\eta$ on $E$ has mean $m_\eta$ and covariance
\[
m_\eta=\int z\dd\eta(z),\qquad
\Gamma_\eta=\int(z-m_\eta)\otimes(z-m_\eta)\dd\eta(z).
\]
The latter Bochner integral is trace class because
$\norm{u\otimes u}_{\cS_1}=\norm u^2$.
Moreover,
\[
\Tr\Gamma_\eta=\int_E\norm{z-m_\eta}^2\dd\eta(z).
\]
For square-integrable $E$-valued random elements $X,Y$, write
$\operatorname{Cov}(X,Y)=\mathbb E[(X-\mathbb EX)\otimes(Y-\mathbb EY)]$ for the cross-covariance operator
and $\operatorname{Cov}(X)=\operatorname{Cov}(X,X)$ for the covariance operator.
We write $\N(m,\Gamma)$ for the Gaussian law with mean $m$ and covariance
$\Gamma$, where a covariance on $E$ is a nonnegative trace-class operator
on $E$; a covariance is positive exactly when it is injective. When $E$ is a product Hilbert space,
 it will always be equipped with the sum inner product and its associated norm. For Borel $q$, the pushforward
$q_\#\eta$ is the law of $q(X)$ when $X\sim\eta$. When a family of reference
measures is obtained by exponential
tilting of a common Gaussian measure, we shall refer to the latter
as the \emph{Gaussian core} of the family.

\section{Gaussian entropic transport with a correlated reference}
\label{sec:setting}

We now develop our first main result, in the form of Theorem~\ref{thm:main}, which gives the
optimal coupling for the two-marginal problem with a correlated reference. We begin
with formulating the main elements of the optimization problem and delineating the
domain on which it admits finite solutions (Sections
\ref{subsec:marginals-reference} and \ref{subsec:gaussian-tools}). The theorem
itself is stated in Section~\ref{subsec:explicit-optimizer}, and then
Sections~\ref{subsec:reference-change} and~\ref{subsec:structured-differentiability}
give its proof by reducing the minimization over couplings to a strictly
convex problem in the normalized correlation.

\subsection{Marginals, correlations and the reference class}
\label{subsec:marginals-reference}
Let $H$ be a real, separable and infinite-dimensional Hilbert space, which we think
of as the state space of some random function or process. For positive-definite
covariance operators $A,B$ on $H$ let
$\mu=\N(0,A)$, $\nu=\N(0,B)$ be the associated centred Gaussian measures. We write
$\Pi(\mu,\nu)$ for the set of all couplings of $(\mu,\nu)$, i.e.
Borel probability measures on $H\times H$ with marginals $\mu$ and $\nu$. Its
elements are centered, with finite second moments, and cross-covariance
\begin{equation}\label{eq:cross-covariance}
C_\pi=\int x\otimes y\dd\pi(x,y),\qquad
\norm{C_\pi}_{\cS_1}\leq\sqrt{\Tr A\,\Tr B}.
\end{equation}
Baker's factorization \cite{Baker1973} characterises the form of such a cross-covariance via the equivalence
\begin{equation}\label{eq:factorization}
\begin{pmatrix}A&C\\C^*&B\end{pmatrix}\geq0
\quad\Longleftrightarrow\quad
C=A^{1/2}VB^{1/2},\qquad \norm V_{\op}\leq1.
\end{equation}
In light of this, given $\pi\in\Pi(\mu,\nu)$, we write $V_\pi$ for the contraction
associated with $C_\pi$ by way of~\eqref{eq:factorization} and call it the
normalized correlation, or simply the correlation, of $\pi$.
The contraction is unique by injectivity and density of the square-root
ranges. Conversely, for any contraction $V\in\cL(H)$, we may define the following operators on $E=H\times H$
\begin{equation}\label{eq:blocks}
D=\operatorname{diag}(A,B),\qquad
\wh V=\begin{pmatrix}0&V\\V^*&0\end{pmatrix},\qquad P_V=I+\wh V,
\end{equation}
and set
\begin{equation}\label{eq:Gaussian-coupling}
\Sigma_V=D^{1/2}P_VD^{1/2},\qquad \gamma_V=\N(0,\Sigma_V).
\end{equation}
Then $\gamma_V\in\Pi(\mu,\nu)$ and $\gamma_0=\mu\otimes\nu$.
For a general coupling $\pi$, its Gaussianization
$\gamma_{V_\pi}$ has the same covariance and the same marginals $\mu,\nu$.

Fix $R\in\cL(H)$ with $\norm R_{\op}<1$.
Using~\eqref{eq:Gaussian-coupling} with $V=R$, we obtain a Gaussian
reference $\gamma_R$ on $E=H\times H$ with marginals $\mu$ and $\nu$.
We call a reference \emph{matched} when its marginals are the prescribed ones,
and call $\gamma_R$ the \emph{matched Gaussian core}. The strict contraction $R$ serves as its
normalized correlation, and may or may not be compact.

The associated block operator $P_R\in\cL(E)$ satisfies
$P_R\geq(1-\norm R_{\op})I$ and is therefore boundedly invertible.
The covariance $\Sigma_R$, however, is injective and trace class and
has no bounded inverse on the infinite-dimensional space $E$.
Accordingly, covariance operators are inverted below only on
finite-dimensional spaces. We call $1-\norm R_{\op}$ the \emph{normalized gap
of $R$}, and use the same term for any strict contraction.

For probability measures on the same measurable space, their Kullback--Leibler
divergence (or relative entropy) $\KL(\eta\|\zeta)$
is $\int\log(\mathrm d\eta/\mathrm d\zeta)\dd\eta\geq 0$ when $\eta\ll\zeta$, and
$+\infty$ otherwise.
We use the convention of interpreting all entropy identities in $[0,+\infty]$.
For $\eps>0$ we will study the objective and associated optimisation problem
\begin{align}
\mathcal E_{\eps,Q}(\pi)
&=\int\norm{x-y}^2\dd\pi+2\eps\KL(\pi\|Q),
\quad \pi\in\Pi(\mu,\nu),\label{eq:objective}\\
\mathcal W_Q^\eps(\mu,\nu)
&=\inf_{\pi\in\Pi(\mu,\nu)}\mathcal E_{\eps,Q}(\pi).
\label{eq:problem}
\end{align}

Now let $T\in\cL(H)$ and let $f,g$ be real Borel functions such that
\begin{equation}\label{eq:tilt-assumptions}
f\in L^1(\mu),\quad g\in L^1(\nu),\quad
0<Z=\int \exp\{f(x)+g(y)+\langle x,Ty\rangle\}\dd\gamma_R<\infty.
\end{equation}
Define a reference measure $Q$ by
\begin{equation}\label{eq:tilted-reference}
\frac{\dd Q}{\dd\gamma_R}(x,y)
=Z^{-1}\exp\{f(x)+g(y)+\langle x,Ty\rangle\}.
\end{equation}
We call the measures $Q$ obtained in this way \emph{the reference class},
the functions $f,g$ \emph{the potentials} and the operator $T$ \emph{the interaction}.

\begin{remark}[Reference versus Core]
We highlight that the reference
$Q$ may be non-Gaussian and may have different marginals -- only the core
$\gamma_R$ has to possess the prescribed marginals.
\end{remark}

\begin{remark}[Finiteness of $Z$] That $Z$ is finite is part of
the hypothesis~\eqref{eq:tilt-assumptions}. For a bounded $T$, one may choose
$f(x)=u(x)-\tau\norm x^2$, $g(y)=v(y)-\tau\norm y^2$, with $u,v$
bounded Borel and $\tau\geq\norm T_{\op}/2$. Then one obtains
$0<Z\leq \exp\{\sup u+\sup v\}<\infty$.
\end{remark}

Our analysis will make use of the normalized \emph{cross-precision map} defined via
\begin{equation}\label{eq:Phi}
\Phi(V)=(I-VV^*)^{-1}V=V(I-V^*V)^{-1},\qquad \norm V_{\op}<1.
\end{equation}
The upper-right block of $P_V^{-1}$ is $-\Phi(V)$, as will be shown
in~\eqref{eq:block-inverse}.
For tidiness, we define the following shorthand notations:
\begin{align}
K_T&=A^{1/2}TB^{1/2},&K&=K_I=A^{1/2}B^{1/2},\label{eq:operators}\\
N_\eps&=K+\eps\Phi(R)+\eps K_T,&
\kappa&=\log Z-\int f\dd\mu-\int g\dd\nu.
\label{eq:N-kappa}
\end{align}
Both $K$ and $K_T$ are trace class, with
\begin{equation}\label{eq:trace-bounds}
\norm K_{\cS_1}\leq\sqrt{\Tr A\,\Tr B},\qquad
\norm{K_T}_{\cS_1}\leq\norm T_{\op}\sqrt{\Tr A\,\Tr B}.
\end{equation}
Finally, in this notation, for $\pi\in\Pi(\mu,\nu)$, we have
\begin{align}
\int\norm{x-y}^2\dd\pi
&=\Tr A+\Tr B-2\Tr(K^*V_\pi),\label{eq:cost}\\
\int\langle x,Ty\rangle\dd\pi
&=\Tr(K_T^*V_\pi).\label{eq:bilinear-trace}
\end{align}
\subsection{The Gaussian finite-entropy domain}\label{subsec:gaussian-tools}
In order to delineate the effective domain of our objective \(\mathcal
E_{\eps,Q}(\pi)\) in \eqref{eq:objective}, we now characterise the Gaussian
couplings of finite relative entropy with respect
to the reference core $\gamma_R$ and express their entropy through the
Hilbert--Carleman determinant, defined as
\begin{equation}\label{eq:det2}
\detTwo(I+S)=\prod_j(1+\lambda_j(S))e^{-\lambda_j(S)},
\end{equation}
for a self-adjoint $S\in\cS_2(E)$ with $I+S\geq cI$ for some $c>0$, and nonzero eigenvalues $\lambda_j(S)$  counted with multiplicity.
When $S\in\cS_1(E)$,
$\detTwo(I+S)=\det(I+S)e^{-\Tr S}$; see \cite{Simon2005}.
For centered Gaussian laws, the Feldman--H\'ajek criterion and relative
entropy formula \cite{Bogachev1998,Minh2023} imply the following: if
$\Gamma_0$ is a positive covariance on $E$ and
$\Gamma_1=\Gamma_0^{1/2}\Theta\Gamma_0^{1/2}$, with
$\Theta=\Theta^*\in\cL(E)$ and $\Theta\geq cI$ for some $c>0$,
then $\N(0,\Gamma_1)\sim\N(0,\Gamma_0)$ exactly when
$\Theta-I\in\cS_2(E)$, and in that case
\begin{equation}\label{eq:Gaussian-entropy}
2\KL\bigl(\N(0,\Gamma_1)\|\N(0,\Gamma_0)\bigr)
=-\log\detTwo\Theta.
\end{equation}
In the following lemma, the bounded comparison operator is
\begin{equation}\label{eq:Theta}
\Theta_R(V)=P_R^{-1/2}P_VP_R^{-1/2}.
\end{equation}

\begin{lemma}[Finite-entropy Gaussian couplings]\label{lem:classification}
For every contraction $V\in\cL(H)$,
\begin{equation}\label{eq:classification}
\gamma_V\sim\gamma_R
\quad\Longleftrightarrow\quad
\norm{V}_{\op}<1\quad\text{and}\quad V-R\in\cS_2(H).
\end{equation}
In this class,
\begin{equation}\label{eq:core-entropy}
2\KL(\gamma_V\|\gamma_R)=-\log\detTwo\Theta_R(V).
\end{equation}
Outside this class, $\gamma_V\perp\gamma_R$ and
$\KL(\gamma_V\|\gamma_R)=+\infty$.
\end{lemma}

The complete proof is in Supplementary Appendix~\ref{app:classification}. Its key
points are as follows. For a strict contraction $V$,
$\Ran(\Sigma_V^{1/2})=\Ran(D^{1/2})$. When $\norm V_{\op}=1$,
equality of ranges would imply that $P_V^{1/2}$ is boundedly invertible,
yielding a contradiction. For a strict contraction $V$, the polar decomposition identifies the
relative covariance factor with a unitary conjugate of
$\Theta_R(V)$. The latter's deviation from the identity is Hilbert--Schmidt
precisely when $V-R$ is.

\subsection{The explicit optimizer}\label{subsec:explicit-optimizer}

To state our main result, define the map
$\Psi:\cL(H)\to\cL(H)$ by
\begin{equation}\label{eq:Psi}
\Psi(W)=
\left[\left(WW^*+\frac14I\right)^{1/2}
+\frac12I\right]^{-1}W.
\end{equation}
Note that the inverse appearing in this expression is well defined
and bounded for every $W\in\cL(H)$. The following theorem now provides a closed-form solution to
problem~\eqref{eq:problem}.

\begin{theorem}[Closed form for the reference class]
\label{thm:main}
Let $A,B$ be positive covariances on $H$ and let $R,T\in\cL(H)$ with
$\norm{R}_{\op}<1$.
Let $f,g:H\to\mathbb R$ be Borel functions satisfying
\eqref{eq:tilt-assumptions}, and let $Q$ be the
reference measure defined in~\eqref{eq:tilted-reference}. Then, for every $\eps>0$, problem~\eqref{eq:problem}
has a unique minimizer among all couplings of
$\mu$ and $\nu$. It is
\begin{equation}\label{eq:optimal-plan}
\pi_\eps=\N\!\left(0,
\begin{pmatrix}A&C_\eps\\C_\eps^*&B\end{pmatrix}\right),\qquad
C_\eps=A^{1/2}V_\eps B^{1/2},
\end{equation}
where
\begin{equation}\label{eq:closed-form}
V_\eps=
\left[
 \left(N_\eps N_\eps^*+\frac{\eps^2}{4}I\right)^{1/2}
 +\frac\eps2 I
\right]^{-1}N_\eps=\Psi(N_\eps/\eps).
\end{equation}
Moreover, $\norm{V_\eps}_{\op}<1$ and
$V_\eps-R\in\cS_1(H)\subset\cS_2(H)$.
The optimal coupling satisfies $\pi_\eps\sim Q\sim\gamma_R$ and
$\KL(\pi_\eps\|Q)<\infty$.
The minimum satisfies
\begin{align}\label{eq:minimum}
\mathcal W_Q^\eps(\mu,\nu)
={}&\Tr A+\Tr B-2\Tr C_\eps-\eps\log\detTwo\Theta_R(V_\eps)\nonumber\\
&+2\eps\bigl[\kappa-\Tr(K_T^*V_\eps)\bigr].
\end{align}
For fixed $R,T,\eps$, the optimizer is independent of $f,g$, subject
to~\eqref{eq:tilt-assumptions}.
\end{theorem}

\begin{remark}[Interpretation: Cross-precision and spectral shrinkage]
\label{rem:spectral-shrinkage}
The explicit solution admits a spectral shrinkage interpretation,
extending that of Yun~\cite{Yun2026} for the product reference.
To see this, recall the map
\[
\Phi(V)=V(I-V^*V)^{-1},\qquad \norm V_{\op}<1,
\]
which we call the \emph{normalised cross-precision map}, since
$-\Phi(V)$ is the top-right block of the inverse of the
normalised covariance operator $P_V$ in~\eqref{eq:blocks}.
Indeed, Lemma~\ref{lem:inverse} shows that the maps $\Phi$
and $\Psi$ are inverses of one another.

Write $\varphi(v)=v/(1-v^2)$, $-1<v<1$, for the scalar
counterpart of $\Phi$, and denote its inverse by
\begin{equation}\label{eq:trajectory-psi}
\psi(s)=\frac{s}{\sqrt{s^2+1/4}+1/2},
\qquad s\in\mathbb R.
\end{equation}
For any $W\in\cL(H)$ with polar decomposition $W=U|W|$, functional calculus gives
\[
\Psi(W)=U\psi(|W|).
\]
Since $0<\psi(s)<\min\{s,1\}$ for $s>0$, the map $\Psi$
preserves the polar factor $U$ of $W$ while shrinking the spectrum
of its modulus $|W|$ into $[0,1)$. When $W$ is compact, this amounts
to shrinking its singular values while retaining its left and
right singular vectors.

For the product reference, the operator subject to shrinkage
is simply $\eps^{-1}A^{1/2}B^{1/2}$, which is trace class.
For the general reference class~\eqref{eq:tilted-reference}, the operator being shrunk
is instead
\[
\frac{N_\eps}{\eps}
=\Phi(R)+K_T+\frac{K}{\eps}.
\]
Thus, in normalised cross-precision coordinates, the interaction
and the quadratic transport cost act additively, contributing
$K_T$ and $K/\eps$, respectively, to the reference value
$\Phi(R)$. Applying the universal shrinkage map $\Psi$ then
yields the optimal correlation $V_\eps$.

\end{remark}

\subsection{Change of reference and Gaussian reduction}
\label{sec:reduction}\label{subsec:reference-change}
To prove Theorem~\ref{thm:main}, we first express the objective relative
to the Gaussian core $\gamma_R$. We then compare each coupling with the
Gaussian coupling having the same covariance, reducing the minimization
to a problem in the normalized correlation $V$.

For the reference $Q$ of~\eqref{eq:tilted-reference}, the bilinear term is
controlled uniformly over $\pi\in\Pi(\mu,\nu)$:
\begin{equation}\label{eq:bilinear-integrability}
\int|\langle x,Ty\rangle|\dd\pi
\leq\norm T_{\op}\sqrt{\Tr A\,\Tr B}.
\end{equation}
Hence the logarithmic density in~\eqref{eq:tilted-reference} is
$\pi$-integrable, and the Radon--Nikodym chain rule gives (see Supplementary
Appendix~\ref{app:bilinear-reference-change} for the details)
\begin{equation}\label{eq:change-reference}
\KL(\pi\|Q)=\KL(\pi\|\gamma_R)
-\Tr(K_T^*V_\pi)+\kappa.
\end{equation}
Thus $Q$ and $\gamma_R$ have the same finite-entropy domain within
$\Pi(\mu,\nu)$. Note that equivalence
$Q\sim\gamma_R$ alone would not imply that conclusion.
In particular, $\KL(\gamma_R\|Q)<\infty$, so a finite-objective
competitor is available even when the product coupling is singular to
$\gamma_R$.

\begin{lemma}[Gaussian information projection]\label{lem:projection}
Let $E$ be a real separable Hilbert space, and let $\alpha$ be a
centered Borel probability measure on $E$ with finite second moment
and covariance $\Gamma_\alpha$. Set
$\alpha^{\mathrm G}=\N(0,\Gamma_\alpha)$.
For every centered Gaussian probability measure
$\beta=\N(0,\Gamma_\beta)$ on $E$ with positive covariance,
\begin{equation}\label{eq:projection}
\KL(\alpha\|\beta)
=
\KL(\alpha\|\alpha^{\mathrm G})
+
\KL(\alpha^{\mathrm G}\|\beta)
\end{equation}
holds in $[0,+\infty]$.
\end{lemma}

The proof is in Supplementary Appendix~\ref{app:projection}.

We now apply the lemma with $E=H\times H$, $\alpha=\pi$, $\beta=\gamma_R$
and $\alpha^{\mathrm G}=\gamma_{V_\pi}$. Gaussianization preserves both marginals
and both quadratic expectations in
\eqref{eq:cost}--\eqref{eq:bilinear-trace}. Let
\begin{equation}\label{eq:admissible}
\mathfrak V_R=\{V\in R+\cS_2(H):\norm V_{\op}<1\},
\end{equation}
which is an open convex subset of an affine Hilbert space, and define
\begin{equation}\label{eq:reduced-objective}
J_{\eps,R,T}(V)=\Tr A+\Tr B
-2\Tr((K+\eps K_T)^*V)-\eps\log\detTwo\Theta_R(V).
\end{equation}
If $V_\pi\notin\mathfrak V_R$, the objective is infinite. Otherwise,
\begin{equation}\label{eq:reduction}
\mathcal E_{\eps,Q}(\pi)
=J_{\eps,R,T}(V_\pi)+2\eps\kappa
+2\eps\KL(\pi\|\gamma_{V_\pi}),
\end{equation}
with the last term allowed to be infinite.
Thus a coupling $\pi$ has finite objective exactly when
$V_\pi\in\mathfrak V_R$ and $\KL(\pi\|\gamma_{V_\pi})<\infty$.
Consequently,
\begin{equation}\label{eq:reduced-infimum}
\mathcal W_Q^\eps(\mu,\nu)
=2\eps\kappa+\inf_{V\in\mathfrak V_R}J_{\eps,R,T}(V).
\end{equation}

\subsection{Operator minimization and proof of the closed form}
\label{sec:proof}\label{subsec:structured-differentiability}
To minimize the reduced objective in~\eqref{eq:reduced-infimum}, we
differentiate its entropy term with respect to $V$. This calculation
uses the off-diagonal blocks of the inverse
\begin{equation}\label{eq:block-inverse}
P_V^{-1}=\begin{pmatrix}
(I-VV^*)^{-1}&-\Phi(V)\\
-\Phi(V)^*&(I-V^*V)^{-1}
\end{pmatrix}.
\end{equation}

\begin{lemma}[Inversion and Schatten-norm continuity]\label{lem:inverse}
The normalised cross-precision map $\Phi$ is a bijection from the open unit ball of $\cL(H)$
onto $\cL(H)$, with inverse given by~\eqref{eq:Psi}.
For every bounded $W$,
\begin{equation}\label{eq:contraction-bound}
\norm{\Psi(W)}_{\op}
=\frac{\norm{W}_{\op}}
{\sqrt{\norm{W}_{\op}^2+1/4}+1/2}<1.
\end{equation}
For $p\in\{1,2\}$, if $W_1-W_0\in\cS_p(H)$, then
$\Psi(W_1)-\Psi(W_0)\in\cS_p(H)$ and
\begin{equation}\label{eq:HS-bound}
\norm{\Psi(W_1)-\Psi(W_0)}_{\cS_p}
\leq\norm{W_1-W_0}_{\cS_p}.
\end{equation}
The constant $1$ is sharp.
\end{lemma}

While the inversion formula follows directly from functional
calculus applied to $WW^*$, establishing the sharp Schatten-norm
bounds requires some more work, relying on an integral
representation of $\Psi$ in terms of resolvents. We give the
details in Supplementary Appendix~\ref{app:inverse}.
The same appendix develops the differential calculus of the
Hilbert--Carleman determinant
(Theorem~\ref{thm:det2-calculus}), on which the following
proposition rests.

\begin{proposition}[Differentiability and strict convexity of the reduced objective]
\label{prop:reduced-calculus}
The functional $J_{\eps,R,T}$ is twice continuously Fr\'echet
differentiable on $\mathfrak V_R$ in its affine Hilbert--Schmidt
structure. Its gradient and Hessian are
\[
\nabla J_{\eps,R,T}(V)
=2\bigl\{\eps[\Phi(V)-\Phi(R)-K_T]-K\bigr\},
\]
\[
D^2J_{\eps,R,T}(V)[\Xi_1,\Xi_2]
=\eps\Tr\!\left[P_V^{-1}\wh{\Xi_1}P_V^{-1}\wh{\Xi_2}\right],
\qquad \Xi_1,\Xi_2\in\cS_2(H).
\]
The expression for the gradient belongs to $\cS_2(H)$ regardless of whether
$\Phi(V)$ and $\Phi(R)$ separately do. The Hessian is strictly
positive in each nonzero direction. In particular, $J_{\eps,R,T}$
is strictly convex and its stationary points are characterized by
\begin{equation}\label{eq:stationarity}
\Phi(V)=\Phi(R)+K_T+K/\eps.
\end{equation}
\end{proposition}

\begin{proof}
The continuous affine map $V\mapsto\Theta_R(V)-I$ takes
$\mathfrak V_R$ into the open set of self-adjoint
Hilbert--Schmidt operators $S$ for which $I+S$ is bounded
below by a strictly positive multiple of the identity.
On this set, the map $S\mapsto\log\detTwo(I+S)$ is twice
continuously Fr\'echet differentiable by
Theorem~\ref{thm:det2-calculus} in the Supplement. An application of the chain
rule thus yields
\begin{align}\label{eq:first-variation-block}
DJ_{\eps,R,T}(V)[\Xi]
={}&-2\Tr((K+\eps K_T)^*\Xi)\nonumber\\
&-\eps\Tr[(P_V^{-1}-P_R^{-1})\wh\Xi].
\end{align}
Notice that the difference of the two inverses is indeed
Hilbert--Schmidt, by virtue of the resolvent identity
\[
P_V^{-1}-P_R^{-1}
=-P_V^{-1}(\wh V-\wh R)P_R^{-1}.
\]
Since $\wh\Xi$ has vanishing diagonal blocks, only the
off-diagonal blocks in~\eqref{eq:block-inverse} contribute
to the trace, yielding the asserted gradient and hence
the stationarity condition~\eqref{eq:stationarity}.

Differentiating the bounded inverse once more gives the
stated Hessian. In particular, along any segment $V_t=V+t\Xi$
joining two distinct elements of $\mathfrak V_R$, we have
\begin{equation}\label{eq:hessian}
\frac{\mathrm d^2}{\mathrm dt^2}J_{\eps,R,T}(V_t)
=\eps\norm{P_{V_t}^{-1/2}\wh\Xi P_{V_t}^{-1/2}}_{\cS_2}^2>0,
\end{equation}
since $\norm{V_t}_{\op}\leq\max\{\norm V_{\op},
\norm{V+\Xi}_{\op}\}<1$ ensures a common positive
normalised gap along the entire segment.
This establishes strict convexity.
\end{proof}

We can now put the pieces together to prove the main statement:

\begin{proof}[Proof of Theorem~\ref{thm:main}]
To identify the candidate in~\eqref{eq:closed-form}, substitute
$N_\eps/\eps=\Phi(R)+K_T+K/\eps$ from~\eqref{eq:N-kappa} into the
definition~\eqref{eq:Psi} of $\Psi$. This gives the two equivalent
expressions for $V_\eps$.
Lemma~\ref{lem:inverse} gives $\norm{V_\eps}_{\op}<1$.
Moreover, $N_\eps/\eps-\Phi(R)=K_T+K/\eps\in\cS_1(H)$ and
$\Psi(\Phi(R))=R$, so~\eqref{eq:HS-bound} with $p=1$ gives
\[
V_\eps-R=\Psi(N_\eps/\eps)-\Psi(\Phi(R))\in\cS_1(H)
\subset\cS_2(H).
\]
Thus $V_\eps\in\mathfrak V_R$.
Lemma~\ref{lem:classification} gives
$\gamma_{V_\eps}\sim\gamma_R$ and finite Gaussian relative
entropy;~\eqref{eq:change-reference} then gives
$\KL(\gamma_{V_\eps}\|Q)<\infty$. By the inverse relation in Lemma~\ref{lem:inverse},
\[
\Phi(V_{\eps})=\Phi(R)+K_T+K/\eps.
\]
Proposition~\ref{prop:reduced-calculus} therefore yields
$DJ_{\eps,R,T}(V_{\eps})=0$.
By the strict convexity established in Proposition~\ref{prop:reduced-calculus},
$V_{\eps}$ is the unique minimizer of $J_{\eps,R,T}$ on $\mathfrak V_R$.

For a coupling $\pi$ with finite objective,
\eqref{eq:reduction} implies $V_\pi\in\mathfrak V_R$ and gives
\[
\begin{aligned}
\mathcal E_{\eps,Q}(\pi)
&=J_{\eps,R,T}(V_\pi)+2\eps\kappa
+2\eps\KL(\pi\|\gamma_{V_\pi})\\
&\geq J_{\eps,R,T}(V_{\eps})+2\eps\kappa\\
&=\mathcal E_{\eps,Q}(\gamma_{V_{\eps}}).
\end{aligned}
\]
Equality implies $V_\pi=V_{\eps}$ by strict convexity and then
$\KL(\pi\|\gamma_{V_{\eps}})=0$. Thus $\pi=\gamma_{V_{\eps}}$.
Couplings with infinite objective cannot improve the finite value of
this candidate. We have therefore proved existence, Gaussianity,
and uniqueness among all couplings, not only Gaussian ones.
Evaluation of~\eqref{eq:reduced-objective} at $V_{\eps}$ gives
\eqref{eq:minimum}. Finally, $V_{\eps}$ involves only $A,B,R,T$ and
$\eps$, so the optimizer is independent of $f,g$ and $Z$ under the
stated integrability and normalization assumptions.
\end{proof}

\subsection{An entropic Pythagorean identity}\label{subsec:entropy-gap}

Having identified the optimal coupling explicitly, we may
ask how much is lost by adopting any other coupling of the
prescribed marginals. It turns out that the excess objective
admits a particularly simple expression in terms of relative
entropy. As a by-product, we will see that every reference
in our class admits a canonical Gaussian representative
with the prescribed marginals, yielding the same optimal
coupling for every $\eps>0$.

To this end, it is convenient to reparametrise and rescale
the objective, setting
\begin{equation}\label{eq:approx-scaled-objective}
\widehat{\mathcal E}_{t,Q}(\pi)
=\KL(\pi\|Q)+\frac t2\int\norm{x-y}^2\dd\pi,\qquad t\geq0.
\end{equation}
For $t=1/\eps>0$, this coincides with
$\mathcal E_{\eps,Q}/(2\eps)$, while at $t=0$ we recover
the problem of determining the entropy projection of $Q$
onto $\Pi(\mu,\nu)$, in the sense of \cite{Csiszar1975}.

\begin{proposition}[Projection identity]\label{prop:approx-gap}
For every $t\geq0$, put
\[
V^{(t)}=\Psi\bigl(\Phi(R)+K_T+tK\bigr),
\qquad \pi^{(t)}=\gamma_{V^{(t)}}.
\]
Then $V^{(t)}\in\mathfrak V_R$, and for every $\pi\in\Pi(\mu,\nu)$,
\begin{equation}\label{eq:approx-exact-gap}
\widehat{\mathcal E}_{t,Q}(\pi)
=\widehat{\mathcal E}_{t,Q}(\pi^{(t)})+\KL(\pi\|\pi^{(t)})
\end{equation}
as an identity in $[0,+\infty]$.
In particular, at $t=0$, we obtain the unique entropy projection
\begin{equation}\label{eq:approx-infinite-projection}
V^{(0)}=\Psi\bigl(\Phi(R)+K_T\bigr),\qquad
\operatorname*{arg\,min}_{\pi\in\Pi(\mu,\nu)}
\KL(\pi\|Q)=\{\pi^{(0)}\}.
\end{equation}
For $t=1/\eps$, \eqref{eq:N-kappa} and~\eqref{eq:closed-form}
give $\pi^{(1/\eps)}=\pi_\eps$, and~\eqref{eq:approx-exact-gap},
upon multiplication by $2\eps$, reads
\[
\mathcal E_{\eps,Q}(\pi)
=\mathcal E_{\eps,Q}(\pi_\eps)
+2\eps\KL(\pi\|\pi_\eps).
\]
\end{proposition}

The proof is given in Supplementary
Appendix~\ref{app:projection-identity}.

Thus the relative entropy of a competing coupling with
respect to the optimiser measures, up to the factor $2\eps$,
precisely its departure from optimality. The special case
$t=0$ has a further implication for the choice of reference,
which we explore next.

\subsection{Marginal reweighting and Gaussian representatives}
\label{sec:consequences}

By the projection identity~\eqref{eq:approx-exact-gap} at $t=0$,
replacing $Q$ by its Gaussian entropy projection $\pi^{(0)}$
changes the objective by a constant on $\Pi(\mu,\nu)$.
In the reference design problem of Section~\ref{sec:design},
however, our starting point will be the interaction $T$ itself.
It is therefore useful to be able to construct a Gaussian
representative directly from any such interaction. To this end,
we exploit the freedom afforded by the marginal constraints.

\begin{lemma}[Marginal-reweighting invariance]\label{lem:marginal}
Let $Q_0$ be any probability measure on $H\times H$, and let
$a,b:H\to(0,\infty)$ be Borel functions such that
\[
Z_0:=\int a(x)b(y)\dd Q_0(x,y)<\infty,
\qquad
\log a\in L^1(\mu),\quad \log b\in L^1(\nu).
\]
For $Q_1=Z_0^{-1}a(x)b(y)Q_0$, every $\pi\in\Pi(\mu,\nu)$ satisfies
\begin{equation}\label{eq:marginal-invariance}
\KL(\pi\|Q_1)=\KL(\pi\|Q_0)
-\int\log a\dd\mu-\int\log b\dd\nu+\log Z_0.
\end{equation}
Within $\Pi(\mu,\nu)$, the two references have the same finite-entropy
domain and give rise to the same minimisers of~\eqref{eq:problem},
whenever these exist.
\end{lemma}

The proof is given in Supplementary Appendix~\ref{app:reference-change}.

Applied with $Q_0=\gamma_R$, $a=e^f$ and $b=e^g$, the lemma shows
that, in the absence of an interaction ($T=0$), the reference $Q$
yields the same optimiser as its Gaussian core, even when $Q$
itself is non-Gaussian. For example,
$f(x)=-c\langle h,x\rangle^4$, $g=0$, with $c>0$ and $h\ne0$,
produces a normalisable non-Gaussian reference, since the projected
first marginal has density proportional to
$\exp[-ct^4-t^2/(2\langle h,Ah\rangle)]$.

For a fixed bounded interaction $T$, all admissible choices of the
marginal potentials give the same optimiser. We use this freedom to
construct a Gaussian reference $\rho_T$ with the same optimiser as $Q$.
Fix $\tau\geq\norm T_{\op}/2$ and set
\begin{equation}\label{eq:gaussian-representative}
\begin{aligned}
Z_T&:=\int
\exp\{-\tau(\norm x^2+\norm y^2)+\langle x,Ty\rangle\}
 \dd\gamma_R(x,y),\\
\rho_T(\mathrm d x,\mathrm d y)&:=Z_T^{-1}
 \exp\{-\tau(\norm x^2+\norm y^2)+\langle x,Ty\rangle\}
 \gamma_R(\mathrm d x,\mathrm d y).
\end{aligned}
\end{equation}
The choice of $\tau$ ensures that $0<Z_T\leq1$, and $\rho_T$
is a centred Gaussian probability measure (proof in Supplementary
Appendix~\ref{app:bilinear-reference-change}).

The original reference satisfies
\[
\frac{\dd Q}{\dd\rho_T}(x,y)
=\frac{Z_T}{Z}
 \exp\{f(x)+\tau\norm x^2\}
 \exp\{g(y)+\tau\norm y^2\}.
\]
Both marginal logarithms are integrable under the prescribed
marginals. Lemma~\ref{lem:marginal} consequently gives,
for every $\pi\in\Pi(\mu,\nu)$,
\[
\begin{aligned}
\mathcal E_{\eps,Q}(\pi)
&=\mathcal E_{\eps,\rho_T}(\pi)\\
&\quad+2\eps\Bigl[\log(Z/Z_T)-\int f\dd\mu-\int g\dd\nu
-\tau(\Tr A+\Tr B)\Bigr].
\end{aligned}
\]
Unlike $\pi^{(0)}$, the quadratic tilt $\rho_T$ need not possess
the prescribed marginals. Its construction nevertheless provides
a normalisable Gaussian reference for every bounded interaction $T$.

Supplementary Appendix~\ref{app:cost-projection}
gives an alternative proof of existence and uniqueness by entropy projection.

\section[The inverse problem: designing a reference for prescribed correlations]
  {The inverse problem: designing a reference
   for prescribed\\ correlations}
\label{sec:design}

We now turn to the \emph{inverse} problem: having determined the optimal
correlation for a given interaction, we ask which correlations can
be induced by varying the bounded interaction $T$, while keeping
the Gaussian core $\gamma_R$ fixed.

A first obstruction is already apparent from our earlier results.
By Lemma~\ref{lem:classification}, $\KL(\gamma_V\|\gamma_R)<\infty$
exactly when $\norm V_{\op}<1$ and $V-R\in\cS_2(H)$.
For the optimiser, however, Theorem~\ref{thm:main} gives the
stronger conclusion that $V_\eps-R\in\cS_1(H)$.
For instance, when $R=0$, the strict contraction
$V=\operatorname{diag}((2n)^{-1})$ lies in
$\cS_2(H)\setminus\cS_1(H)$, so that $\gamma_V$ has finite
entropy relative to $\gamma_0$, yet no bounded interaction
with that core realises its correlation.

So it is natural to ask: is a trace-class perturbation sufficient for exact realisation?
And to what extent can finite-rank interactions approximate
those finite-entropy targets that lie beyond reach?

\subsection{Exact realization by bounded interactions}

Fix $A,B,R$ and $\eps>0$ as in Section~\ref{sec:setting}, and
consider the reference class~\eqref{eq:tilted-reference}, allowing
both the potentials and the interaction to depend on $\eps$.
For a target correlation $V_\star\in\cL(H)$ with
$\norm{V_\star}_{\op}<1$, define the residual
\begin{equation}\label{eq:design-residual}
\Delta_\star
=\Phi(V_\star)-\Phi(R)-\frac{K}{\eps}.
\end{equation}
In view of the stationarity equation~\eqref{eq:stationarity},
the question of exact realisability thus reduces to whether
$\Delta_\star$ admits a factorisation of the form
$A^{1/2}TB^{1/2}$ for some bounded $T$.

The same factorisation principle that allowed us to
characterise admissible cross-covariances
in~\eqref{eq:factorization} will now allow us to characterise
realisable perturbations of the normalised cross-precision (as in the classical factorisation results of
Douglas~\cite{Douglas1966} and Baker~\cite{Baker1973}):

\begin{proposition}[Exact realizability]\label{prop:exact-design}
For a strict contraction $V_\star$, the following are equivalent:
\begin{enumerate}
\renewcommand{\labelenumi}{(\roman{enumi})}
\item There exist $T\in\cL(H)$ and Borel potentials $f,g$ satisfying
\eqref{eq:tilt-assumptions} such that $\gamma_{V_\star}$ is the unique
minimizer of~\eqref{eq:problem} with the reference $Q$ of~\eqref{eq:tilted-reference}.
\item There exists $T\in\cL(H)$ such that
\begin{equation}\label{eq:design-factorization}
\Delta_\star=A^{1/2}TB^{1/2}.
\end{equation}
\item There exists $c\in[0,\infty)$ such that, for all $h,k\in H$,
\begin{equation}\label{eq:design-weighted-bound}
\abs{\langle h,\Delta_\star k\rangle}
\leq c\norm{A^{1/2}h}\,\norm{B^{1/2}k}.
\end{equation}
\end{enumerate}
When these conditions hold, the interaction $T$ is unique and its
operator norm is the smallest constant $c$ for which
\eqref{eq:design-weighted-bound} holds. In particular,
$V_\star\in\mathfrak V_R$. A normalizable reference realizing the target
is the Gaussian representative $\rho_T$
in~\eqref{eq:gaussian-representative}.
\end{proposition}
\begin{proof}
Theorem~\ref{thm:main} and~\eqref{eq:stationarity} prove that
(i) implies (ii) and uniqueness of the correlation coordinate in
\eqref{eq:factorization} identifies the given target with the optimizer's
correlation. If (ii) holds, then
\[
\abs{\langle h,\Delta_\star k\rangle}
=\abs{\langle A^{1/2}h,TB^{1/2}k\rangle}
\leq\norm{T}_{\op}\norm{A^{1/2}h}\norm{B^{1/2}k},
\]
so (iii) follows.

In the opposite direction, we will show that (iii) implies (ii), which in turn implies (i). Assuming (iii), on
$\Ran(A^{1/2})\times\Ran(B^{1/2})$, define the bilinear form
\[
b(A^{1/2}h,B^{1/2}k)=\langle h,\Delta_\star k\rangle.
\]
This is well-defined by injectivity. The two ranges are dense
because their defining operators are self-adjoint and injective.
The bound~\eqref{eq:design-weighted-bound} therefore gives a unique continuous
extension of $b$ to $H\times H$, with
$\abs{b(u,v)}\leq c\norm{u}\norm{v}$. For each $v$, the Riesz
representation theorem gives a unique vector $Tv$ satisfying
$b(u,v)=\langle u,Tv\rangle$ for all $u$. Bilinearity and uniqueness
make $T$ linear, and the bound gives $\norm{T}_{\op}\leq c$.
Testing on $u=A^{1/2}h$, $v=B^{1/2}k$ proves
\eqref{eq:design-factorization}, and hence (ii). If two bounded operators
have this factorization, their bilinear forms agree on the product of
the dense ranges and consequently on $H\times H$, i.e. they are equal.
The two directions of the bound also show that its optimal constant is
$\norm{T}_{\op}$.

Finally, given (ii), choose $\tau=\norm{T}_{\op}/2$ and take the reference
$\rho_T$ of~\eqref{eq:gaussian-representative}.
Its normalization and the integrability of the marginal potentials
follow by construction. Theorem~\ref{thm:main} now applies and
its optimizer has correlation
\[
\Psi\!\left(\Phi(R)+\frac K\eps+A^{1/2}TB^{1/2}\right)
=\Psi(\Phi(V_\star))=V_\star.
\]
The theorem gives
$V_\star\in\mathfrak V_R$ and finiteness of the objective, completing
(ii)$\Rightarrow$(i).
\end{proof}

Note that, for a fixed core and $\eps$, uniqueness pertains to the bilinear
interaction alone. Indeed, by Lemma~\ref{lem:marginal}, we may add
arbitrary bounded Borel functions to the two potentials
in~\eqref{eq:gaussian-representative} and, after updating the normalising
constant, obtain a reference with the same optimiser.
Whether a target is realisable at all, however, is independent of
$\eps$. Since $K/\eps=A^{1/2}(\eps^{-1}I)B^{1/2}$, a change from
$\eps$ to $\eps'$ can always be accommodated in
\eqref{eq:design-factorization} by replacing $T$ with
$T+(\eps^{-1}-(\eps')^{-1})I$.

It is natural, then, to ask: when might realisability fail? In finite dimensions, with
positive definite $A,B$, one simply takes
$T=A^{-1/2}\Delta_\star B^{-1/2}$. In infinite dimensions, the
weighted bound~\eqref{eq:design-weighted-bound} distills
the difficulty of prescribing correlations in directions of
small marginal variance. To see this, take $B=A$ and $R=rI$ with $0<r<1$. For $T=0$, the
optimal correlation is diagonal in any orthonormal eigenbasis $(e_k)$
of $A$, with $Ae_k=a_ke_k$. Suppose we wish to set the correlation
in direction $e_j$ to $w\in(-1,1)$ while preserving every other entry.
Recalling the scalar cross-precision map $\varphi$ from
Remark~\ref{rem:spectral-shrinkage}, we obtain from
\eqref{eq:design-factorization} the required interaction
\[
T_j=\theta_j(e_j\otimes e_j),\qquad
\theta_j=\frac{\varphi(w)-\varphi(r)}{a_j}-\frac1\eps.
\]
We may thus prescribe the correlation in any one mode.
For fixed $w\ne r$ and $\eps>0$, however,
$\norm{T_j}_{\op}=|\theta_j|\to\infty$ as $a_j\to0$.

One might hope that prescribing correlations in infinitely
many modes simultaneously would still be possible, provided
the desired changes were summable. The following example
shows otherwise.

\begin{example}\label{ex:unreachable-target}
Let $H=\ell^2$, take $R=0$, and put
\[
A=B=\operatorname{diag}(n^{-2})_{n\geq1},\qquad
V_\star=\operatorname{diag}\!\left(\frac{1}{2n^{3/2}}\right)_{n\geq1}.
\]
Then $\norm{V_\star}_{\op}=1/2$ and $V_\star\in\cS_1\subset\cS_2$.
The entropy formula in Lemma~\ref{lem:classification} gives
\[
\KL(\gamma_{V_\star}\|\gamma_0)
=-\frac12\sum_{j\ge1}\log\!\left(1-\frac{1}{4j^3}\right)
\leq\frac16\sum_{j\ge1}j^{-3}<\infty,
\]
where $-\log(1-x)\leq4x/3$ for $0\leq x\leq1/4$.
Here $K=A$ and the residual~\eqref{eq:design-residual} is itself
trace class. Yet, if $A^{1/2}TB^{1/2}=\Delta_\star$, the matrix
elements of $T$ in the standard basis must satisfy
\[
\frac{\langle e_i,Te_j\rangle}{ij}
=\langle e_i,\Delta_\star e_j\rangle.
\]
All off-diagonal entries vanish, while the diagonal entries satisfy
\begin{equation}\label{eq:unbounded-designed-interaction}
\langle e_n,Te_n\rangle
=\frac{\sqrt n}{2(1-1/(4n^3))}-\frac1\eps
\rightarrow+\infty.
\end{equation}
Thus, although both $V_\star-R$ and $\Delta_\star$ are trace class,
the prescribed correlations decay too slowly relative to the
marginal variances to be induced by a bounded interaction.
\end{example}

That we have kept the Gaussian core fixed is essential here.
If we are free to choose it, every strictly contractive target
is realisable, even with $T=0$. Indeed, by Lemma~\ref{lem:inverse},
the map $R\mapsto\Psi(\Phi(R)+K/\eps)$ is a bijection of the open
unit ball of $\cL(H)$ onto itself. Hence choosing the matched core
$\gamma_{R'}$ with $R'=\Psi(\Phi(V_\star)-K/\eps)$ makes
$\gamma_{V_\star}$ the unique optimiser of~\eqref{eq:problem}.

\subsection{Approximate realisability by finite-rank interactions}
\label{subsec:finite-rank-design}

Returning to a fixed Gaussian core, how closely can we approximate
a target that eludes exact realisation? The idea is to enforce
the factorisation~\eqref{eq:design-factorization} on successively
larger blocks of the residual in the marginal eigenbases.
This will allow us to approximate any target of finite relative
entropy, with the behaviour of the interaction norms revealing
whether exact realisation was possible in the first place.

Let $(e_i^A)_{i\geq1}$ and $(e_j^B)_{j\geq1}$ be orthonormal eigenbases,
with $Ae_i^A=a_i e_i^A$ and $Be_j^B=b_j e_j^B$, where $a_i,b_j>0$.
Write $p_n^A,p_n^B$ for the projections onto the respective first $n$
vectors.

For a target correlation $V_\star\in\mathfrak V_R$, consider
the compression of the residual~\eqref{eq:design-residual} to
the first $n$ modes of each marginal,
\begin{equation}\label{eq:design-compressions}
\Delta_n=p_n^A\Delta_\star p_n^B,\qquad
\delta_{ij}=\langle e_i^A,\Delta_\star e_j^B\rangle.
\end{equation}
On this finite-dimensional block, we may freely invert the
marginal covariance square roots. Extending the resulting
interaction by zero gives
\begin{equation}\label{eq:finite-rank-interaction}
T_n z=\sum_{i,j\leq n}
\frac{\delta_{ij}}{\sqrt{a_i b_j}}\langle e_j^B,z\rangle e_i^A,
\qquad z\in H.
\end{equation}
By construction, $T_n$ is bounded, of rank at most $n$, and
satisfies $A^{1/2}T_nB^{1/2}=\Delta_n$.
Taking $\tau=\norm{T_n}_{\op}/2$ in~\eqref{eq:gaussian-representative}
yields an admissible Gaussian reference $\rho_{T_n}$ for which
Theorem~\ref{thm:main} gives the unique optimal coupling
$\gamma_{V_n}$, with
\begin{equation}\label{eq:designed-optimizers}
V_n=\Psi\!\left(\Phi(R)+\frac K\eps+\Delta_n\right).
\end{equation}

We can now state:
\begin{proposition}[Approximate realisability and interaction norms]
\label{prop:approximate-design}
For every $V_\star\in\mathfrak V_R$, the optimal correlations
$V_n$ in~\eqref{eq:designed-optimizers} satisfy
\begin{align}
\norm{V_n-V_\star}_{\cS_2}
&\leq\norm{\Delta_n-\Delta_\star}_{\cS_2}
\rightarrow0,\label{eq:design-correlation-error}\\
\norm{A^{1/2}(V_n-V_\star)B^{1/2}}_{\cS_1}
&\leq(\Tr A\Tr B)^{1/2}
\norm{\Delta_n-\Delta_\star}_{\cS_2}
\rightarrow0.\label{eq:design-covariance-error}
\end{align}
Moreover, $V_\star$ is exactly realisable in the sense of
Proposition~\ref{prop:exact-design} if and only if
$\sup_n\norm{T_n}_{\op}<\infty$.
In that case, $\norm{T_n}_{\op}\uparrow\norm{T}_{\op}$
for the unique exact interaction $T$.
Otherwise, $\norm{T_n}_{\op}\uparrow+\infty$.
\end{proposition}

The proof is given in Supplementary Appendix~\ref{app:design}.
Notice that it is only the residual $\Delta_\star$ that is
truncated. The reference correlation $R$ is left intact, so the
construction applies equally to noncompact $R$.

Revisiting Example~\ref{ex:unreachable-target}, let $t_j$ denote the
coefficient in~\eqref{eq:unbounded-designed-interaction}. The interaction
in~\eqref{eq:finite-rank-interaction} is then
$T_N=\operatorname{diag}(t_1,\ldots,t_N,0,\ldots)$.
By~\eqref{eq:designed-optimizers}, the fitted correlation agrees with
$V_\star$ in the first $N$ modes and equals $\psi(1/(\eps j^2))$ in
each mode $j>N$. At fixed $\eps$, \eqref{eq:unbounded-designed-interaction}
gives $t_j=\sqrt j/2-1/\eps+O(j^{-5/2})$, so that
\[
\norm{T_N}_{\op}=\max_{1\le j\le N}|t_j|\sim\frac{\sqrt N}{2}.
\]
Thus the correlations converge in Hilbert--Schmidt norm
by~\eqref{eq:design-correlation-error} and the cross-covariances
in trace norm by~\eqref{eq:design-covariance-error}, even as
the interaction required to match the first $N$ modes grows
without bound.

\section[Computing the optimal coupling by finite-dimensional approximation]
  {Computing the optimal coupling
   by finite-dimensional\\ approximation}
\label{sec:finite-limit}

While we have now seen why the entropic transport problem calls
for a genuinely infinite-dimensional treatment, we still need to reduce to finite
dimensions if we are to solve it in practice: an explicit operator formula does
not, of itself, constitute a
computational solution. This Section analyses how we
should discretise the problem, and in what sense we can hope to
recover the solution of Theorem~\ref{thm:main} upon refinement, avoiding
pathologies related to the intrinsically infinite-dimensional nature of the
problem. The Ornstein--Uhlenbeck example of
Section~\ref{subsec:intro-reference-matters} gives us good reason to proceed with
caution. Recall from~\eqref{eq:intro-ou-entropy} that the relative entropy
of the projected pair law with respect to the product of its marginals
is finite at every resolution, yet grows linearly with the number of
modes retained.
There is a further subtlety in \emph{what} one projects, since projection
and normalisation of the cross-covariance need not commute.

We show that if we project the Gaussian core together with its marginals
and \emph{only then} normalise the cross-covariance, a succession of matrix
calculations recovers the optimal coupling in quadratic Wasserstein
distance, \emph{irrespective of the choice of orthonormal basis}.

\subsection{Projecting the transport problem}
\label{subsec:finite-projected-problem}
\label{def:finite-dimensional-projections}\label{def:projected-data-lifts}

Fix an orthonormal basis $(e_j)_{j\geq1}$ of $H$. For each $n\geq1$, let
\begin{equation}\label{eq:limit-embeddings}
H_n:=\operatorname{span}\{e_1,\ldots,e_n\},\qquad
i_n:H_n\hookrightarrow H,\qquad p_n:=i_ni_n^*.
\end{equation}
Here $i_n$ is the inclusion, $i_n^*i_n=I_{H_n}$, and
$p_nx=\sum_{j=1}^n\langle x,e_j\rangle e_j\to x$ for every $x\in H$.
Write $\boldsymbol i_n(u,v)=(i_nu,i_nv)$ for the inclusion of $H_n\times H_n$
into $H\times H$. The zero extension of an operator $U_n$ on $H_n$ is
$\widetilde U_n=i_nU_ni_n^*$, with $\boldsymbol i_n$ used on the product
space. The lift of a law $\eta$ on $H_n\times H_n$ is
$\widetilde\eta=(\boldsymbol i_n)_\#\eta$. The projected marginals and Gaussian core are given by
\begin{equation}\label{eq:limit-data}
\begin{aligned}
A_n&:=i_n^*Ai_n,
&\mu_n&:=(i_n^*)_\#\mu=\N(0,A_n),\\
B_n&:=i_n^*Bi_n,
&\nu_n&:=(i_n^*)_\#\nu=\N(0,B_n),\\
\Sigma_{R,n}&:=\boldsymbol i_n^*\Sigma_R\boldsymbol i_n,
&\gamma_R^{(n)}&:=(\boldsymbol i_n^*)_\#\gamma_R
=\N(0,\Sigma_{R,n}).
\end{aligned}
\end{equation}
All three matrices are positive definite by restriction of the
corresponding quadratic forms. We compress the interaction to $H_n$
and normalise the projected cross-covariance, setting
\begin{equation}\label{eq:limit-correlation}
\begin{aligned}
T^{(n)}&:=i_n^*Ti_n,\\
R_n&:=A_n^{-1/2}i_n^*A^{1/2}RB^{1/2}i_nB_n^{-1/2}.
\end{aligned}
\end{equation}
The Schur complement gives $\norm{R_n}_{\op}<1$. In general,
$R_n$ need not coincide with $i_n^*Ri_n$.

\begin{example}[Projection and normalisation]\label{ex:one-coordinate-projection}
On a two-dimensional block, take both marginal covariances to be $sD$,
where $s>0$, $D=S^2$ and $S=\bigl(\begin{smallmatrix}2&1\\1&2\end{smallmatrix}\bigr)$.
Let $R_\circ=\operatorname{diag}(0,1/2)$ be the reference correlation.
On the first coordinate the marginal variances are $5s$ and the
cross-covariance is $s(SR_\circ S)_{11}=s/2$. Thus~\eqref{eq:limit-correlation}
gives $(s/2)/(5s)=1/10$, whereas direct compression gives $(R_\circ)_{11}=0$.
We revisit this block after Theorem~\ref{thm:finite-limit} to bound
the error in the covariance of two linear measurements.
\end{example}

To accommodate a possibly non-Gaussian $Q$, we make the change of
reference~\eqref{eq:change-reference} \emph{before} projecting. Thus,
\begin{equation}\label{eq:limit-core-functional}
\begin{aligned}
\mathcal F_{\eps,T}(\pi)
&:=\int_{H\times H}
\bigl(\norm{x-y}^2-2\eps\langle x,Ty\rangle\bigr)\dd\pi
+2\eps\KL(\pi\|\gamma_R),\\
\mathcal E_{\eps,Q}(\pi)
&=\mathcal F_{\eps,T}(\pi)+2\eps\kappa,
\qquad \pi\in\Pi(\mu,\nu).
\end{aligned}
\end{equation}
The constant $2\eps\kappa$ leaves the minimiser unchanged. We therefore
project the reduced objective $\mathcal F_{\eps,T}$, setting
\begin{equation}\label{eq:finite-objective}
\begin{aligned}
\mathcal F_{\eps,T}^{(n)}(\eta)
&:=\int_{H_n\times H_n}
\bigl(\norm{u-v}^2-2\eps\langle u,T^{(n)}v\rangle\bigr)\dd\eta
+2\eps\KL(\eta\|\gamma_R^{(n)}),\\
w_{\eps,n}&:=\inf_{\eta\in\Pi(\mu_n,\nu_n)}
\mathcal F_{\eps,T}^{(n)}(\eta).
\end{aligned}
\end{equation}
The marginal second moments ensure that all cost integrals are finite.
For $T=0$ we recover the usual quadratic entropic transport problems
with Gaussian references.

\subsection{Solving the projected problem}
\label{subsec:finite-solution}

At each resolution we now obtain a matrix problem of the form studied
in~\cite{Freulon2025}. The analogue of $N_\eps$ in~\eqref{eq:N-kappa} is
\begin{equation}\label{eq:finite-N}
N_{\eps,n}:=A_n^{1/2}B_n^{1/2}
+\eps\Phi(R_n)
+\eps A_n^{1/2}T^{(n)}B_n^{1/2}.
\end{equation}

\begin{proposition}[Finite-dimensional optimiser]
\label{prop:finite-dimensional-solution}
For each $n\geq1$ and $\eps>0$, the unique minimiser
of~\eqref{eq:finite-objective} is
\[
\pi_{\eps,n}=\N(0,\Sigma_{\eps,n}),\qquad
\Sigma_{\eps,n}:=
\begin{pmatrix}
A_n&C_{\eps,n}\\ C_{\eps,n}^*&B_n
\end{pmatrix},
\qquad C_{\eps,n}:=A_n^{1/2}V_{\eps,n}B_n^{1/2},
\]
where
\begin{equation}\label{eq:finite-closed-form}
V_{\eps,n}:=
\left[
\left(N_{\eps,n}N_{\eps,n}^*+\frac{\eps^2}{4}I_{H_n}\right)^{1/2}
+\frac\eps2 I_{H_n}
\right]^{-1}N_{\eps,n}
=\Psi(N_{\eps,n}/\eps).
\end{equation}
In particular, $\norm{V_{\eps,n}}_{\op}<1$ and $w_{\eps,n}\in\mathbb R$.
\end{proposition}

\begin{proof}
In normalised coordinates, the matrix reduction and primal
optimisation in \cite{Freulon2025} simplify considerably.
The Gaussian reduction of Section~\ref{sec:reduction} on $H_n$ gives,
up to an additive constant, the strictly convex objective
\[
V\longmapsto-2\Tr(N_{\eps,n}^*V)-\eps\log\det P_V.
\]
Its stationarity equation is $\eps\Phi(V)=N_{\eps,n}$.
By~\eqref{eq:Psi} this yields the strict contraction
in~\eqref{eq:finite-closed-form}, even when $N_{\eps,n}$ is singular.
Gaussianisation and strict convexity give uniqueness among all couplings.
\end{proof}

\subsection{Convergence to the infinite-dimensional solution}
\label{subsec:finite-formula-limit}

At any finite resolution $n$, $\gamma_R^{(n)}\sim\mu_n\otimes\nu_n$.
We show directly that the optimisers and the reduced minimum values
converge even when $\gamma_R\perp\mu\otimes\nu$. For Borel laws $\eta,\zeta$ with
finite second moments on a Hilbert space
$E$, write
$\mathsf W_{2,E}(\eta,\zeta)^2
=\inf_{\pi\in\Pi(\eta,\zeta)}
\int_{E\times E}\norm{x-y}_E^2\dd\pi(x,y)$.
For related stability results see~\cite{GhosalNutzBernton2022}.

\begin{theorem}[Convergence of the optimisers and minimum values]
\label{thm:finite-limit}
Under the hypotheses of Theorem~\ref{thm:main}, for any orthonormal
basis of $H$ and each fixed $\eps>0$, we have
$\norm{R_n}_{\op}\leq\norm R_{\op}<1$ and
$\sup_n\norm{V_{\eps,n}}_{\op}<1$. With the above zero extensions
and lifts,
\begin{equation}\label{eq:computation-convergence}
\begin{aligned}
\widetilde V_{\eps,n}&\rightarrow V_\eps
 &&\text{strongly, together with adjoints},\\
\widetilde C_{\eps,n}&\rightarrow C_\eps
 &&\text{in }\cS_1(H),\\
\widetilde\Sigma_{\eps,n}&\rightarrow \Sigma_{V_\eps}
 &&\text{in }\cS_1(H\times H),\\
\mathsf W_{2,H\times H}(\widetilde\pi_{\eps,n},\pi_\eps)
&\rightarrow0.
\end{aligned}
\end{equation}
Moreover,
\begin{equation}\label{eq:finite-limit-values}
w_{\eps,n}\rightarrow\mathcal F_{\eps,T}(\pi_\eps)
=\mathcal W_Q^\eps(\mu,\nu)-2\eps\kappa.
\end{equation}
When $T=0$, the values $w_{\eps,n}$ are nondecreasing.
\end{theorem}

\begin{proof}
Lemma~\ref{lem:finite-data-convergence} and
Proposition~\ref{prop:finite-formula-convergence} in Supplementary
Appendix~\ref{app:basis-convergence} give both uniform bounds and the
first, second and fourth limits in~\eqref{eq:computation-convergence}.
The third follows blockwise from trace-norm convergence of the marginal
covariances and the cross-covariances.

To compare the minimum values, we first lift $\pi_{\eps,n}$ and
$\gamma_R^{(n)}$ to $H\times H$. This leaves their relative entropy
unchanged. By Proposition~\ref{prop:finite-formula-convergence}, the
lifted laws converge in $\mathsf W_{2,H\times H}$ to $\pi_\eps$ and
$\gamma_R$, respectively. Joint lower semicontinuity of relative entropy
under weak convergence
\cite[Lemma~1.3]{Nutz2022}, together with convergence of the quadratic
and bilinear cost integrals, gives
\[
\mathcal F_{\eps,T}(\pi_\eps)\leq\liminf_n w_{\eps,n}.
\]
For the reverse bound we project $\pi_\eps$ onto $H_n\times H_n$,
obtaining the competitor $\eta_n=(\boldsymbol i_n^*)_\#\pi_\eps$.
Since $\gamma_R^{(n)}$ is the image of $\gamma_R$ under the same
projection, the data processing inequality gives
$\KL(\eta_n\|\gamma_R^{(n)})\leq\KL(\pi_\eps\|\gamma_R)$.
Dominated convergence applies to the cost integral, since the projected
integrand is bounded in absolute value by
\[
(2+\eps\norm T_{\op})(\norm x^2+\norm y^2).
\]
Finite-dimensional optimality therefore yields
\[
\limsup_n w_{\eps,n}
\leq\limsup_n\mathcal F_{\eps,T}^{(n)}(\eta_n)
\leq\mathcal F_{\eps,T}(\pi_\eps).
\]
This proves~\eqref{eq:finite-limit-values}. When $T=0$, projecting
$\pi_{\eps,n+1}$ onto $H_n\times H_n$ can increase neither the squared
cost nor the relative entropy. Hence $w_{\eps,n}\leq w_{\eps,n+1}$.
\end{proof}

\begin{remark}[On the modes of convergence]
The cross-covariances converge in trace norm, yet the correlations need
not even converge in operator norm. For $R=rI_H$ as in
Section~\ref{subsec:intro-reference-matters}, $V_\eps-rI_H$ is compact
by Theorem~\ref{thm:main}. Since each $\widetilde V_{\eps,n}$ has finite
rank, $\norm{\widetilde V_{\eps,n}-V_\eps}_{\op}\geq |r|$ for every $n$. Moreover,
whatever the reference, $\widetilde\pi_{\eps,n}$ and
$\pi_\eps$ are mutually singular for every $n$, despite convergence in
$\mathsf W_2$. Indeed, the former gives $H_n\times H_n$ probability one
and the latter probability zero, since $\mu$ has a nondegenerate
Gaussian coordinate in every nonzero direction $h\in H_n^\perp$.
\end{remark}

\emph{Example~\ref{ex:one-coordinate-projection} (continued).}
On $H=\bigoplus_{j\ge1}\mathbb R^2$, repeat the two-dimensional
block at scales $s_j=2^{-j}$,
with $A=B=\bigoplus_j s_jD$, $R=\bigoplus_j R_\circ$, $T=0$ and $\eps=1$.
Order the basis as $e_{1,1},e_{1,2},e_{2,1},e_{2,2},\ldots$ and set
$h=\sum_{j\ge1}\sqrt{s_j}\,e_{j,1}$. Write $q$ and $q_n$ for the
covariances of $\langle x,h\rangle$ and $\langle y,h\rangle$ under
$\pi_\eps$ and $\widetilde\pi_{\eps,n}$, respectively.
Theorem~\ref{thm:finite-limit} gives $q_n\to q$. The first
$m=\lfloor n/2\rfloor$ complete blocks contribute equally to both
covariances. For the remaining blocks, the estimates in Supplementary
Appendix~\ref{app:two-mode-calculation} yield
\[
  |q_n-q|<5\sum_{j>m}4^{-j}=\tfrac53\,4^{-m},\qquad n\ge1.
\]
Thus, for this ordering of the basis, each additional pair of
coordinates reduces the error bound by a factor of four.

\section[From pairwise to multimarginal transport on chains and trees]
  {From pairwise to multimarginal
   transport on chains and\\ trees}
\label{sec:multimarginal}\label{sec:functional-trajectories}

Our original motivation in Section~\ref{subsec:intro-reference-matters} came from
the problem of inducing a joint law for $\{X_{t_1},\ldots,X_{t_m}\}$ on $H^m$,
given marginal laws at $\{t_1,\ldots,t_m\}$. We now leverage our solution to the
problem for $m=2$ in order to extend from couplings (two marginals) to
\emph{tuplings} (multimarginals).
Our analysis builds on a gluing heuristic: if there were just three observation times ($m=3$) the
two optimal couplings for consecutive pairs $(t_1,t_2)$ and $(t_2,t_3)$ could be
coupled at the shared time $t_2$ to provide a joint distribution for the triple
$(X_{t_1},X_{t_2},X_{t_3})$. This is one of many choices, of course, but arguably
an attractive one due to its simplicity in light of our explicit pairwise solution.
The purpose of this section is to show that by suitable choice of reference, this
gluing will in fact be optimal.

In particular we will show that when the reference is Markov and has the prescribed marginals: (1)
relative entropy singles out the joint law that makes the first and
last states conditionally independent given the middle one, and (2) this law
is optimal among \emph{all} joint laws with these three marginals. Indeed, we give
the argument for an arbitrary finite tree, of which a chain (finite time grid) with
$m$ vertices is a special case.

\subsection{Markov assembly of the edge couplings}
\label{subsec:tree-setting}\label{subsec:trajectory-markov}
\label{subsec:tree-assembly}\label{subsec:finite-trees}

Fix a finite tree $\mathcal T=(\mathcal V,\mathcal E)$ with at
least two vertices and $\eps>0$. At each vertex $v$ prescribe
$\mu_v=\N(0,A_v)$, where $A_v$ is a positive covariance on the real
separable Hilbert space $H$. For each edge $e=\{u,v\}$ choose an
ordering $(u,v)$ and a correlation $R_{uv}\in\cL(H)$ with
$\norm{R_{uv}}_{\op}<1$. Put $R_{vu}=R_{uv}^*$ and take as reference
\begin{equation}\label{eq:tree-reference-edge}
q_{uv}=\N\!\left(0,
\begin{pmatrix}
A_u&A_u^{1/2}R_{uv}A_v^{1/2}\\
A_v^{1/2}R_{uv}^*A_u^{1/2}&A_v
\end{pmatrix}\right).
\end{equation}
We call edge laws \emph{compatible} if those incident to any one vertex
agree on its corresponding marginal. The laws~\eqref{eq:tree-reference-edge} are
compatible by construction. On each edge we solve
\begin{equation}\label{eq:trajectory-local-problem}
\{\pi_{\eps,uv}\}
=\operatorname*{arg\,min}_{\pi\in\Pi(\mu_u,\mu_v)}
  \mathcal E_{\eps,q_{uv}}(\pi),
\end{equation}
with the objective in~\eqref{eq:objective}. By Theorem~\ref{thm:main}
with $T=0$ and $f=g=0$, the unique optimiser is given by
\begin{equation}\label{eq:tree-optimal-edge}
\begin{aligned}
V_{\eps,uv}&=\Psi\!\left(\Phi(R_{uv})
                    +\eps^{-1}A_u^{1/2}A_v^{1/2}\right),\\
C_{\eps,uv}&=A_u^{1/2}V_{\eps,uv}A_v^{1/2},\qquad
\pi_{\eps,uv}=\N\!\left(0,\begin{pmatrix}
A_u&C_{\eps,uv}\\ C_{\eps,uv}^*&A_v
\end{pmatrix}\right).
\end{aligned}
\end{equation}
In particular, $\norm{V_{\eps,uv}}_{\op}<1$,
$V_{\eps,uv}-R_{uv}\in\cS_1(H)\subset\cS_2(H)$, and
$\pi_{\eps,uv}\sim q_{uv}$ with finite relative entropy.
Reversing the order of the endpoints simply interchanges the coordinates
of the optimiser, so $V_{\eps,vu}=V_{\eps,uv}^*$.

To go from one vertex to the next along an oriented edge $u\to v$,
we need the conditional law of $X_v$ given $X_u$. In finite dimensions
the regression map is $C_{\eps,uv}^*A_u^{-1}$. In infinite dimensions
$A_u^{-1}$ is unbounded, and $X_u\sim\mu_u$ lies outside its domain
almost surely. We can nevertheless regress on finitely many scores of
$X_u$ and pass to the limit.

Choose an orthonormal eigenbasis $(e_{u,k})$ of $A_u$ with eigenvalues
$a_{u,k}>0$ and set
\begin{equation}\label{eq:trajectory-conditional-mean}
m_{\eps,v|u}^{[N]}(x)
=\sum_{k=1}^{N}\frac{\langle x,e_{u,k}\rangle}{\sqrt{a_{u,k}}}
 A_v^{1/2}V_{\eps,uv}^*e_{u,k}
\end{equation}
and
\begin{equation}\label{eq:trajectory-innovation-covariance}
S_{\eps,v|u}=A_v^{1/2}(I-V_{\eps,uv}^*V_{\eps,uv})A_v^{1/2}.
\end{equation}
Since $V_{\eps,uv}$ is a strict contraction, $S_{\eps,v|u}$ is a
positive covariance.

\begin{lemma}[Conditional Gaussian transitions]\label{lem:trajectory-conditioning}
The regressions~\eqref{eq:trajectory-conditional-mean} converge in
$L^2(\mu_u;H)$ to a limit admitting a Borel representative $m_{\eps,v|u}$.
For any such representative, a version of the conditional law of $X_v$
given $X_u=x$ under $\pi_{\eps,uv}$ is
\begin{equation}\label{eq:trajectory-transition-kernel}
\mathsf K_{\eps,v|u}(x,\cdot)=\N\bigl(m_{\eps,v|u}(x),S_{\eps,v|u}\bigr).
\end{equation}
\end{lemma}

Thus, to sample $(X_u,X_v)$ from $\pi_{\eps,uv}$, we draw $X_u\sim\mu_u$
and $\eta\sim\N(0,S_{\eps,v|u})$ independently and put
$X_v=m_{\eps,v|u}(X_u)+\eta$.
The proof is in Supplementary Appendix~\ref{app:conditioning}.
For Gaussian conditioning on Hilbert space in general,
see~\cite[Theorem~3.3]{OwhadiScovel2015}.

The following construction assembles compatible pairs into a joint
law. We shall use it for the references, the optimal couplings and
the edge marginals of an arbitrary competitor. As for the vertex spaces
$E_v$, these need only be standard Borel.

Let $(p_e)_{e\in\mathcal E}$ be compatible edge laws with vertex
marginals $\mu_v$. Write $p_{uv}$ for the law on $E_u\times E_v$ and
$p_{vu}$ for its coordinate swap. For each orientation $u\to v$,
disintegrate
$p_{uv}(\mathrm d x_u,\mathrm d x_v)
=\mu_u(\mathrm d x_u)k_{v|u}(x_u,\mathrm d x_v)$.
Choose a root $r$, orient all edges away from $r$ and form the law
on $\prod_v E_v$ given by
\[
\operatorname{Tree}((p_e)_{e\in\mathcal E})(\mathrm d x)
=\mu_r(\mathrm d x_r)\prod_{u\to v}k_{v|u}(x_u,\mathrm d x_v).
\]
We call a law \emph{tree-Markov} if it admits such a factorisation
for some root. On a path rooted at an endpoint this is the usual
Markov property.

\begin{lemma}[Tree-Markov assembly]\label{lem:tree-assembly-integrated}
The law $\operatorname{Tree}((p_e)_{e\in\mathcal E})$ is independent of
the root and of the versions of the conditional kernels. It is the
unique tree-Markov law with edge marginals $(p_e)_{e\in\mathcal E}$.
For Gaussian edge laws on $H^2$ it is jointly Gaussian, even if the
edge laws are degenerate.
\end{lemma}

We call this iterated Markov combination the \emph{tree-Markov assembly}
of the edge laws, or simply the \emph{Markov assembly} on a path. See
\cite[Lemma~1 and Eqs.~(1)--(2)]{ZhuStrawnDunson2016} for Markov
combination on decomposable graphs. The proof is in Supplementary
Appendix~\ref{app:tree-assembly}. Rooting at $v$ shows that, given
$X_v$, the branches separated by removal of $v$ are independent.
For $p_{uv}=\pi_{\eps,uv}$, the Gaussian transition kernel
in~\eqref{eq:trajectory-transition-kernel} is a version of $k_{v|u}$.

\subsection{How relative entropy selects the joint law}
\label{subsec:tree-global}

Let $\Pi((\mu_v)_{v\in\mathcal V})$ denote the laws on $H^{\mathcal V}$
with the prescribed vertex marginals. For any such law $P$, write $P_e$
for its marginal on edge $e$ and
$P^{\mathcal T}=\operatorname{Tree}((P_e)_e)$ for the assembly of its
own edge marginals. Given a tree-Markov reference $Q$ with the same
vertex marginals, we seek to minimise
\begin{equation}\label{eq:tree-joint-objective}
\mathcal J_{\eps,Q}(P)
=\sum_{\{u,v\}\in\mathcal E}\int\norm{x_u-x_v}^2\,\dd P
+2\eps\KL(P\|Q).
\end{equation}
The prescribed second moments make every edge cost finite and
replacing $P$ by $P^{\mathcal T}$ leaves all these costs unchanged. It remains to
determine what effect this replacement has on the relative entropy term.
For laws with densities, see Bach and Jordan~\cite[Theorem~1, Eq.~(5)]{BachJordan2003}.

\begin{theorem}[Relative entropy on a tree]\label{thm:tree-entropy-integrated}
Let $Q$ be tree-Markov with vertex marginals $(\mu_v)_{v\in\mathcal V}$
and edge marginals $(q_e)_{e\in\mathcal E}$. For every
$P\in\Pi((\mu_v)_{v\in\mathcal V})$,
\begin{equation}\label{eq:tree-entropy-exact}
\KL(P\|Q)=\KL(P\|P^{\mathcal T})
+\sum_{e\in\mathcal E}\KL(P_e\|q_e)
\quad\text{in }[0,+\infty].
\end{equation}
\end{theorem}

\begin{proof}
Choose a root $r$ and order the vertices with parents before children.
For $v\ne r$ with parent $u$, let $F_v$ be the conditional law of
$X_v$ given all preceding coordinates under $P$, and let $K_v,L_v$
be its conditional laws given $X_u$ under $P,Q$, respectively.
Since $Q$ is tree-Markov, the chain rule for relative entropy
\cite[Eq.~(72)]{Leonard2014} gives
$\KL(P\|Q)=\sum_{v\ne r}\mathbb E_P\KL(F_v\|L_v)$, as the
root marginals agree. We separate the contribution of the parent
from that of the remaining history by writing
\[
\mathbb E_P\KL(F_v\|L_v)
=\mathbb E_P\KL(F_v\|K_v)+\mathbb E_P\KL(K_v\|L_v).
\]
Indeed, conditional on $X_u$, let $M$ be the joint law under $P$ of
the remaining history and $X_v$, with respective marginals $h$ and $K_v$.
Disintegrating with respect to $X_v$ gives, for $\mu_u$-almost every
parent state,
$\KL(M\|h\otimes L_v)=\KL(K_v\|L_v)+\KL(M\|h\otimes K_v)$,
since both product laws have conditional history law $h$.
Disintegrating instead with respect to the history and integrating
over $X_u$ gives the displayed splitting, valid also for infinite
entropies. By the chain rule, the first terms sum to
$\KL(P\|P^{\mathcal T})$ and the second to $\KL(P^{\mathcal T}\|Q)$.
For $e=\{u,v\}$ the second term is precisely $\KL(P_e\|q_e)$, since
the parent marginal is $\mu_u$ under both laws.
\end{proof}

\noindent It now immediately follows that
\[
\mathcal J_{\eps,Q}(P)
=2\eps\KL(P\|P^{\mathcal T})
 +\sum_{e\in\mathcal E}\mathcal E_{\eps,q_e}(P_e)=2\eps\KL(P\|P^{\mathcal T})+\mathcal J_{\eps,Q}(P^{\mathcal T}).
\]
Thus, for given edge marginals of finite relative entropy, the Markov
assembly uniquely minimises the objective. We may in turn minimise
each summand separately, since the prescribed vertex marginals already
ensure compatibility.

Let $Q=\operatorname{Tree}((q_e)_e)$ and
$P_\eps=\operatorname{Tree}((\pi_{\eps,e})_e)$ denote the assemblies
of the reference and optimal edge laws, respectively.

\begin{theorem}[Gaussian entropic transport on a tree]
\label{thm:tree-global-integrated}
For the Gaussian edge references~\eqref{eq:tree-reference-edge},
$P_\eps$ is Gaussian and uniquely minimises~\eqref{eq:tree-joint-objective}
over \emph{all} laws with the prescribed vertex marginals. For every
such law $P$,
\[
\mathcal J_{\eps,Q}(P)
=\sum_{e\in\mathcal E}\mathcal E_{\eps,q_e}(\pi_{\eps,e})
 +2\eps\KL(P\|P_\eps).
\]
Moreover,
\[
P_\eps\sim Q,\qquad
\KL(P_\eps\|Q)=\sum_{e\in\mathcal E}
\KL(\pi_{\eps,e}\|q_e)<\infty.
\]
Along the unique path $a=v_0,\ldots,v_k=b$ in $\mathcal T$,
\begin{equation}\label{eq:tree-path-covariance-integrated}
\operatorname{Cov}_{P_\eps}(X_a,X_b)
=A_a^{1/2}V_{\eps,v_0v_1}\cdots V_{\eps,v_{k-1}v_k}A_b^{1/2},
\end{equation}
with adjoint correlations on reversed edges and the empty product
equal to $I$ when $a=b$.
\end{theorem}

\begin{proof}
Gaussianity follows from Lemma~\ref{lem:tree-assembly-integrated}.
On each edge let $h_e=\mathrm d\pi_{\eps,e}/\mathrm d q_e$.
Disintegration at the common parent marginal shows that $h_e$ is
also the density of the optimal transition kernel relative to the
reference kernel. Multiplying along the tree gives
$\mathrm d P_\eps/\mathrm d Q=\prod_{e=\{u,v\}}h_e(x_u,x_v)$.
Each factor is positive and finite $Q$-almost surely by edge
equivalence. Thus $P_\eps\sim Q$, and~\eqref{eq:tree-entropy-exact}
gives the asserted entropy formula since $P_\eps=P_\eps^{\mathcal T}$.

To see how the projection identity grants passage from the edges to the
entire tree, apply Proposition~\ref{prop:approx-gap} with $t=1/\eps$
to each edge in the decomposition of $\mathcal J_{\eps,Q}(P)$.
The excess over the sum of the pairwise minima is
$2\eps\{\KL(P\|P^{\mathcal T})+\sum_e\KL(P_e\|\pi_{\eps,e})\}$.
By~\eqref{eq:tree-entropy-exact}, now with $P_\eps$ as reference,
this is $2\eps\KL(P\|P_\eps)$, proving the identity and uniqueness.

To compute the covariance, root the tree at $a$ and integrate out
the branches off the path to $b$. At a step $u\to v$ along this path,
let $D$ be the ordered product of correlations from $a$ to $u$, with
$D=I$ at $u=a$. Suppose
$\operatorname{Cov}(X_a,X_u)=A_a^{1/2}D A_u^{1/2}$, and let $p_N^{A_u}$
project onto the first $N$ eigenvectors used in
the regression~\eqref{eq:trajectory-conditional-mean}. Then
\[
\mathbb E\big[X_a\otimes m_{\eps,v|u}^{[N]}(X_u)\big]
=A_a^{1/2}D p_N^{A_u}V_{\eps,uv}A_v^{1/2}.
\]
On the left, $L^2$ convergence and Cauchy--Schwarz give convergence
in trace norm to $\operatorname{Cov}(X_a,X_v)$, since the conditional
law at $v$ given the path history depends only on $X_u$. On the right,
$p_N^{A_u}\to I$ strongly, giving $A_a^{1/2}DV_{\eps,uv}A_v^{1/2}$
in the limit. Induction gives~\eqref{eq:tree-path-covariance-integrated}.
\end{proof}

\begin{remark}[The role of the Markov assumption]
\label{rem:nonadjacent-covariances-scope}
We reiterate that the Markov property is a \emph{hypothesis} on the reference and a \emph{conclusion}
for the optimiser. A joint reference with the given edge laws coincides
with $Q$ precisely when it is tree-Markov. Otherwise, replacing it
by $Q$ generally changes the objective.
\end{remark}

\subsection{Trajectory reconstruction on a time-ordered grid}
\label{subsec:trajectory-local}\label{subsubsec:chain-full-grid}

Fix $m\geq2$ observation times $0\leq t_1<\cdots<t_m\leq1$ and
prescribe $\mu_j=\N(0,A_j)$ at $t_j$, with $A_j$ a positive covariance on $H$.
Let $(Z_t)$ be a centred $H$-valued Gaussian reference process with
$\mathcal K_Z(s,t)=\mathbb E[Z_s\otimes Z_t]$ satisfying
\begin{equation}\label{eq:trajectory-reference-data}
\begin{aligned}
\mathcal K_Z(t_j,t_j)&=A_j,\\
\mathcal K_Z(t_j,t_{j+1})&=A_j^{1/2}R_jA_{j+1}^{1/2},
\qquad R_j\in\cL(H),\quad \norm{R_j}_{\op}<1.
\end{aligned}
\end{equation}
Write $\rho=\operatorname{Law}(Z_{t_1},\ldots,Z_{t_m})$ for its grid
law and
$\gamma_j=\operatorname{Law}(Z_{t_j},Z_{t_{j+1}})$ for its adjacent pair laws.
By~\eqref{eq:trajectory-reference-data}, $\gamma_j$ is of the
form~\eqref{eq:tree-reference-edge} with $R_{j,j+1}=R_j$.
Write $V_{\eps,j},C_{\eps,j},\pi_{\eps,j}$ for the optimal correlation,
cross-covariance and coupling in~\eqref{eq:tree-optimal-edge}, and
$m_{\eps,j},S_{\eps,j}$ for the conditional mean and innovation
covariance from $j$ to $j+1$.

The adjacent pairs alone suffice to construct a Markov chain, whether
or not $\rho$ is Markov. Starting at $t_1$, set
\begin{equation}\label{eq:trajectory-recursion}
\widehat X_{t_1}\sim\mu_1,\qquad
\widehat X_{t_{j+1}}=m_{\eps,j}(\widehat X_{t_j})+\eta_j,
\qquad 1\leq j<m,
\end{equation}
where the $\eta_j\sim\N(0,S_{\eps,j})$ are mutually independent and
independent of $\widehat X_{t_1}$.

\begin{corollary}[Markov reconstruction and joint optimality]
\label{thm:trajectory-markov}\label{thm:chain-global}
Under~\eqref{eq:trajectory-reference-data}, the law $P_\eps$ of
\eqref{eq:trajectory-recursion} is the unique Markov law with adjacent
pair laws $\pi_{\eps,j}$. It is centred Gaussian on $H^m$, with
marginals $\mu_j$ and covariance $\Gamma_\eps$ given by
$\Gamma_{\eps,ii}=A_i$ and, for $i<k$,
\begin{equation}\label{eq:trajectory-full-covariance}
\Gamma_{\eps,ik}:=\mathbb E[\widehat X_{t_i}\otimes\widehat X_{t_k}]
=A_i^{1/2}V_{\eps,i}\cdots V_{\eps,k-1}A_k^{1/2},
\qquad \Gamma_{\eps,ki}=\Gamma_{\eps,ik}^*.
\end{equation}

If $\rho$ is Markov on the grid, $P_\eps$ uniquely minimises
\eqref{eq:tree-joint-objective} with $Q=\rho$ and edges
$\{j,j+1\}$ over all laws with marginals $\mu_1,\ldots,\mu_m$.
The minimum is the sum of the pairwise minima, and
\[
P_\eps\sim\rho,\qquad
\KL(P_\eps\|\rho)
=\sum_{j=1}^{m-1}\KL(\pi_{\eps,j}\|\gamma_j)<\infty.
\]
\end{corollary}
\begin{proof}
Root the path at $1$. Lemmas~\ref{lem:trajectory-conditioning}
and~\ref{lem:tree-assembly-integrated} identify the recursion as the
Markov assembly of the optimal adjacent pairs, and its covariance
follows from~\eqref{eq:tree-path-covariance-integrated}.
When $\rho$ is Markov, uniqueness of the assembly gives
$\rho=\operatorname{Tree}((\gamma_j)_{j=1}^{m-1})$.
The assertion about joint optimality now follows from
Theorem~\ref{thm:tree-global-integrated}.
\end{proof}

Whether or not $\rho$ is Markov, $P_\eps$ attains every
pairwise minimum simultaneously. By pairwise uniqueness, the minimisers
of $\sum_{j=1}^{m-1}\mathcal E_{\eps,\gamma_j}(P_{j,j+1})$ are precisely
the laws with adjacent marginals $P_{j,j+1}=\pi_{\eps,j}$ for all $j$.
These marginals alone need not determine the joint law. For adjacent times,
\eqref{eq:trajectory-full-covariance} recovers
$\Gamma_{\eps,j,j+1}=C_{\eps,j}$. For three observation times it also
provides the missing covariance between the first and last readings,
$\langle h,A_1^{1/2}V_{\eps,1}V_{\eps,2}A_3^{1/2}h\rangle$.
More generally, the weighted sum in
Section~\ref{subsec:intro-reference-matters} has variance
$\sum_{i,k=1}^m w_iw_k\langle h,\Gamma_{\eps,ik}h\rangle$ under $P_\eps$.

\subsection{Approximation and simulation on a fixed grid}
\label{subsec:trajectory-discretization}

When we wish to apply the finite-dimensional approximation scheme
of Section~\ref{sec:finite-limit} to implement the Markov tupling on a time grid, a
question arises: which law should serve as a reference? The question is relevant
because when
$\rho$ is taken to be Markov, its \emph{finite dimensional projection} onto $H_n^m$ need no longer
be so. To circumvent this problem, we take as reference the Markov assembly of the
\emph{projected pairs} $(i_n^*\times i_n^*)_\#\gamma_j$,
where $i_n:H_n\to H$ is the inclusion of
Section~\ref{subsec:finite-projected-problem}.

Keeping the observation times and $\eps$ fixed, we form the projected
covariances and normalised reference correlations
\begin{equation}\label{eq:trajectory-projected-data}
\begin{aligned}
A_{j,n}&=i_n^*A_ji_n,\\
R_{j,n}&=A_{j,n}^{-1/2}i_n^*A_j^{1/2}R_j
 A_{j+1}^{1/2}i_nA_{j+1,n}^{-1/2}.
\end{aligned}
\end{equation}
By Proposition~\ref{prop:finite-dimensional-solution} with $T=0$,
applying~\eqref{eq:tree-optimal-edge} to
$(A_{j,n},A_{j+1,n},R_{j,n})$ gives the optimal correlation
$V_{\eps,j,n}$ and cross-covariance $C_{\eps,j,n}$ on $H_n$.
The regression~\eqref{eq:trajectory-conditional-mean} now terminates
at $n$, and the innovation covariance is
\begin{equation}\label{eq:trajectory-projected-solution}
S_{\eps,j,n}=A_{j+1,n}^{1/2}
(I_{H_n}-V_{\eps,j,n}^*V_{\eps,j,n})A_{j+1,n}^{1/2}.
\end{equation}
We thus recover the sampling recursion for trajectory
reconstruction in \cite{Freulon2025},
\begin{equation}\label{eq:trajectory-finite-sampler}
\widehat X_{t_1,n}\sim\N(0,A_{1,n}),\qquad
\widehat X_{t_{j+1},n}
=C_{\eps,j,n}^*A_{j,n}^{-1}\widehat X_{t_j,n}
 +S_{\eps,j,n}^{1/2}\xi_{j,n},
\end{equation}
where the $\xi_{j,n}\sim\N(0,I_{H_n})$ are mutually independent and
independent of the initial state. Write $P_{\eps,n}$ and
$\Gamma_{\eps,n}$ for the resulting law and covariance on $H_n^m$.
Let $\boldsymbol i_n^{(m)}:H_n^m\to H^m$ denote coordinatewise inclusion
and $\widetilde\Gamma_{\eps,n}$ the zero extension of $\Gamma_{\eps,n}$ to $H^m$.

At any fixed resolution $P_{\eps,n}$ may differ from the projection
of $P_\eps$, even on adjacent pairs, since optimisation and projection
need not commute. To pass to the limit, we apply
Theorem~\ref{thm:finite-limit} on each edge and use the covariance
product~\eqref{eq:trajectory-full-covariance} along each path.

\begin{corollary}[Convergence of the reconstructed grid law]
\label{thm:trajectory-spatial-convergence}
Assume~\eqref{eq:trajectory-reference-data} and fix the grid and
$\eps>0$. As $n\to\infty$,
\begin{equation}\label{eq:trajectory-grid-convergence}
\begin{aligned}
\norm{\widetilde\Gamma_{\eps,n}-\Gamma_\eps}_{\cS_1(H^m)}
&\rightarrow0,\\
\mathsf W_{2,H^m}
 \bigl((\boldsymbol i_n^{(m)})_\#P_{\eps,n},
       P_\eps\bigr)&\rightarrow0.
\end{aligned}
\end{equation}
The law of the piecewise-linear interpolant of the lifted grid values
converges to the corresponding law under $P_\eps$ in $\mathsf W_2$
for the uniform metric on $C([t_1,t_m];H)$.
\end{corollary}
The proof is given in Supplementary Appendix~\ref{app:grid-convergence}.

The refinement in Corollary~\ref{thm:trajectory-spatial-convergence}
is \emph{spatial}. The observation times remain fixed.\footnote{Under
temporal refinement, Supplementary Proposition~\ref{prop:temporal-nontightness}
gives an example in which the piecewise-linear interpolants of Markov chains
assembled from fractional-Brownian pairs fail to be tight.}
Piecewise-linear interpolation assigns a single path to each grid
vector and need not preserve the Markov property. Yet even exact
knowledge of the states at the observation times will, in general,
leave us uncertain as to the path in between. In
Section~\ref{subsec:interval-bridge} we let the reference supply the
conditional law of that path given the states on the grid.

\section{Reconstructing paths and fields by reference bridges}
\label{sec:process}

In the previous Section, relative entropy singled out a
way of assembling the optimal pairwise couplings into a joint law
on the observation grid, starting with a Markov reference. We now ask whether
relative entropy could also guide us to ``fill in'' the
\emph{intervals} between observation times. We show that given a reference on path space,
we can extend the joint law on the grid to a law on
\emph{entire} trajectories \emph{at no additional cost in relative entropy}.
Provided the entropy on the grid is finite, there is a unique
way of doing so, namely by retaining the conditional law of the
reference path given its values on the grid. The same principle
extends a joint law at the vertices of a tree to a field on the
whole tree. We treat both cases simultaneously by way of a linear observation map.

It will be convenient to consider the two steps of the reconstruction
in reverse order. In Section~\ref{subsec:bridge-principle} we ask
how best to extend a given joint law of the observations.
Section~\ref{subsec:path-optimization} then addresses the question
of which joint law to extend when only its marginals are prescribed,
revealing the connection with the dynamic Schr\"odinger problem.
Sections~\ref{subsec:interval-bridge} and~\ref{subsec:metric-trees}
put the two steps together, first on a time interval and then on
a metric tree. Note that in all cases the original time grid itself remains fixed -
we are not considering refinements thereof.

\subsection{The entropy cost of extending a joint law}
\label{subsec:bridge-principle}

Let $\mathsf R$ be a Gaussian probability measure on a real separable
Banach space $E$, and let $L:E\to G$ be a bounded linear observation
map into a real separable Hilbert space. Write
$\rho=L_\#\mathsf R$ for the observation law and
$\mathsf R^y=\mathsf R(\,\cdot\mid L=y)$ for a regular conditional
law on $E$, the \emph{reference bridge} at $y$. For a prescribed joint
observation law $\pi\ll\rho$, define its \emph{lift} by
\[
\mathcal B_{\mathsf R}(\pi)(\mathrm d x)
   :=\int_G \mathsf R^y(\mathrm d x)\,\pi(\mathrm d y).
\]
In other words, we draw $y$ from $\pi$ and then $x$ from $\mathsf R^y$.
Since $\pi\ll\rho$, the choice of version of the bridge is immaterial.

\begin{theorem}[Entropy projection by reference bridges]
\label{thm:bridge-lift-integrated}
If $\KL(\pi\|\rho)<\infty$, the lift satisfies
$L_\#\mathcal B_{\mathsf R}(\pi)=\pi$ and has density
\begin{equation}\label{eq:bridge-lift-density}
\frac{\mathrm d\mathcal B_{\mathsf R}(\pi)}{\mathrm d\mathsf R}(x)
=\frac{\mathrm d\pi}{\mathrm d\rho}(Lx).
\end{equation}
For every probability $P$ on $E$ with $L_\#P=\pi$,
\begin{equation}\label{eq:bridge-fixed-gap}
\KL(P\|\mathsf R)=\KL(\pi\|\rho)+\KL(P\|\mathcal B_{\mathsf R}(\pi))
\quad\text{in }[0,+\infty].
\end{equation}
In particular, the lift is the unique minimiser of $\KL(P\|\mathsf R)$
subject to $L_\#P=\pi$, with minimum $\KL(\pi\|\rho)$. If $\pi$ is
Gaussian, then the lift is also Gaussian.
\end{theorem}
\begin{proof}
Let $Y\sim\pi$ and, conditionally on $Y=y$, draw $X$ from $\mathsf R^y$.
The bridge is supported on $\{x\in E:Lx=y\}$ for $\rho$-almost every
$y$, hence also for $\pi$-almost every $y$. Thus $LX=Y$ almost surely,
so $LX$ has law $\pi$ and the conditional law of $X$ given $LX=y$
is $\mathsf R^y$. Put $h=\mathrm d\pi/\mathrm d\rho$.
For every Borel set $A\subset E$, disintegration of $\mathsf R$ gives
\[
\mathcal B_{\mathsf R}(\pi)(A)
=\int_G \mathsf R^y(A)h(y)\,\rho(\mathrm d y)
=\int_A h(Lx)\,\mathsf R(\mathrm d x),
\]
which proves~\eqref{eq:bridge-lift-density}. Now let $P$ have observation law $\pi$, and write $P^y$ for its
conditional law given $L=y$. The entropy chain rule
\cite[Eq.~(72)]{Leonard2014} gives
\[
\KL(P\|\mathsf R)=\KL(\pi\|\rho)
+\int_G\KL(P^y\|\mathsf R^y)\,\pi(\mathrm d y).
\]
Applying the same rule with $\mathcal B_{\mathsf R}(\pi)$ as reference
leaves the integral unchanged, while the first term vanishes.
The integral is therefore $\KL(P\|\mathcal B_{\mathsf R}(\pi))$,
proving~\eqref{eq:bridge-fixed-gap} and the assertion about the minimum.

For the Gaussian assertion, let $X\sim\mathsf R$ and let
$M(LX)$ be a Borel version of its conditional mean given $LX$.
The residual $B=X-M(LX)$ is centred Gaussian, independent of $LX$,
and satisfies $LB=0$ almost surely. In particular,
\begin{equation}\label{eq:bridge-conditional-regression}
\mathsf R^y=\operatorname{Law}(M(y)+B)
\quad\text{for $\rho$-almost every }y.
\end{equation}
If $Y_\pi\sim\pi$ is independent of $B$, the lift is thus the law of
$M(Y_\pi)+B$. The point requiring care is that $M$ need not be
continuous. Supplementary Appendix~\ref{app:bridge-regression} constructs
$M$ as a $\rho$-almost sure limit of finite affine regressions. Since
$\pi\ll\rho$, the same limit holds $\pi$-almost surely. For Gaussian
$\pi$, therefore, $M(Y_\pi)$ is Gaussian, as is its sum with $B$.
\end{proof}

By~\eqref{eq:bridge-lift-density}, any Borel set of paths of full
reference measure also has full measure under the lift. If $\pi\sim\rho$,
the converse holds as well. Conditional independence, however, is another matter:
in Section~\ref{subsec:ou-separation} we shall see that the Markov
property can be lost even under equivalence.

\subsection{Prescribed marginals and the dynamic Schr\"odinger problem}
\label{subsec:path-optimization}\label{subsec:path-cost-tilt}

In the reconstruction problem, what we lack is precisely the joint observation law.
Suppose that $L=(L_1,\ldots,L_m)$, with
$G=\bigoplus_{j=1}^m G_j$ for real separable Hilbert spaces $G_j$,
and that only the marginal law $\mu_j$ of each $L_jx$ is prescribed.
If the cost depends on the path through $Lx$ alone, we can first
optimise over couplings of these marginals and then lift the optimiser.

Given $\eps>0$ and a Borel cost $c:G\to[0,\infty)$, the static problem is
\[
\inf_{\pi\in\Pi(\mu_1,\ldots,\mu_m)}
   \left\{\int_G c\,\mathrm d\pi+2\eps\KL(\pi\|\rho)\right\}.
\]
To recognise the corresponding path problem as a Schr\"odinger problem,
we absorb the cost into the reference by setting
\[
Z_c=\int_G e^{-c(y)/(2\eps)}\,\rho(\mathrm d y)\in(0,1],
\qquad
\frac{\mathrm d\widehat{\mathsf R}}{\mathrm d\mathsf R}(x)
=Z_c^{-1}e^{-c(Lx)/(2\eps)}.
\]
The tilt acts only through the observations and hence leaves the
bridges $\mathsf R^y$ invariant. For every path law $P$, we have
\begin{equation}\label{eq:bridge-cost-tilt}
\int_E c(Lx)\,\mathrm dP+2\eps\KL(P\|\mathsf R)
=2\eps\KL(P\|\widehat{\mathsf R})-2\eps\log Z_c.
\end{equation}

\begin{corollary}[Dynamic Schr\"odinger problem]
\label{cor:dynamic-observation-marginals}
If the static infimum is finite, it is attained at a unique coupling
$\pi_*$. The minimum of the path objective on the left
of~\eqref{eq:bridge-cost-tilt}, subject to $(L_j)_\#P=\mu_j$ for all
$j$, equals the static minimum and is attained uniquely at
$\mathcal B_{\mathsf R}(\pi_*)$. Equivalently,
\[
\underset{P:\,(L_j)_\#P=\mu_j,\ 1\le j\le m}{\operatorname{arg\,min}}
\KL(P\|\widehat{\mathsf R})
=\bigl\{\mathcal B_{\mathsf R}(\pi_*)\bigr\}.
\]
The optimal path law is Gaussian when $\pi_*$ is Gaussian.
\end{corollary}
\begin{proof}
The tilted observation law $\widehat\rho=L_\#\widehat{\mathsf R}$ has
density $Z_c^{-1}e^{-c/(2\eps)}$ relative to $\rho$. Thus the static
objective at $\pi$ is $2\eps\KL(\pi\|\widehat\rho)-2\eps\log Z_c$.
The coupling class is convex and closed in total variation, since
taking marginals preserves convergence in total variation. By hypothesis
it contains a coupling of finite entropy relative to $\widehat\rho$.
Supplementary Theorem~\ref{thm:entropy-projection} thus gives a unique
static minimiser $\pi_*$.

For a feasible path law $P$ of finite objective, $\pi=L_\#P$ has
finite entropy relative to $\rho$ by data processing. Since the cost is
$\int_G c\,\mathrm d\pi$, identity~\eqref{eq:bridge-fixed-gap} expresses
the path objective as the static objective at $\pi$ plus
$2\eps\KL(P\|\mathcal B_{\mathsf R}(\pi))$. The lift of $\pi_*$ attains
the static minimum, and equality requires both $\pi=\pi_*$ and
$P=\mathcal B_{\mathsf R}(\pi_*)$. The remaining assertions follow from
\eqref{eq:bridge-cost-tilt} and Theorem~\ref{thm:bridge-lift-integrated}.
\end{proof}

For $E=C([0,1];H)$ and $Lx=(x(0),x(1))$, the two constraints prescribe
the initial and final distributions. The optimal path law is obtained
by mixing the endpoint bridges $\mathsf R^{(x_0,x_1)}$ according to the
optimal endpoint coupling. For $c=0$ we recover the classical
Schr\"odinger problem relative to $\mathsf R$ itself. If the reference
already has the prescribed marginals, this simply returns $\mathsf R$.
The cost tilt allows us to change the dependence while retaining
those same marginals.

\subsection{From a time grid to a continuous path}
\label{subsec:interval-bridge}

In Section~\ref{subsec:trajectory-local} we reconstructed the joint law
of the states at the observation times $t_1,\ldots,t_m$. Suppose now
that we wish to determine the law of the state at some intervening
time $t_j<s<t_{j+1}$. To simply augment the observation grid by $s$
and repeat the construction would require us to prescribe the very
marginal we seek to determine.

The point of the immediately preceding results is that they allow us to leave the grid as it stands.
Having drawn the states at the observation times according to
$P_\eps$, by operationalising these results, we only need to draw a path from the reference conditional
on these states. Moreover, the resulting reconstruction is itself
optimal on path space.

Indeed, suppose that the centred Gaussian reference process $Z$
of Section~\ref{subsec:trajectory-local} admits a continuous version
with law $\mathsf R$ on $E=C([0,1];H)$. For
$Lx=(x(t_1),\ldots,x(t_m))$, assume that the grid law
$\rho=L_\#\mathsf R$ is Markov and
satisfies~\eqref{eq:trajectory-reference-data}.
Taking $c(y)=\sum_{j=1}^{m-1}\norm{y_{j+1}-y_j}^2$, we recognise
in the static problem precisely that of
Corollary~\ref{thm:trajectory-markov}, whose optimiser $P_\eps$
is given by~\eqref{eq:trajectory-recursion}.
Corollary~\ref{cor:dynamic-observation-marginals} therefore identifies
the unique minimiser of
$\int_E c(Lx)\,\mathrm dP(x)+2\eps\KL(P\|\mathsf R)$
among path laws with the prescribed one-time marginals as
\begin{equation}\label{eq:bridge-grid-optimum}
P_*=\mathcal B_{\mathsf R}(P_\eps),\qquad
\KL(P_*\|\mathsf R)=\KL(P_\eps\|\rho)<\infty.
\end{equation}
It is Gaussian by Theorem~\ref{thm:bridge-lift-integrated} and
equivalent to $\mathsf R$ since $P_\eps\sim\rho$.\footnote{The
projection identity also passes to path space. For any feasible
$P$ of finite objective, Theorem~\ref{thm:tree-global-integrated}
gives an objective gap of $2\eps\KL(L_\#P\|P_\eps)$ on the grid.
Adding $2\eps\KL(P\|\mathcal B_{\mathsf R}(L_\#P))$
from~\eqref{eq:bridge-fixed-gap} and applying the chain rule
gives the path objective gap $2\eps\KL(P\|P_*)$.}

How, then, does the dependence fitted on the observation grid
enter the marginal law at $s$?
For a Borel set $D\subset H$, we have
\[
P_*(X_s\in D)
=\int_{H^m}\mathsf R\bigl(X_s\in D\mid (X_{t_1},\ldots,X_{t_m})=y\bigr)\,P_\eps(\mathrm d y),
\]
where $X_t(x)=x(t)$.
The conditioning here is on the \emph{entire} grid. If the reference
process is Markov on $[0,1]$, it suffices to condition on the two
neighbouring states. The Markov property of the grid law alone gives
no such reduction.

Evaluating the fitted path at $s$ leaves the joint law on the grid
intact. Prescribing a marginal at $s$ and fitting anew may well change
it, as we shall see in Example~\ref{ex:bridge-ou-integrated}.

A linear stochastic evolution is a natural choice of reference.
We ask how much variation the noise must introduce between successive
observations for the normalised correlations to be strictly contractive. To answer this question, we use
the mild solution framework of~\cite[Chapter~5]{DaPratoZabczyk2014}.

Let $\mathsf L:D(\mathsf L)\subset H\to H$ generate a strongly continuous
semigroup $(\mathsf S(t))_{t\geq0}$, let $\mathsf Q\in\cL(H)$ be
self-adjoint and nonnegative, and assume
\begin{equation}\label{eq:trajectory-sde-integrability}
\int_0^t\norm{\mathsf S(r)\mathsf Q^{1/2}}_{\cS_2}^2\dd r<\infty,
\qquad 0<t\leq1.
\end{equation}
Let $W$ be a cylindrical Wiener process on $H$ and let $Z_0\sim\N(0,A_0)$
be independent of $W$, with $A_0$ a covariance on $H$. The mild solution of
\begin{equation}\label{eq:trajectory-reference-sde}
\mathrm dZ_t=\mathsf L Z_t\,\mathrm dt+\mathsf Q^{1/2}\,\mathrm dW_t
\end{equation}
is centred Gaussian and Markov, with innovation and marginal covariances
\begin{equation}\label{eq:trajectory-sde-covariances}
\mathsf Q_t=\int_0^t\mathsf S(r)\mathsf Q\mathsf S(r)^*\dd r,\qquad
A(t)=\mathsf S(t)A_0\mathsf S(t)^*+\mathsf Q_t.
\end{equation}
For $0\le s<t\le1$, its cross-covariance and a conditional transition kernel are
\begin{equation}\label{eq:trajectory-sde-cross-covariance}
\mathcal K_Z(s,t)=A(s)\mathsf S(t-s)^*,\qquad
\operatorname{Law}(Z_t\mid Z_s=x)=\N\bigl(\mathsf S(t-s)x,\mathsf Q_{t-s}\bigr).
\end{equation}

Suppose $A(t_j)=A_j$ for the prescribed positive covariances.
With $\Delta_j=t_{j+1}-t_j$, the factorisation~\eqref{eq:factorization}
determines a unique contraction $R_j$, and we have
\begin{equation}\label{eq:trajectory-sde-pair}
\begin{aligned}
A_j\mathsf S(\Delta_j)^*&=A_j^{1/2}R_j A_{j+1}^{1/2},\\
A_{j+1}&=\mathsf S(\Delta_j)A_j\mathsf S(\Delta_j)^*+\mathsf Q_{\Delta_j}.
\end{aligned}
\end{equation}

\begin{proposition}[Strict contractivity and the innovation covariance]
\label{prop:trajectory-sde-reference}
For each pair of successive observation times, the innovation
covariance satisfies
\[
\mathsf Q_{\Delta_j}=A_{j+1}^{1/2}(I-R_j^*R_j)A_{j+1}^{1/2}.
\]
In particular,
\begin{equation}\label{eq:trajectory-sde-gap}
\norm{R_j}_{\op}<1
\quad\Longleftrightarrow\quad
\mathsf Q_{\Delta_j}\geq c A_{j+1}
\quad\text{for some }c>0.
\end{equation}
\end{proposition}

The equivalence follows from the identity by density of the range of
$A_{j+1}^{1/2}$. Thus the innovation must account for a positive fraction of the
variance at the later time, uniformly over all directions. Injectivity
of $\mathsf Q_{\Delta_j}$ alone does not suffice. Supplementary
Appendix~\ref{app:sde-reference} gives the proof, a stationary covariance
construction and an example with injective innovation covariances
but $\norm{R_j}_{\op}=1$.

When $\norm{R_j}_{\op}<1$ on every interval,
Corollary~\ref{thm:trajectory-markov} applies to the grid law.
For~\eqref{eq:bridge-grid-optimum} we additionally require a continuous
version of $Z$ and take its law as $\mathsf R$.

\subsection{From vertex values to a field on a metric tree}
\label{subsec:metric-trees}
\label{subsec:metric-tree-setting}\label{subsec:metric-tree-theorem}

On a time grid, the states at the two ends of an interval may suffice
to determine the conditional law in its interior. On a tree the
corresponding question is whether, given the vertex values, we can
fill in the edges independently, each using only its two endpoints.

Let $\mathcal T$ be the compact metric realisation of a finite connected
tree $(\mathcal V,\mathcal E)$ with at least two vertices and edge
lengths $\ell_e>0$. We call $(\mathcal V,\mathcal E)$ its skeleton.
Vertex evaluation is the bounded linear map
\[
L_{\mathcal T}:C(\mathcal T;H)\rightarrow H^{\mathcal V},\qquad
L_{\mathcal T}x=(x(v))_{v\in\mathcal V}.
\]
Let $\mathsf R_{\mathcal T}$ be a centred Gaussian Radon reference on
$C(\mathcal T;H)$ with $(L_{\mathcal T})_\#\mathsf R_{\mathcal T}=Q$,
where $Q$ is the matched tree-Markov reference of
Section~\ref{subsec:tree-global}. Write $P_\eps$ for the optimal
vertex law of Theorem~\ref{thm:tree-global-integrated}.

Orient each edge $e=\{u,v\}$ from $u$ to $v$ and write $X_e$ for
the restriction of the field to that edge. To sample the edge bridges
independently we require the following additional property of the
reference. For $Q$-almost every vertex vector $y$,
\begin{equation}\label{eq:metric-tree-product-kernel}
\operatorname{Law}_{\mathsf R_{\mathcal T}}
  \bigl((X_e)_{e\in\mathcal E}\mid L_{\mathcal T}=y\bigr)
=\bigotimes_{e=\{u,v\}\in\mathcal E}\mathsf K_e(y_u,y_v;\cdot),
\end{equation}
where $\mathsf K_e(y_u,y_v;\cdot)$ is a Borel probability kernel on
$C([0,\ell_e];H)$ supported on paths from $y_u$ to $y_v$. Among field laws $P$ with
the prescribed vertex marginals, we minimise
\begin{equation}\label{eq:metric-tree-field-objective}
\sum_{\{u,v\}\in\mathcal E}\mathbb E_{P}\norm{X_u-X_v}^2
+2\eps\KL(P\|\mathsf R_{\mathcal T}).
\end{equation}

\begin{corollary}[Reconstruction on a metric tree]
\label{cor:metric-tree-conditional-integrated}
The lift $P_*=\mathcal B_{\mathsf R_{\mathcal T}}(P_\eps)$ uniquely
minimises~\eqref{eq:metric-tree-field-objective} among field laws with
the prescribed vertex marginals. It is Gaussian, equivalent to
$\mathsf R_{\mathcal T}$, and has vertex law $P_\eps$.
Given the vertex values, its conditional law agrees with that of the
reference. In particular, if~\eqref{eq:metric-tree-product-kernel}
holds under $\mathsf R_{\mathcal T}$, it holds under $P_*$ with the
same kernels.
\end{corollary}
\begin{proof}
Apply Corollary~\ref{cor:dynamic-observation-marginals} with reference
$\mathsf R_{\mathcal T}$, observation map $L_{\mathcal T}$, and cost
$c(y)=\sum_{\{u,v\}\in\mathcal E}\norm{y_u-y_v}^2$.
Since $(L_{\mathcal T})_\#\mathsf R_{\mathcal T}=Q$, the static
objective is~\eqref{eq:tree-joint-objective}. By
Theorem~\ref{thm:tree-global-integrated}, its minimum is finite and
is attained uniquely at $P_\eps$. The lift is therefore the unique
minimiser of~\eqref{eq:metric-tree-field-objective}.

Moreover, $P_\eps$ is Gaussian and equivalent to $Q$. Its lift is
Gaussian by Theorem~\ref{thm:bridge-lift-integrated}, with density
$(\mathrm dP_\eps/\mathrm dQ)\circ L_{\mathcal T}$ relative to
$\mathsf R_{\mathcal T}$ by~\eqref{eq:bridge-lift-density}.
This density is positive $\mathsf R_{\mathcal T}$-almost surely.
The lift retains the conditional reference law given the vertex
values. In particular, the factorisation~\eqref{eq:metric-tree-product-kernel},
when available, holds for $Q$-almost every $y$ and hence for
$P_\eps$-almost every $y$.
\end{proof}

Under~\eqref{eq:metric-tree-product-kernel} we need only draw
$y\sim P_\eps$, sample the edge paths independently from their endpoint
kernels and join them at their shared vertices. Which quantities one
must condition on depends on the reference. For instance,
Bolin, Simas and Wallin~\cite{BolinSimasWallinBridge2026,BolinSimasWallinInference2026}
describe the Markov structure and edge bridges of scalar Whittle--Mat\'ern
fields of integer order $p$ on graphs. For $p>1$, the bridges
condition on endpoint values and derivatives through order $p-1$.
For the Hilbert-valued Ornstein--Uhlenbeck field of Supplementary
Appendix~\ref{subsec:ou-tree-reconstruction}, the endpoint values
alone suffice.

\section[Reconstruction under a Hilbert-valued Ornstein--Uhlenbeck reference]
  {Reconstruction under a Hilbert-valued
   Ornstein--Uhlenbeck\\ reference}
\label{sec:illustrations}

We conclude by returning to the stationary Ornstein--Uhlenbeck (OU)
process with which we opened our discussion in
Section~\ref{subsec:intro-reference-matters}. There, it served to
illustrate how profoundly the choice of reference can affect the
reconstruction, even when the prescribed marginals remain unchanged.
We now turn the question on its head. How much of the dependence
structure of the reference is inherited by the reconstruction?

Consider, in particular, the Markov property. Suppose we prescribe
the stationary marginal law at three times $s<t<u$. Under the
reconstruction of Section~\ref{sec:multimarginal}, $X_s$ and $X_u$
are independent given $X_t$. Would this still be so if we prescribed
the same marginal only at $s$ and $u$, leaving the OU bridge to
provide $X_t$?

For every $\eps>0$ the answer is \emph{no}, even though the reference
itself is Markov. We shall see precisely at which times this property
is inherited, and what becomes of the reconstruction as we prescribe
the stationary marginal on ever finer grids.

\subsection{Inheritance of the Markov property}
\label{subsec:ou-separation}\label{subsec:ou-illustration}

Let $\mathsf R$ be the stationary OU law on $C([0,1];H)$, with
marginal $\mu=\N(0,A)$ and covariance kernel $e^{-\alpha|s-u|}A$,
where $\alpha>0$ and $A$ is a positive covariance on $H$.
Its existence as a centred Gaussian Radon law, and the bridge
structure used below, follow from Supplementary
Theorem~\ref{thm:metric-tree-exponential-reference} applied to a path graph.
Fix $\eps>0$ and prescribe $\mu$ at $s$ and $u$ alone.
Write $P_*$ for the fitted path law~\eqref{eq:bridge-grid-optimum}.
Choose an orthonormal eigenbasis $(h_n)$ of $A$, with $Ah_n=a_nh_n$.
At lag $u-s$ the reference correlation is $rI$, with
$r=e^{-\alpha(u-s)}$. By~\eqref{eq:tree-optimal-edge}, the fitted
correlation is diagonal in the same basis, with
\begin{equation}\label{eq:ou-interval-correlations}
V_\eps h_n=v_nh_n,\qquad
v_n=\psi\bigl(\varphi(r)+a_n/\eps\bigr)>r.
\end{equation}

\begin{example}[Conditioning at an intermediate time]
\label{ex:ou-intermediate-time}
The OU bridge specifies the law of $X_t$ given the endpoints.
The Markov property would require independence of the endpoints
given $X_t$.

To see where the distinction lies, it suffices to follow a single
mode $\xi_\tau=\langle X_\tau,h_n\rangle$. The OU modes are independent,
so their bridges are conditionally independent, each depending only
on its own endpoints. Since the fitted endpoint pairs are also
independent across modes, the conditional law of $(\xi_s,\xi_u)$
given $X_t$ depends only on $\xi_t$.

Write $f_c$ for the centred bivariate Gaussian density with common
variance $a_n$ and correlation $c$. Since the bridge is unchanged,
the ratio of the fitted to the reference density of
$(\xi_s,\xi_t,\xi_u)$ at $(x,y,z)$ is simply $f_{v_n}(x,z)/f_r(x,z)$.
Conditioning on $\xi_t=y$ changes this ratio only by a factor
depending on $y$.

It is here that the cross-precision reappears. The sole mixed
term in $\log f_c(x,z)$ is $\varphi(c)xz/a_n$. By
\eqref{eq:ou-interval-correlations}, fitting therefore adds the
following mixed term to the conditional log density,
\begin{equation}\label{eq:ou-mixed-term}
\frac{\varphi(v_n)-\varphi(r)}{a_n}\,xz=\frac{xz}{\eps}.
\end{equation}
Under the reference the conditional density factorises, so this
term alone accounts for the dependence between the endpoints.
The off-diagonal entry of the conditional precision matrix of
$(\xi_s,\xi_u)$ given $X_t$ is thus $-1/\eps$, irrespective of the
mode or the position of $t$ in $(s,u)$.
\end{example}

Now prescribe $\mu$ at every point of a grid
$\mathcal P=\{0=t_1<\cdots<t_m=1\}$, and write $P_*^{\mathcal P}$
for the fitted path law with the sum of squared increments as cost.
Put $\Delta_j=t_{j+1}-t_j$ and $|\mathcal P|=\max_j\Delta_j$.

\begin{corollary}[Separation of past and future]
\label{cor:ou-grid-separation}
Under $P_*^{\mathcal P}$, the past $(X_s)_{s\le t}$ and future
$(X_u)_{u\ge t}$ are conditionally independent given $X_t$ if and
only if $t\in\mathcal P$.
\end{corollary}

\begin{proof}
Given $X_{t_j}$, the earlier and later grid values are independent
by Corollary~\ref{thm:trajectory-markov}. This independence extends
to the intervening paths, since the intervals are filled in by
conditionally independent OU bridges, each depending only on its
two endpoints.
Conversely, if $t_j<t<t_{j+1}$, the fitted law on $[t_j,t_{j+1}]$
is precisely the one in Example~\ref{ex:ou-intermediate-time}.
Already $X_{t_j}$ and $X_{t_{j+1}}$ are dependent given $X_t$.
\end{proof}

The same phenomenon occurs on a metric tree. Under the
stationary Ornstein--Uhlenbeck reference, every point
separates the field (in the sense defined in Supplementary
Appendix~\ref{subsec:ou-tree-reconstruction}). When the stationary marginal is
prescribed at every vertex, the separating points of the
optimal field are precisely the vertices of the chosen
skeleton. In particular, conditioning on the value at an
interior point of an edge leaves its endpoints dependent.
The construction and proof are given in Supplementary
Appendix~\ref{subsec:ou-tree-reconstruction},
Corollary~\ref{cor:metric-tree-exponential-optimum}.

\subsection{Recovery of the reference under temporal refinement}
\label{subsec:ou-grid-refinement}

Evaluating the reconstructed path at the midpoint of a grid interval
$[s,u]$ leaves the joint law of its endpoints intact. Prescribing
$\mu$ there, however, renders the original reconstruction inadmissible.
Indeed, at $\tau=(s+u)/2$ the OU bridge has conditional mean
$\sqrt r(X_s+X_u)/(1+r)$, as is seen by regression on the endpoints.
The residual variance is unchanged. Replacing $rA$ by $AV_\eps$
changes only the cross term in the variance of the conditional mean,
so that
\begin{equation}\label{eq:ou-midpoint-variance}
\operatorname{Cov}_{P_*^{\mathcal P}}(X_\tau)
=A+\frac{2r}{(1+r)^2}A(V_\eps-rI),
\end{equation}
which exceeds $A$ in every mode. Bisecting the interval also replaces
a single squared increment in the cost by the sum of two. As we shall
see, the effects of refitting propagate even to the original endpoints.

\begin{example}[Bisecting an interval]
\label{ex:bridge-ou-integrated}
Fix an interval of length $\Delta$ and a mode $h_n$. Put
$q=e^{-\alpha\Delta/2}$ and $b=a_n/\eps$. Before bisection the fitted
endpoint correlation is $v=\psi(\varphi(q^2)+b)$. After bisection the
correlation on each half is $w=\psi(\varphi(q)+b)>q$, so the original
endpoints now have correlation $w^2$ by~\eqref{eq:trajectory-full-covariance}.

In fact $q^2<w^2<v$ in every mode. To see this, observe that
$\varphi(z)-\varphi(z^2)=(z-z^2+z^3)/(1-z^4)$ is strictly increasing
on $(0,1)$, since the numerator is positive and increasing and
the denominator positive and decreasing. Hence $w>q$ gives
$\varphi(w^2)-\varphi(q^2)<\varphi(w)-\varphi(q)=b$, proving the claim.
\end{example}

A single bisection brings the endpoint correlation closer to that
of the reference in every mode. Under repeated refinement the
\emph{entire path law} reverts to the reference.

\begin{corollary}[Return to the reference under temporal refinement]
\label{cor:ou-time-grid-refinement}
For fixed $\eps,\alpha>0$ and $A$, and every partition $\mathcal P$,
\[
  \KL(P_*^{\mathcal P}\|\mathsf R)
  \le \frac{\alpha^2}{\eps^2}\Tr(A^2)\,|\mathcal P|.
\]
Consequently $P_*^{\mathcal P}\to\mathsf R$ in total variation as
$|\mathcal P|\to0$, even for non-nested partitions.
\end{corollary}

\begin{proof}
By~\eqref{eq:bridge-grid-optimum} and Corollary~\ref{thm:trajectory-markov},
the path entropy is the sum of the interval entropies
$\KL(\pi_{\eps,j}\|\gamma_j)$. The key is that an interval of length
$\Delta$ contributes only $O(\Delta^2)$. In mode $h_n$, put
$r=e^{-\alpha\Delta}$, $b=a_n/\eps$ and $v=\psi(\varphi(r)+b)$.
Convexity of $\varphi$ on $[0,1)$ gives
\[
  0<v-r\le\frac{b}{\varphi'(r)}
  =b\frac{(1-r^2)^2}{1+r^2}\le 2b(1-r)^2.
\]
In this mode~\eqref{eq:core-entropy} gives the relative entropy
\[
  D_r(v)=-\frac{r(v-r)}{1-r^2}-\frac12\log\frac{1-v^2}{1-r^2}.
\]
Thus $D_r(r)=0$ and $D_r'(z)=\varphi(z)-\varphi(r)$. Bounding this
convex derivative by its chord on $[r,v]$ gives
\[
  D_r(v)\le\tfrac12 b(v-r)\le b^2(1-r)^2
  \le \eps^{-2}a_n^2\alpha^2\Delta^2.
\]
Summing over the independent modes and then over the intervals gives
the bound, since $\sum_j\Delta_j^2\le|\mathcal P|\sum_j\Delta_j=|\mathcal P|$.
Pinsker's inequality gives the asserted convergence.
\end{proof}

\begin{center}
\textbf{Declaration on the use of AI tools}
\end{center}
The authors used an LLM to assist with the background literature search, refine syntax and formatting, condense selected passages and check mathematical arguments. Figure 1 was generated with the aid of an LLM. The mathematical ideas are the authors’ own. The authors reviewed the output and take full responsibility for the manuscript.

\clearpage
\appendix
\pdfbookmark[0]{Supplementary material}{supplement}
\begin{center}
  {\fontsize{16}{19}\selectfont\bfseries Supplementary material}
\end{center}

\section{Gaussian equivalence and information projection}
\subsection{Gaussian couplings of finite relative entropy}
\label{app:classification}

\begin{proof}[Proof of Lemma~\ref{lem:classification}]
We work on $E=H\times H$ and recall the factorisations
\[
\begin{aligned}
D&=\operatorname{diag}(A,B), &P_V&=I+\wh V,\\
\Sigma_V&=D^{1/2}P_VD^{1/2}, &\Sigma_R&=D^{1/2}P_RD^{1/2}.
\end{aligned}
\]
The operator $D^{1/2}$ is bounded and injective, with dense range.
Since $\norm R_{\op}<1$, $P_R$ and $P_R^{1/2}$ are boundedly
invertible, and $\Sigma_R$ is a positive covariance.
We first determine when $\gamma_V$ and $\gamma_R$ are equivalent,
and then compute the relative entropy in that case.

To compare the square-root ranges, fix a contraction $V$ and put
\[
M_V=D^{1/2}P_V^{1/2}.
\]
Then $\Sigma_V=M_VM_V^*$. We shall use the range identity
\cite[Theorem~1, p.~413]{Douglas1966}, valid for every bounded operator $M$,
\[
\Ran\bigl((MM^*)^{1/2}\bigr)=\Ran M.
\]
Indeed, with $S=(MM^*)^{1/2}$, polar decomposition gives $M=SU$.
The final projection $UU^*$ has range $\overline{\Ran M}$, and
$\ker S=\ker M^*=(\overline{\Ran M})^\perp$. Hence
$MU^*=SUU^*=S$, proving both inclusions. Applied to $M_V$, this gives
\[
\Ran(\Sigma_V^{1/2})=\Ran(D^{1/2}P_V^{1/2}).
\]
For $\norm V_{\op}<1$, the bounds
\[
(1-\norm V_{\op})I\leq P_V\leq(1+\norm V_{\op})I
\]
show that $P_V^{1/2}$ maps $E$ onto itself. The same holds for
$P_R^{1/2}$, so in particular
\[
\Ran(\Sigma_R^{1/2})
=\Ran(D^{1/2}P_R^{1/2})
=\Ran(D^{1/2}).
\]
We thus obtain the required equality of ranges,
\[
\Ran(\Sigma_V^{1/2})=\Ran(D^{1/2})
=\Ran(\Sigma_R^{1/2}).
\]
The lower bound also gives, for $z\ne0$,
\[
\langle z,\Sigma_Vz\rangle
\geq(1-\norm V_{\op})\norm{D^{1/2}z}^2>0,
\]
whence $\Sigma_V$ is injective.

The boundary case $\norm V_{\op}=1$ requires some care.
The operator $\wh V$ is self-adjoint and has norm one, since
\[
\wh V^{\,2}=
\begin{pmatrix}VV^*&0\\0&V^*V\end{pmatrix}.
\]
Conjugation by $\operatorname{diag}(I,-I)$ changes $\wh V$ to
$-\wh V$, so its spectrum is symmetric. Consequently
$-1\in\sigma(\wh V)$ and $0\in\sigma(P_V)$.
Thus $P_V^{1/2}$ is not boundedly invertible, whether or not
zero is an eigenvalue.

If $\Ran(\Sigma_V^{1/2})=\Ran(\Sigma_R^{1/2})$ nevertheless held,
we would have
\[
\Ran(D^{1/2}P_V^{1/2})=\Ran(D^{1/2}).
\]
For each $z\in E$ we could then find $w\in E$ such that
$D^{1/2}P_V^{1/2}w=D^{1/2}z$. By injectivity of $D^{1/2}$ this
would give $P_V^{1/2}w=z$. Thus $P_V^{1/2}$ would be surjective
and, by self-adjointness, would satisfy
\[
\ker(P_V^{1/2})=\Ran(P_V^{1/2})^\perp=\{0\}.
\]
The bounded inverse theorem would then contradict
$0\in\sigma(P_V)$. The square-root ranges must therefore differ.
If $\Sigma_V$ is injective, the Feldman--H\'ajek theorem gives
$\gamma_V\perp\gamma_R$. Otherwise, take a nonzero $z\in\ker\Sigma_V$.
The functional $\langle z,\cdot\rangle$ vanishes $\gamma_V$-almost
surely and has a nondegenerate Gaussian law under $\gamma_R$.
In either case,
\[
\norm V_{\op}=1\quad\Rightarrow\quad
\gamma_V\perp\gamma_R,
\qquad \KL(\gamma_V\|\gamma_R)=+\infty.
\]

It remains to identify the relative covariance factor when
$\norm V_{\op}<1$. Set
\[
M_R=D^{1/2}P_R^{1/2},\qquad
F_V=P_R^{-1/2}P_V^{1/2}.
\]
By construction,
\[
M_RM_R^*=\Sigma_R,
\qquad M_V=M_RF_V.
\]
Both $M_R$ and $M_R^*=P_R^{1/2}D^{1/2}$ are injective and hence
both have dense range. The partial isometry $U_R$ in the polar
decomposition of $M_R$ is therefore unitary, so
\[
M_R=\Sigma_R^{1/2}U_R,
\qquad U_R^*U_R=U_RU_R^*=I.
\]
Here unitary means orthogonal on the real Hilbert space $E$.
Moreover,
\[
\begin{aligned}
F_VF_V^*
&=P_R^{-1/2}P_V^{1/2}P_V^{1/2}P_R^{-1/2}\\
&=P_R^{-1/2}P_VP_R^{-1/2}
=\Theta_R(V).
\end{aligned}
\]
Consequently,
\begin{equation}\label{eq:comparison}
\begin{aligned}
\Sigma_V
&=M_VM_V^*
=M_RF_VF_V^*M_R^*\\
&=\Sigma_R^{1/2}
  U_R\Theta_R(V)U_R^*
  \Sigma_R^{1/2}.
\end{aligned}
\end{equation}
Writing
\[
\Theta=U_R\Theta_R(V)U_R^*,
\]
we recognise in~\eqref{eq:comparison} the factorisation
$\Sigma_V=\Sigma_R^{1/2}\Theta\Sigma_R^{1/2}$ required by the
Gaussian equivalence and entropy formulae. In particular, the
relative covariance factor $\Theta$ is \emph{unitarily equivalent}
to $\Theta_R(V)$.

For every $z\in E$,
\[
\langle z,\Theta_R(V)z\rangle
=
\langle P_R^{-1/2}z,P_VP_R^{-1/2}z\rangle.
\]
Combining the bounds for $P_V$ and $P_R$ gives
\[
\frac{1-\norm V_{\op}}{1+\norm R_{\op}}I
\leq\Theta_R(V)\leq
\frac{1+\norm V_{\op}}{1-\norm R_{\op}}I.
\]
In particular, $\Theta_R(V)$ and $\Theta$ are bounded, self-adjoint
and bounded below by a strictly positive multiple of $I$.
To check the Hilbert--Schmidt condition, observe that
\[
\Theta_R(V)-I
=P_R^{-1/2}(\wh V-\wh R)P_R^{-1/2}.
\]
Since $P_R^{1/2}$ and $P_R^{-1/2}$ are bounded and the
Hilbert--Schmidt class is a two-sided operator ideal,
\[
\Theta_R(V)-I\in\cS_2(E)
\quad\Longleftrightarrow\quad
\wh V-\wh R\in\cS_2(E).
\]
For the implication from left to right, use
\[
\wh V-\wh R
=P_R^{1/2}(\Theta_R(V)-I)P_R^{1/2}.
\]
The off-diagonal block structure gives
\[
\norm{\wh V-\wh R}_{\cS_2(E)}^2
=\norm{V-R}_{\cS_2(H)}^2
 +\norm{(V-R)^*}_{\cS_2(H)}^2
=2\norm{V-R}_{\cS_2(H)}^2,
\]
with both sides understood as $+\infty$ when the operators are
not Hilbert--Schmidt.
Since unitary conjugation preserves the Hilbert--Schmidt class,
\[
\Theta-I\in\cS_2(E)
\quad\Longleftrightarrow\quad
\Theta_R(V)-I\in\cS_2(E)
\quad\Longleftrightarrow\quad
V-R\in\cS_2(H).
\]
We may now apply the Feldman--H\'ajek criterion
\cite[Theorem~17, p.~221]{Minh2023}, recalled before the lemma, with
\[
\Gamma_0=\Sigma_R,\qquad
\Gamma_1=\Sigma_V,\qquad
\Theta=U_R\Theta_R(V)U_R^*.
\]
Together with the comparison of square-root ranges, this proves
\eqref{eq:classification}. Outside the equivalence class the two
measures are mutually singular and their relative entropy is infinite.

Suppose that $\norm V_{\op}<1$ and $V-R\in\cS_2(H)$.
We have shown that $\gamma_V\sim\gamma_R$ and that
\[
\Sigma_V=\Sigma_R^{1/2}\Theta\Sigma_R^{1/2},
\qquad \Theta-I\in\cS_2(E),\qquad \Theta\geq cI>0.
\]
The centred Gaussian entropy formula~\eqref{eq:Gaussian-entropy} gives
\[
2\KL(\gamma_V\|\gamma_R)=-\log\detTwo\Theta.
\]
In~\cite[Theorem~18, Eq.~(78), p.~222]{Minh2023} this corresponds to
taking $\Sigma_R$ as the reference covariance, $\Sigma_V$ as the
comparison covariance and both means equal to zero, with $S=I-\Theta$.
By unitary equivalence, $\Theta-I$ and $\Theta_R(V)-I$ have the same
nonzero eigenvalues $(s_j)$, counted with multiplicity, and
$\sum_j s_j^2<\infty$.
Hence~\eqref{eq:det2} gives $\detTwo\Theta=\detTwo\Theta_R(V)$, and
\[
2\KL(\gamma_V\|\gamma_R)
=-\log\detTwo\Theta_R(V)
=\sum_j\bigl(s_j-\log(1+s_j)\bigr)<\infty.
\]
The lower bound on $\Theta_R(V)$ gives $1+s_j\geq c$, where
$c=(1-\norm V_{\op})/(1+\norm R_{\op})$. The series converges because
$0\leq s-\log(1+s)\leq s^2/(2\min\{1,c\})$ whenever $1+s\geq c$.
This proves~\eqref{eq:core-entropy}.
\end{proof}

\subsection{Gaussian information projection}
\label{app:projection}

\begin{proof}[Proof of Lemma~\ref{lem:projection}]
In finite dimensions the identity rests on the fact that the
logarithm of a Gaussian density ratio is quadratic. To pass to
infinite dimensions we shall show that each of the three entropies
in~\eqref{eq:projection} is the increasing limit of its
finite-dimensional counterparts.

Suppose first that $E$ is finite dimensional and $\Gamma_\alpha$ is
singular. Its range is the proper closed subspace
$F=(\ker\Gamma_\alpha)^\perp$. Choose an orthonormal basis
$h_1,\ldots,h_r$ of the kernel. For $\eta=\alpha$ or
$\eta=\alpha^{\mathrm G}$ we have
\[
\int\langle h_j,z\rangle^2\,\mathrm d\eta(z)
=\langle h_j,\Gamma_\alpha h_j\rangle=0.
\]
The finitely many kernel coordinates therefore vanish simultaneously,
so $\alpha(F)=\alpha^{\mathrm G}(F)=1$.
On the other hand, for any nonzero $h\in\ker\Gamma_\alpha$ and
$Y\sim\beta$, the scalar $\langle h,Y\rangle$ is a nondegenerate
Gaussian since $\Gamma_\beta$ is positive definite. Hence
$\beta(F)\le\beta(h^\perp)=0$.
Thus neither measure is dominated by $\beta$, and
\[
\KL(\alpha\|\beta)=\KL(\alpha^{\mathrm G}\|\beta)=+\infty.
\]
Identity~\eqref{eq:projection} holds in the extended sense.

Suppose now that $\Gamma_\alpha$ is positive definite.
Then $\alpha^{\mathrm G}\sim\beta$. If $\alpha\not\ll\beta$,
we also have $\alpha\not\ll\alpha^{\mathrm G}$, so the left-hand
side and the first term on the right of~\eqref{eq:projection}
are both infinite.
In the remaining case $\alpha\ll\beta$, put
\[
q(z):=\log\frac{\mathrm d\alpha^{\mathrm G}}{\mathrm d\beta}(z)
=
\frac12\log\frac{\det\Gamma_\beta}{\det\Gamma_\alpha}
-
\frac12\langle z,
 (\Gamma_\alpha^{-1}-\Gamma_\beta^{-1})z\rangle.
\]
This quadratic function is integrable under $\alpha$ and
$\alpha^{\mathrm G}$. Since these measures have the same mean
and covariance,
\[
\int q\dd\alpha
=
\int q\dd\alpha^{\mathrm G}
=
\KL(\alpha^{\mathrm G}\|\beta).
\]
Integrating the Radon--Nikodym identity
\[
\log\frac{\mathrm d\alpha}{\mathrm d\beta}
=
\log\frac{\mathrm d\alpha}{\mathrm d\alpha^{\mathrm G}}+q
\qquad \alpha\text{-almost surely}
\]
proves~\eqref{eq:projection} even if
$\KL(\alpha\|\alpha^{\mathrm G})=+\infty$. Indeed, the log-likelihood
ratio has integrable negative part under $\alpha$, and adding
$q\in L^1(\alpha)$ preserves an infinite positive integral.

Assume now that $E$ is infinite dimensional. Choose an orthonormal
basis $(e_j)_{j\geq1}$, and let
\[
E_n=\operatorname{span}\{e_1,\ldots,e_n\},
\qquad
p_n:E\rightarrow E_n,
\qquad
p_nz=\sum_{j=1}^n\langle z,e_j\rangle e_j.
\]
The convergence argument applies to \emph{any} two Borel probability
measures $\eta,\zeta$ on $E$, without moment or absolute continuity
assumptions. Put
\[
\eta_n=(p_n)_\#\eta,
\qquad
\zeta_n=(p_n)_\#\zeta,
\qquad
a_n=\KL(\eta_n\|\zeta_n).
\]
Regarding $\eta_n$ and $\zeta_n$ as laws on $E_n$, we claim that
\begin{equation}\label{eq:projection-limit}
\KL((p_n)_\#\eta\|(p_n)_\#\zeta)
\uparrow\KL(\eta\|\zeta).
\end{equation}

By the data processing inequality
\cite[Lemma~1.6 and Example~1.7]{Nutz2022},
\[
a_n=\KL((p_n)_\#\eta\|(p_n)_\#\zeta)
\leq\KL(\eta\|\zeta).
\]
Moreover, if $r_n=p_n|_{E_{n+1}}:E_{n+1}\to E_n$, then
$p_n=r_n\circ p_{n+1}$, and hence
\[
\eta_n=(r_n)_\#\eta_{n+1},
\qquad
\zeta_n=(r_n)_\#\zeta_{n+1}.
\]
A second application of data processing yields
\[
a_n\leq a_{n+1}.
\]
Consequently,
\[
a_\infty:=\lim_{n\to\infty}a_n
=\sup_n a_n
\leq\KL(\eta\|\zeta).
\]

For the reverse inequality, regard $\eta_n$ and $\zeta_n$ as
laws on $E$. Their relative entropy remains $a_n$, while
$p_nz\to z$ for every $z\in E$ gives weak convergence to $\eta$
and $\zeta$, respectively. Joint lower semicontinuity of relative
entropy under weak convergence~\cite[Lemma~1.3]{Nutz2022} yields
\[
\KL(\eta\|\zeta)\leq\liminf_{n\to\infty}a_n=a_\infty.
\]
This proves~\eqref{eq:projection-limit}.

Returning to the three measures of the lemma, put
\[
\alpha_n=(p_n)_\#\alpha,
\qquad
\alpha_n^{\mathrm G}=(p_n)_\#\alpha^{\mathrm G},
\qquad
\beta_n=(p_n)_\#\beta.
\]
Linear projection preserves Gaussianity, and $\alpha_n$ and
$\alpha_n^{\mathrm G}$ have the same mean and covariance
\[
\Gamma_{\alpha,n}=p_n\Gamma_\alpha|_{E_n}.
\]
Thus taking the Gaussian law with matching moments commutes
with projection. Moreover, the covariance
$\Gamma_{\beta,n}=p_n\Gamma_\beta|_{E_n}$ is positive definite,
since for $h\in E_n\setminus\{0\}$,
\[
\langle h,\Gamma_{\beta,n}h\rangle
=
\langle h,\Gamma_\beta h\rangle>0.
\]
Applying the finite-dimensional result on $E_n$ gives
\[
\KL(\alpha_n\|\beta_n)
=
\KL(\alpha_n\|\alpha_n^{\mathrm G})
+
\KL(\alpha_n^{\mathrm G}\|\beta_n).
\]

By~\eqref{eq:projection-limit}, the three terms satisfy
\[
\begin{aligned}
\KL(\alpha_n\|\beta_n)
&\uparrow\KL(\alpha\|\beta),\\
\KL(\alpha_n\|\alpha_n^{\mathrm G})
&\uparrow\KL(\alpha\|\alpha^{\mathrm G}),\\
\KL(\alpha_n^{\mathrm G}\|\beta_n)
&\uparrow\KL(\alpha^{\mathrm G}\|\beta).
\end{aligned}
\]
All terms are nonnegative, so we may pass to the limit in the
sum even when one of the limits is infinite. We obtain
\[
\KL(\alpha\|\beta)
=
\KL(\alpha\|\alpha^{\mathrm G})
+
\KL(\alpha^{\mathrm G}\|\beta),
\]
which is~\eqref{eq:projection}.
\end{proof}

\section{The inverse cross-precision map and the log-determinant}
\label{app:operator-calculus}
\subsection{Inversion and Schatten norm bounds}
\label{app:inverse}

\begin{proof}[Proof of Lemma~\ref{lem:inverse}]
Define $\chi(t)=(\sqrt{t+1/4}+1/2)^{-1}$ for $t\geq0$ and put
$V=\chi(WW^*)W$. Applying functional calculus to the scalar identity
$1-t\chi(t)^2=\chi(t)$ gives
\[
VV^*=WW^*\chi(WW^*)^2,\qquad I-VV^*=\chi(WW^*).
\]
Put $r=\norm{W}_{\op}$ and $\chi_2(s)=s\chi(s)^2$ for $s\geq0$.
Since $\chi_2=1-\chi$ is increasing and $r^2=\max\sigma(WW^*)$,
functional calculus gives
\[
\norm{V}_{\op}^2=\norm{\chi_2(WW^*)}_{\op}
=\chi_2(r^2)=\frac{r^2}{(\sqrt{r^2+1/4}+1/2)^2},
\]
which proves~\eqref{eq:contraction-bound}. The spectral endpoint
need not be an eigenvalue, and the argument requires neither
normality nor compactness of $W$. We have thus obtained a strict
contraction $V$ satisfying $\Phi(V)=W$. Conversely, if
$\Phi(V)=W$, then $\Omega_V=VV^*$ satisfies
$WW^*=\Omega_V(I-\Omega_V)^{-2}$. The scalar function
$q\mapsto q/(1-q)^2$ is a strictly increasing bijection from $[0,1)$
onto $[0,\infty)$. It determines $\Omega_V$ uniquely from $WW^*$,
and then $V=(I-\Omega_V)W$ is unique. This proves bijectivity.

For the Schatten norm bounds we use a resolvent representation.
For the odd function $\psi$ defined in~\eqref{eq:trajectory-psi}, we have
\begin{equation}\label{eq:psi-resolvent-average}
\psi(t)=\frac4\pi\int_0^{\pi/2}\cos^2\theta\,
           \frac{t}{1+4t^2\sin^2\theta}\,\dd\theta .
\end{equation}
Indeed, the substitution $u=\tan\theta$ reduces the right-hand side to
$(4t/\pi)\int_0^\infty [(1+u^2)(1+(1+4t^2)u^2)]^{-1}\dd u
=2t/(1+\sqrt{1+4t^2})$.

For a bounded self-adjoint operator $D$, write $h_s(D)=D(I+s^2D^2)^{-1}$.
On the complexification of the Hilbert space, for $s>0$,
\[
h_s(D)=\frac{(I-isD)^{-1}-(I+isD)^{-1}}{2is}.
\]
Each resolvent has operator norm at most one. If $D_1-D_0\in\cS_p$,
the resolvent identity gives
$\norm{(I\pm isD_1)^{-1}-(I\pm isD_0)^{-1}}_{\cS_p}
 \le s\norm{D_1-D_0}_{\cS_p}$.
Consequently $\norm{h_s(D_1)-h_s(D_0)}_{\cS_p}\le\norm{D_1-D_0}_{\cS_p}$,
also at $s=0$ since $h_0(D)=D$. The difference is continuous in
$\cS_p$ for $s>0$ by the same resolvent identity.
By functional calculus, \eqref{eq:psi-resolvent-average} expresses
$\psi(D)$ as an average of $h_{2\sin\theta}(D)$ with respect to the
probability measure $(4/\pi)\cos^2\theta\,\dd\theta$. The same bound
therefore holds for $\psi(D_1)-\psi(D_0)$.

On $H\oplus H$ apply this estimate to the self-adjoint operators
$\widehat W_i=\left(\begin{smallmatrix}0&W_i\\W_i^*&0\end{smallmatrix}\right)$.
Since $\psi(t)=t\chi(t^2)$, functional calculus gives
$\psi(\widehat W_i)=\widehat{\Psi(W_i)}$.
For $U\in\cS_p$, $\norm{\widehat U}_{\cS_p}=2^{1/p}\norm U_{\cS_p}$.
Cancelling this factor proves~\eqref{eq:HS-bound}. To see that the
constant is sharp, take $W_0=0$ and $W_1=tP$ for a rank-one orthogonal
projection $P$. The ratio of the two norms tends to $\psi'(0)=1$
as $t\downarrow0$.
\end{proof}

\subsection{The domain of the log-determinant}
\label{subsubsec:determinant-domain}

Let $E$ be a real separable Hilbert space. In the application,
$E=H\times H$ with the inner product of Section~\ref{subsec:notation}.
Consider the real Hilbert space
\[
\cS_2^{\mathrm{sa}}(E)
=\{S\in\cS_2(E):S=S^*\},
\qquad
\langle X,Y\rangle_{\cS_2}=\Tr(XY)\quad(X,Y\in\cS_2^{\mathrm{sa}}(E)),
\]
and its open convex subset
\[
\mathcal U_2(E)
=\{S\in\cS_2^{\mathrm{sa}}(E):
I+S\geq cI\text{ for some }c>0\}.
\]
Openness follows from the stability of the lower bound under
small Hilbert--Schmidt perturbations. Indeed, if $I+S\ge cI$ for
some $c>0$ and $\Xi=\Xi^*$ with $\|\Xi\|_{\cS_2}<c/2$, then
\[
\Xi\ge-\|\Xi\|_{\op}I
\ge-\|\Xi\|_{\cS_2}I,
\]
and therefore
\[
I+S+\Xi
\ge
(c-\|\Xi\|_{\op})I
\ge
\frac c2 I>0.
\]
Hence
\[
B_{\cS_2^{\mathrm{sa}}}
\left(S,\frac c2\right)
\subseteq\mathcal U_2(E).
\]
For convexity, take $S_0,S_1\in\mathcal U_2(E)$ with
\[
I+S_i\geq c_iI,
\qquad c_i>0,
\qquad i=0,1.
\]
Then, for every $t\in[0,1]$,
\[
\begin{aligned}
I+(1-t)S_0+tS_1
&=(1-t)(I+S_0)+t(I+S_1)\\
&\geq\bigl((1-t)c_0+tc_1\bigr)I>0.
\end{aligned}
\]
The whole segment thus lies in $\mathcal U_2(E)$.

On this domain define the real-valued functional
\[
\mathcal F_2:\mathcal U_2(E)\rightarrow\mathbb R,
\qquad
\mathcal F_2(S):=\log\detTwo(I+S).
\]
Here $\detTwo$ is the Hilbert--Carleman determinant
of~\eqref{eq:det2}, defined even when $S$ fails to be trace class.

The Fr\'echet differential $D\mathcal F_2(S)$, if it exists, is a
bounded real-linear functional on $\cS_2^{\mathrm{sa}}(E)$ satisfying
\[
\mathcal F_2(S+\Xi)
=\mathcal F_2(S)+D\mathcal F_2(S)[\Xi]
+o(\norm\Xi_{\cS_2}).
\]
Its second differential is the bounded bilinear form defined by
\[
D^2\mathcal F_2(S)[\Xi_1,\Xi_2]
=\left.\frac{\mathrm d}{\mathrm dt}
D\mathcal F_2(S+t\Xi_2)[\Xi_1]\right|_{t=0},
\]
when the first differential is itself Fr\'echet differentiable.
We use the operator norms of these linear and bilinear forms.
The directions $\Xi_i$ are self-adjoint here. In the application
it is the block perturbation that is self-adjoint, even when the
underlying perturbation of the correlation is arbitrary.

\subsection{Fr\'echet derivatives of the log-determinant}
\label{subsubsec:determinant-theorem}
For the determinant and its G\^ateaux differentiability,
see \cite[Section~2.4, p.~1864]{WaghmareMasakPanaretos2023}
and the accompanying supplementary material.
We give the Fr\'echet derivatives and the remainder estimate used
in the main text.

\begin{theorem}[Hilbert--Carleman log-determinant calculus]
\label{thm:det2-calculus}
The functional $\mathcal F_2$ is twice continuously Fr\'echet
differentiable on $\mathcal U_2(E)$ in the Hilbert--Schmidt norm.
For $S\in\mathcal U_2(E)$ and
$\Xi,\Xi_1,\Xi_2\in\cS_2^{\mathrm{sa}}(E)$,
\[
\begin{aligned}
D\mathcal F_2(S)[\Xi]
&=\Tr\!\left[\bigl((I+S)^{-1}-I\bigr)\Xi\right],\\
D^2\mathcal F_2(S)[\Xi_1,\Xi_2]
&=-\Tr\!\left[(I+S)^{-1}\Xi_1(I+S)^{-1}\Xi_2\right].
\end{aligned}
\]
The first differential is represented by the Hilbert--Schmidt
gradient
\[
\nabla\mathcal F_2(S)=(I+S)^{-1}-I\in\cS_2^{\mathrm{sa}}(E).
\]
If $I+S+t\Xi\geq\delta I$ for $0\leq t\leq1$, with $\delta>0$, then
\[
\left|\mathcal F_2(S+\Xi)-\mathcal F_2(S)
-D\mathcal F_2(S)[\Xi]\right|
\leq\frac{1}{2\delta^2}\norm\Xi_{\cS_2}^2.
\]
In particular, for a $C^1$ curve $\Delta(t)$ in $\mathcal U_2(E)$,
where differentiability is in $\cS_2(E)$,
\begin{equation}\label{eq:det2-derivative}
\frac{\mathrm d}{\mathrm dt}\log\detTwo(I+\Delta(t))
=\Tr\!\left[
\bigl((I+\Delta(t))^{-1}-I\bigr)\dot\Delta(t)
\right].
\end{equation}
If $\Delta$ is $C^2$, then
\[
\begin{aligned}
\frac{\mathrm d^2}{\mathrm dt^2}\mathcal F_2(\Delta(t))
={}&D^2\mathcal F_2(\Delta(t))[\dot\Delta(t),\dot\Delta(t)]\\
&+D\mathcal F_2(\Delta(t))[\ddot\Delta(t)].
\end{aligned}
\]
For an affine curve, the last term is zero.
\end{theorem}
\begin{proof}
The first step is to bring out the cancellation that makes
$\log(I+S)-S$ trace class. For $s>-1$ we have
\[
\log(1+s)-s=-\int_0^1\frac{us^2}{1+us}\dd u.
\]
By functional calculus, for $S\in\mathcal U_2(E)$,
\[
\log(I+S)-S=-\int_0^1uS^2(I+uS)^{-1}\dd u.
\]
If $I+S\geq cI$, then $I+uS=(1-u)I+u(I+S)$ is bounded below by
$\min(1,c)I$ for all $u\in[0,1]$. Hence
\[
\norm{uS^2(I+uS)^{-1}}_{\cS_1}
\leq u\min(1,c)^{-1}\norm S_{\cS_2}^2.
\]
For fixed $S$, the resolvent is continuous in $u$ in operator norm,
so the integrand is continuous in trace norm. The integral therefore
exists as a Bochner integral in $\cS_1(E)$, and we may take its trace.
By the spectral theorem and~\eqref{eq:det2},
\[
\mathcal F_2(S)
=\Tr\bigl[\log(I+S)-S\bigr]
=-\int_0^1u\Tr\bigl[S^2(I+uS)^{-1}\bigr]\dd u.
\]
It is essential here to take the trace of the difference, since
neither term need be trace class on its own.

\smallskip
We first differentiate the two factors in the integrand, keeping
track of the norms in which the remainders are controlled. For
$u\in[0,1]$ put
\[
\begin{aligned}
\mathsf q:\cS_2^{\mathrm{sa}}(E)&\rightarrow\cS_1(E),
&\mathsf q(S)&:=S^2,\\
\mathsf r_u:\mathcal U_2(E)&\rightarrow\cL(E),
&\mathsf r_u(S)&:=(I+uS)^{-1}.
\end{aligned}
\]
Both domains carry the Hilbert--Schmidt norm. On the ranges we
use the trace norm and the operator norm, respectively. Throughout,
$\Xi\in\cS_2^{\mathrm{sa}}(E)$ is small enough that
$S+\Xi\in\mathcal U_2(E)$.
For the square map,
\[
\mathsf q(S+\Xi)-\mathsf q(S)
=
S\Xi+\Xi S+\Xi^2,
\]
and
\[
\|\Xi^2\|_{\cS_1}
\leq
\|\Xi\|_{\cS_2}^2.
\]
Hence
\[
D\mathsf q(S)[\Xi]
=
S\Xi+\Xi S.
\]

For the second factor we use the resolvent identity
\[
\mathsf r_u(S+\Xi)-\mathsf r_u(S)
=
-u\,\mathsf r_u(S)\Xi\mathsf r_u(S+\Xi).
\]
A second application gives the exact remainder
\[
\begin{aligned}
&\mathsf r_u(S+\Xi)-\mathsf r_u(S)
+u\,\mathsf r_u(S)\Xi\mathsf r_u(S)\\
&\qquad
=
u^2\mathsf r_u(S)\Xi\mathsf r_u(S)
\Xi\mathsf r_u(S+\Xi).
\end{aligned}
\]
Thus, in a neighbourhood where the resolvents have operator norm
at most $\delta^{-1}$,
\[
\norm{
\mathsf r_u(S+\Xi)-\mathsf r_u(S)
+u\,\mathsf r_u(S)\Xi\mathsf r_u(S)
}_{\cS_1}
\leq
u^2\delta^{-3}\norm\Xi_{\cS_2}^2.
\]
In particular,
\[
D\mathsf r_u(S)[\Xi]
=
-u\,\mathsf r_u(S)\Xi\mathsf r_u(S).
\]

\smallskip
It remains to justify differentiation under the integral. Write
the integrand as
\[
\mathsf g_u:\mathcal U_2(E)\rightarrow\cS_1(E),
\qquad
\mathsf g_u(S)
:=
uS^2(I+uS)^{-1}
=
u\,\mathsf q(S)\mathsf r_u(S).
\]
By the product rule,
\[
\begin{aligned}
D\mathsf g_u(S)[\Xi]
={}&
u(S\Xi+\Xi S)\mathsf r_u(S)\\
&-
u^2S^2\mathsf r_u(S)
\Xi\mathsf r_u(S).
\end{aligned}
\]
To control the remainder uniformly in $u$, fix $S$ with
$I+S\geq cI$, restrict to $\norm{\Xi}_{\cS_2}<c/2$, and set
\[
\delta:=\min\{1,c/2\}.
\]
For every $u,t\in[0,1]$,
\[
I+u(S+t\Xi)
=
(1-u)I+u(I+S+t\Xi)
\geq\delta I.
\]
All resolvents along the segment $S+t\Xi$ thus have operator norm
at most $\delta^{-1}$, uniformly in $u$ and $t$. In particular,
\[
\norm{D\mathsf g_u(S)[\Xi]}_{\cS_1}
\leq
\left(
2u\delta^{-1}\norm S_{\cS_2}
+
u^2\delta^{-2}\norm S_{\cS_2}^2
\right)
\norm\Xi_{\cS_2}.
\]
For the remainder, abbreviate
$r:=\mathsf r_u(S)$ and $r_+:=\mathsf r_u(S+\Xi)$.
The preceding identities give the exact expansion
\[
\begin{aligned}
&\mathsf g_u(S+\Xi)-\mathsf g_u(S)
-D\mathsf g_u(S)[\Xi]\\
&\qquad=
u\Xi^2r_+
-u^2(S\Xi+\Xi S)r\Xi r_+
+u^3S^2r\Xi r\Xi r_+.
\end{aligned}
\]
Since $\norm r_{\op},\norm{r_+}_{\op}\leq\delta^{-1}$,
the trace-ideal inequalities yield
\[
\begin{aligned}
&\norm{
\mathsf g_u(S+\Xi)-\mathsf g_u(S)
-D\mathsf g_u(S)[\Xi]
}_{\cS_1}\\
&\qquad\leq
\left(
u\delta^{-1}
+2u^2\delta^{-2}\norm S_{\cS_2}
+u^3\delta^{-3}\norm S_{\cS_2}^2
\right)
\norm\Xi_{\cS_2}^2.
\end{aligned}
\]
The coefficients of $\norm\Xi_{\cS_2}$ and $\norm\Xi_{\cS_2}^2$
in these two bounds are integrable over $[0,1]$. Hence the integral
is Fr\'echet differentiable in trace norm, with differential obtained
by integrating $D\mathsf g_u(S)$. By continuity of the trace on
$\cS_1(E)$,
\[
\begin{aligned}
D\mathcal F_2(S)[\Xi]
&=
-\int_0^1
\Tr\!\left[
\left(
2uS(I+uS)^{-1}
-u^2S^2(I+uS)^{-2}
\right)\Xi
\right]\dd u.
\end{aligned}
\]
Here we have used cyclicity of the trace and the fact that $S$
commutes with $(I+uS)^{-1}$.

The integral now simplifies, since
\[
\frac{\mathrm d}{\mathrm du}
\left[
u^2S(I+uS)^{-1}
\right]
=
2uS(I+uS)^{-1}
-u^2S^2(I+uS)^{-2}.
\]
Integration over $u\in[0,1]$ therefore yields
\[
\begin{aligned}
D\mathcal F_2(S)[\Xi]
&=
-\Tr\!\left[S(I+S)^{-1}\Xi\right]\\
&=
\Tr\!\left[
\bigl((I+S)^{-1}-I\bigr)\Xi
\right].
\end{aligned}
\]
Since
\[
(I+S)^{-1}-I
=
-S(I+S)^{-1}
\in\cS_2^{\mathrm{sa}}(E),
\]
this identifies the Hilbert--Schmidt gradient as
\[
\nabla\mathcal F_2(S)
=
(I+S)^{-1}-I.
\]
For the second differential we need only differentiate the
gradient. The resolvent identity at $u=1$ gives
\[
D\bigl(S\mapsto\nabla\mathcal F_2(S)\bigr)(S)[\Xi_2]
=-(I+S)^{-1}\Xi_2(I+S)^{-1}.
\]
The quadratic remainder was controlled in trace norm, hence also
in Hilbert--Schmidt norm. Pairing with $\Xi_1$ yields
\[
\begin{aligned}
D^2\mathcal F_2(S)[\Xi_1,\Xi_2]
&=-\Tr\!\left[(I+S)^{-1}\Xi_2(I+S)^{-1}\Xi_1\right]\\
&=-\Tr\!\left[(I+S)^{-1}\Xi_1(I+S)^{-1}\Xi_2\right].
\end{aligned}
\]
The last equality follows by cyclicity of the trace and exhibits
the symmetry of the Hessian. For $I+S\geq cI$,
\[
\bigl|D^2\mathcal F_2(S)[\Xi_1,\Xi_2]\bigr|
\leq c^{-2}\norm{\Xi_1}_{\cS_2}\norm{\Xi_2}_{\cS_2}.
\]
The resolvent identity also gives quantitative bounds on continuity.
Indeed, if $I+S_i\geq\delta I$ for $i=0,1$, then
\[
\begin{aligned}
\norm{D\mathcal F_2(S_1)-D\mathcal F_2(S_0)}
&\leq\delta^{-2}\norm{S_1-S_0}_{\cS_2},\\
\norm{D^2\mathcal F_2(S_1)-D^2\mathcal F_2(S_0)}
&\leq2\delta^{-3}\norm{S_1-S_0}_{\cS_2}.
\end{aligned}
\]
Here the norms on the left are those of linear and bilinear forms,
respectively. For the second estimate, vary one inverse factor at a
time and apply the trace ideal inequality to each term.

On a segment with $I+S+t\Xi\geq\delta I$, the fundamental theorem
of calculus now gives
\[
\begin{aligned}
&\mathcal F_2(S+\Xi)-\mathcal F_2(S)
-D\mathcal F_2(S)[\Xi]\\
&\quad=\int_0^1\Tr\!\left[
\left((I+S+t\Xi)^{-1}-(I+S)^{-1}\right)\Xi
\right]\dd t.
\end{aligned}
\]
The resolvent difference has Hilbert--Schmidt norm at most
$t\delta^{-2}\norm\Xi_{\cS_2}$, so the absolute value of this integral
is at most $\norm\Xi_{\cS_2}^2/(2\delta^2)$.
This proves the remainder estimate and completes the proof of
twice continuous differentiability. For a differentiable curve
$\Delta:(a,b)\to\mathcal U_2(E)$, the chain rule gives
\[
\frac{\mathrm d}{\mathrm d t}\mathcal F_2(\Delta(t))
=
D\mathcal F_2(\Delta(t))[\dot\Delta(t)].
\]
This is~\eqref{eq:det2-derivative}. If $\Delta$ is twice
differentiable, a second application gives
\[
\frac{\mathrm d^2}{\mathrm d t^2}\mathcal F_2(\Delta(t))
=
D^2\mathcal F_2(\Delta(t))
[\dot\Delta(t),\dot\Delta(t)]
+
D\mathcal F_2(\Delta(t))[\ddot\Delta(t)].
\]
The second term accounts for the variation of the direction
$\dot\Delta(t)$. Along an affine curve $\Delta(t)=S+t\Xi$ this
direction is constant, leaving only the Hessian term.
\end{proof}

\section{Integrable changes of reference and entropy projection}
\subsection{Invariance under marginal reweighting}
\label{app:reference-change}

\begin{proof}[Proof of Lemma~\ref{lem:marginal}]
The strictly positive density implies $Q_1\sim Q_0$.
If $\pi\not\ll Q_0$, then also $\pi\not\ll Q_1$ and both relative
entropies in~\eqref{eq:marginal-invariance} are infinite, while all
other terms are finite.

Suppose that $\pi\ll Q_0$. Put
\[
\ell_0(x,y)=\log a(x)+\log b(y)-\log Z_0.
\]
The marginal constraints give
\[
\int|\ell_0|\dd\pi
\leq\int|\log a|\dd\mu+\int|\log b|\dd\nu+|\log Z_0|<\infty.
\]
The Radon--Nikodym chain rule therefore yields
\[
\log\frac{\mathrm d\pi}{\mathrm dQ_1}
=\log\frac{\mathrm d\pi}{\mathrm dQ_0}-\ell_0
\qquad\pi\text{-almost surely}.
\]
This equality can be integrated even when the relative entropy is
infinite. Indeed, if $r=\mathrm d\pi/\mathrm dQ_0$ and
$w=\log r$ on the set of full $\pi$-measure where $r>0$, then
\[
\int w^-\dd\pi
=\int_{\{0<r<1\}}-r\log r\dd Q_0\leq e^{-1}.
\]
Moreover,
\[
(w-\ell_0)^-\leq w^-+|\ell_0|,
\qquad
w^+\leq(w-\ell_0)^++|\ell_0|.
\]
Thus subtracting $\ell_0$ preserves integrability of the negative
part and any divergence of the positive part. Integrating the
chain-rule identity and using
\[
\int\ell_0\dd\pi
=\int\log a\dd\mu+\int\log b\dd\nu-\log Z_0
\]
proves~\eqref{eq:marginal-invariance} in $[0,+\infty]$.
\end{proof}

\subsection{Bilinear tilts and Gaussian representatives}
\label{app:bilinear-reference-change}

\begin{proof}[Proof of~\eqref{eq:change-reference}]
Set
\[
\ell(x,y)=f(x)+g(y)+\langle x,Ty\rangle-\log Z.
\]
The standing assumptions and~\eqref{eq:bilinear-integrability} give
\[
\int|\ell|\dd\pi
\leq\int|f|\dd\mu+\int|g|\dd\nu
 +\norm T_{\op}\sqrt{\Tr A\,\Tr B}+|\log Z|<\infty.
\]
Since $Q\sim\gamma_R$, if $\pi\not\ll\gamma_R$ then
$\pi\not\ll Q$. Both entropies in~\eqref{eq:change-reference}
are then infinite and the correction is finite.

If $\pi\ll\gamma_R$, then also $\pi\ll Q$, and
\[
\log\frac{\mathrm d\pi}{\mathrm dQ}
=\log\frac{\mathrm d\pi}{\mathrm d\gamma_R}-\ell
\qquad\pi\text{-almost surely}.
\]
As in the proof of Lemma~\ref{lem:marginal}, the log-likelihood
ratio on the right has integrable negative part. Since $\ell\in L^1(\pi)$,
we may again integrate in the extended sense. Using the prescribed
marginals gives
\[
\begin{aligned}
\KL(\pi\|Q)
&=\KL(\pi\|\gamma_R)
 -\int f\dd\mu-\int g\dd\nu
 -\int\langle x,Ty\rangle\dd\pi+\log Z\\
&=\KL(\pi\|\gamma_R)
 -\int\langle x,Ty\rangle\dd\pi+\kappa.
\end{aligned}
\]
This proves~\eqref{eq:change-reference}. In particular,
\[
\KL(\pi\|Q)<\infty \quad\Longleftrightarrow\quad \KL(\pi\|\gamma_R)<\infty.
\qedhere
\]
\end{proof}

\begin{proof}[Gaussianity of the representative~\eqref{eq:gaussian-representative}]
For $z=(x,y)\in E=H\times H$ and $\tau\geq\norm T_{\op}/2$,
the exponent in~\eqref{eq:gaussian-representative} takes the form
$-\tfrac12\langle z,M_Tz\rangle$, where
\[
M_T=\begin{pmatrix}2\tau I&-T\\-T^*&2\tau I\end{pmatrix}
\geq0.
\]
Let $(p_n)$ be an increasing sequence of finite-rank orthogonal
projections on $E$ converging strongly to $I$. Tilting $\gamma_R$
by $e^{-\langle p_nz,M_Tp_nz\rangle/2}$ and normalising gives a
centred Gaussian law. Indeed, it suffices to apply finite-dimensional
Gaussian integration jointly to $p_nz$ and any finite collection of
continuous linear functionals of $z$.
The weights lie in $(0,1]$ and converge pointwise to
$e^{-\langle z,M_Tz\rangle/2}$.
By dominated convergence the normalised laws converge in total
variation to $\rho_T$. Since centred Gaussian laws are closed under
weak convergence, $\rho_T$ is centred Gaussian as well.
\end{proof}

\subsection{Existence and uniqueness by entropy projection}
\label{app:cost-projection}

We can establish existence and uniqueness independently of the
explicit solution by absorbing the cost into the reference. For
$\eps>0$ put
\[
\begin{aligned}
Z_\eps^{\mathrm{cost}}
&:=\int_{H\times H}e^{-\norm{x-y}^2/(2\eps)}\dd Q(x,y),\\
\widehat Q_\eps(\mathrm d x,\mathrm d y)
&:=\frac{e^{-\norm{x-y}^2/(2\eps)}}{Z_\eps^{\mathrm{cost}}}
Q(\mathrm d x,\mathrm d y).
\end{aligned}
\]
The exponential is strictly positive and at most one, so
$0<Z_\eps^{\mathrm{cost}}\leq1$ and
$\widehat Q_\eps\sim Q\sim\gamma_R$.
Since the quadratic cost is finite for every $\pi\in\Pi(\mu,\nu)$,
we have, as an identity in $[0,+\infty]$,
\[
\mathcal E_{\eps,Q}(\pi)
=2\eps\KL(\pi\|\widehat Q_\eps)-2\eps\log Z_\eps^{\mathrm{cost}}.
\]
This is the calculation in~\eqref{eq:bridge-cost-tilt} with
$E=G=H\times H$, $L$ the identity, $\mathsf R=Q$ and
$c(x,y)=\norm{x-y}^2$. It applies equally to non-Gaussian
references. Thus~\eqref{eq:problem} amounts to minimising
$\KL(\pi\|\widehat Q_\eps)$ over $\Pi(\mu,\nu)$.
We recall the following result~\cite[Theorem~1.10(a)]{Nutz2022}.

\begin{theorem}[Existence and uniqueness of the entropy projection]\label{thm:entropy-projection}
Let $\mathsf R$ be a probability measure on a measurable space
$(\Omega,\mathcal F)$. Suppose that $\mathcal Q\subseteq\mathcal P(\Omega)$
is convex and closed in total variation, with
\[
\mathcal Q_{\mathrm{fin}}
:=
\{P\in\mathcal Q:\KL(P\|\mathsf R)<\infty\}
\neq\varnothing.
\]
Then there exists a unique $P_*\in\mathcal Q$ such that
\[
\KL(P_*\|\mathsf R)
=
\inf_{P\in\mathcal Q}\KL(P\|\mathsf R)
\in[0,\infty).
\]
Moreover, $P\ll P_*$ for every $P\in\mathcal Q_{\mathrm{fin}}$.
In particular, if there exists
$P\in\mathcal Q_{\mathrm{fin}}$ with $P\sim\mathsf R$,
then $P_*\sim\mathsf R$.
\end{theorem}

In our setting we take
\[
\Omega=H\times H,\qquad
\mathcal Q=\Pi(\mu,\nu),\qquad
\mathsf R=\widehat Q_\eps.
\]
The coupling class is convex and closed in total variation,
since taking marginals preserves convergence in total variation.
To see that $\mathcal Q_{\mathrm{fin}}$ is nonempty, we need look
no further than the Gaussian core. Indeed, $\gamma_R\in\Pi(\mu,\nu)$
and
\[
\begin{aligned}
\KL(\gamma_R\|\widehat Q_\eps)
={}&\KL(\gamma_R\|Q)
+\frac{1}{2\eps}
  \int_{H\times H}\norm{x-y}^2\dd\gamma_R(x,y)\\
&+\log Z_\eps^{\mathrm{cost}}.
\end{aligned}
\]
The first term is finite by the change of reference in
Section~\ref{sec:reduction}. The integral is finite by the marginal
second moments, and $0<Z_\eps^{\mathrm{cost}}\leq1$. Thus
\[
\KL(\gamma_R\|\widehat Q_\eps)<\infty,
\]
so $\gamma_R\in\mathcal Q_{\mathrm{fin}}$.

Theorem~\ref{thm:entropy-projection} therefore gives a unique
minimiser of~\eqref{eq:problem}. Since $\gamma_R\sim\widehat Q_\eps$,
the same theorem ensures that the minimiser is equivalent to
$\widehat Q_\eps$, hence also to $Q$.

This argument leaves open the form of the minimiser.
Theorem~\ref{thm:main} establishes its Gaussianity and gives explicit
expressions for its covariance and the minimum value.

\subsection{The projection identity}
\label{app:projection-identity}

\begin{proof}[Proof of Proposition~\ref{prop:approx-gap}]
Fix $t\geq0$. The argument of $\Psi$ in the definition of $V^{(t)}$
differs from $\Phi(R)$ by
$K_T+tK\in\cS_1(H)\subset\cS_2(H)$. Since $\Psi(\Phi(R))=R$,
Lemma~\ref{lem:inverse} proves $V^{(t)}\in\mathfrak V_R$, including
at $t=0$. Lemma~\ref{lem:classification} and~\eqref{eq:change-reference}
then give $\KL(\pi^{(t)}\|Q)<\infty$, and therefore
$\widehat{\mathcal E}_{t,Q}(\pi^{(t)})<\infty$.

We first establish the identity for Gaussian couplings.
For $V\in\mathfrak V_R$ put
\[
j_t(V)=\kappa+\frac t2(\Tr A+\Tr B)
-\Tr\bigl((K_T+tK)^*V\bigr)
-\tfrac12\log\detTwo\Theta_R(V).
\]
Thus $j_t(V)=\widehat{\mathcal E}_{t,Q}(\gamma_V)$. With these
coefficients the first variation in
Proposition~\ref{prop:reduced-calculus} becomes
\[
Dj_t(V)[\Xi]
=\Tr\bigl[(\Phi(V)-\Phi(R)-K_T-tK)^*\Xi\bigr],
\]
so $Dj_t(V^{(t)})=0$. To compare the objective gap with the
relative entropy, put $\Xi=V-V^{(t)}$ and follow the segment
$V_s=V^{(t)}+s\Xi$, $0\leq s\leq1$. The two functions
\[
s\longmapsto j_t(V_s)-j_t(V^{(t)}),\qquad
s\longmapsto\KL(\gamma_{V_s}\|\pi^{(t)})
\]
vanish at $0$, have zero derivative there, and have the same second
derivative
\[
\frac12
\norm{P_{V_s}^{-1/2}\wh\Xi P_{V_s}^{-1/2}}_{\cS_2}^2.
\]
For the second function, apply Lemma~\ref{lem:classification} with
reference correlation $V^{(t)}$ and use Theorem~\ref{thm:det2-calculus},
observing that $\Theta_{V^{(t)}}(V_s)=I$ at $s=0$.
As in the proof of Proposition~\ref{prop:reduced-calculus}, the
segment has a common positive normalised gap, so both functions
are twice continuously differentiable. Integrating twice gives
\[
j_t(V)-j_t(V^{(t)})=\KL(\gamma_V\|\pi^{(t)}).
\]

Now let $\pi\in\Pi(\mu,\nu)$ with $V_\pi\in\mathfrak V_R$.
Applying Lemma~\ref{lem:projection} first with reference $\gamma_R$
and then with reference $\pi^{(t)}$, and using the change of
reference~\eqref{eq:change-reference} in the first case, gives
\[
\begin{aligned}
\widehat{\mathcal E}_{t,Q}(\pi)
&=j_t(V_\pi)+\KL(\pi\|\gamma_{V_\pi}),\\
\KL(\pi\|\pi^{(t)})
&=\KL(\pi\|\gamma_{V_\pi})
 +\KL(\gamma_{V_\pi}\|\pi^{(t)}).
\end{aligned}
\]
Combining these identities with the Gaussian case proves
\eqref{eq:approx-exact-gap} even when $\KL(\pi\|\gamma_{V_\pi})=+\infty$.

If $V_\pi\notin\mathfrak V_R$, Lemmas~\ref{lem:classification}
and~\ref{lem:projection}, together with~\eqref{eq:change-reference},
give $\KL(\pi\|Q)=+\infty$. Thus
$\widehat{\mathcal E}_{t,Q}(\pi)=+\infty$ even at $t=0$.
Since $\gamma_{V_\pi}\perp\gamma_R\sim\pi^{(t)}$, a further
application of Lemma~\ref{lem:projection} gives
$\KL(\pi\|\pi^{(t)})=+\infty$ as well.
At $t=0$, \eqref{eq:approx-exact-gap} identifies $\pi^{(0)}$ as the
unique entropy projection, since relative entropy vanishes only for
equal measures.
\end{proof}

\section{Finite-rank reference design}
\label{app:design}

\begin{proof}[Proof of Proposition~\ref{prop:approximate-design}]
Since $V_\star-R\in\cS_2$, the resolvent identity gives
\[
P_{V_\star}^{-1}-P_R^{-1}
=-P_{V_\star}^{-1}(\wh{V_\star}-\wh R)P_R^{-1}\in\cS_2(H\times H).
\]
By~\eqref{eq:block-inverse}, its upper right block is
$-\Phi(V_\star)+\Phi(R)$. As $K\in\cS_1$, it follows that
$\Delta_\star\in\cS_2$. The Hilbert--Schmidt expansion in the two
orthonormal bases gives
\begin{equation}\label{eq:design-tail}
\norm{\Delta_n-\Delta_\star}_{\cS_2}^2
=\sum_{\substack{i,j\geq1\\i>n\ \mathrm{or}\ j>n}}
\abs{\delta_{ij}}^2\rightarrow0.
\end{equation}
For each $n$, the sum in~\eqref{eq:finite-rank-interaction} is finite
and the denominators are positive. Multiplication in the two eigenbases
gives $A^{1/2}T_nB^{1/2}=\Delta_n$. The normalisation argument of
Proposition~\ref{prop:exact-design} applies to each $T_n$ separately,
irrespective of whether their norms remain bounded.
Theorem~\ref{thm:main} then gives
\eqref{eq:designed-optimizers} and $V_n\in\mathfrak V_R$.

Put $W_n=\Phi(R)+K/\eps+\Delta_n$ and
$W_\star=\Phi(V_\star)=\Phi(R)+K/\eps+\Delta_\star$.
Applying~\eqref{eq:HS-bound} to $W_n,W_\star$ proves
\eqref{eq:design-correlation-error}. The ideal product inequality gives
\[
\norm{A^{1/2}(V_n-V_\star)B^{1/2}}_{\cS_1}
\leq\norm{A^{1/2}}_{\cS_2}\norm{B^{1/2}}_{\cS_2}
     \norm{V_n-V_\star}_{\op},
\]
and $\norm{\cdot}_{\op}\leq\norm{\cdot}_{\cS_2}$ proves
\eqref{eq:design-covariance-error}.

It remains to determine the behaviour of the interaction norms.
For $\ell\geq n$ the coefficients give $T_n=p_n^A T_\ell p_n^B$,
so $\norm{T_n}_{\op}$ is nondecreasing.
If these norms are bounded by $m_0$, then for all $h,k\in H$,
\[
\abs{\langle h,\Delta_n k\rangle}
=\abs{\langle A^{1/2}h,T_nB^{1/2}k\rangle}
\leq m_0\norm{A^{1/2}h}\norm{B^{1/2}k}.
\]
Passing to the limit using~\eqref{eq:design-tail} proves the exact
criterion~\eqref{eq:design-weighted-bound}. Conversely, if the exact
interaction $T$ exists, the coefficient formula gives
$T_n=p_n^A Tp_n^B$. Hence $\norm{T_n}_{\op}\leq\norm T_{\op}$ and
$T_nz\to Tz$ for every $z\in H$. Taking the supremum over unit
vectors gives $\norm{T_n}_{\op}\uparrow\norm T_{\op}$. In the
absence of an exact interaction, the norms are unbounded and
therefore increase to $+\infty$.
\end{proof}

\section{Convergence under finite-dimensional projection}
\label{app:basis-convergence}
We use the notation of Section~\ref{sec:finite-limit}. The main
point is to control the normalisation of the projected
cross-covariance in~\eqref{eq:limit-correlation} as the dimension
increases.

\subsection{The projected covariances and correlations}

The square root of the zero extension of $A_n$ is
$\widetilde A_n^{1/2}=i_nA_n^{1/2}i_n^*$, and likewise for $B_n$.

\begin{lemma}[Covariance convergence and uniform reference gap]
\label{lem:finite-data-convergence}
The projected data satisfy
\[
\widetilde A_n\to A,\qquad
\widetilde B_n\to B,\qquad
\widetilde\Sigma_{R,n}\to\Sigma_R
\quad\text{in trace norm},
\]
and
\begin{equation}\label{eq:finite-sqrt-limit}
\widetilde A_n^{1/2}\to A^{1/2},\qquad
\widetilde B_n^{1/2}\to B^{1/2}
\quad\text{in }\cS_2(H).
\end{equation}
Moreover,
\begin{equation}\label{eq:finite-reference-coordinates}
\norm{R_n}_{\op}\leq r:=\norm R_{\op}<1,
\qquad
\widetilde R_n\to R,\quad\widetilde R_n^*\to R^*
\quad\text{strongly}.
\end{equation}
\end{lemma}
\begin{proof}
Since $A^{1/2}$ is Hilbert--Schmidt and $p_n\to I$ strongly,
\[
\norm{\widetilde A_n-A}_{\cS_1}
\leq
\bigl(\norm{p_nA^{1/2}}_{\cS_2}+\norm{A^{1/2}}_{\cS_2}\bigr)
\norm{(I-p_n)A^{1/2}}_{\cS_2}\to0.
\]
The last convergence follows by dominated convergence in the
Hilbert--Schmidt series. The same argument applies to $B$, and to
$\Sigma_R$ with projections $\boldsymbol i_n\boldsymbol i_n^*$.

To pass to square roots, suppose more generally that covariances
$Y_n$ converge to $Y$ in trace norm. Functional calculus gives
$Y_n^{1/2}\to Y^{1/2}$ in operator norm, while
$\Tr Y_n\to\Tr Y$ gives convergence of their Hilbert--Schmidt norms.
Testing first against finite-rank operators and then using density
and the uniform bound on these norms gives weak convergence in
$\cS_2$. Convergence of the norms makes it strong. This proves
\eqref{eq:finite-sqrt-limit} and will apply equally to the joint
covariances.

To control the inverse square roots in $R_n$, introduce the
operators on $H$ given by
\[
J_{A,n}:=i_nA_n^{-1/2}i_n^*A^{1/2},\qquad
J_{B,n}:=i_nB_n^{-1/2}i_n^*B^{1/2}.
\]
Direct multiplication gives
\[
J_{A,n}J_{A,n}^*=p_n,\qquad \norm{J_{A,n}}_{\op}\leq1,
\qquad J_{A,n}^*\widetilde A_n^{1/2}=A^{1/2}p_n.
\]
Therefore, for every $z\in H$,
\[
\norm{(J_{A,n}^*-I)A^{1/2}z}
\leq\norm{(A^{1/2}-\widetilde A_n^{1/2})z}
+\norm{A^{1/2}(p_n-I)z}\to0.
\]
The range of $A^{1/2}$ is dense by self-adjointness and
injectivity. Since $J_{A,n}^*$ is a contraction, for any $x\in H$
and $y\in\Ran(A^{1/2})$ we have
\[
\limsup_n\norm{(J_{A,n}^*-I)x}\le2\norm{x-y},
\]
and the right-hand side can be made arbitrarily small. For the
operators themselves, contractivity gives
\[
\norm{J_{A,n}z-z}^2
\leq2\norm z^2-2\langle z,J_{A,n}^*z\rangle\to0,
\]
so $J_{A,n}\to I$ strongly. The same holds for $J_{B,n}$ and its adjoint.
Finally, the definition of $R_n$ gives
\[
\widetilde R_n=J_{A,n}RJ_{B,n}^*.
\]
Since zero extension preserves the operator norm, we obtain
$\norm{R_n}_{\op}=\norm{\widetilde R_n}_{\op}\leq r<1$.
For each $x\in H$ we also have
\[
\begin{aligned}
\norm{(\widetilde R_n-R)x}
&\le\norm R_{\op}\norm{(J_{B,n}^*-I)x}
 +\norm{(J_{A,n}-I)Rx}\to0,\\
\norm{(\widetilde R_n^*-R^*)x}
&\le\norm R_{\op}\norm{(J_{A,n}^*-I)x}
 +\norm{(J_{B,n}-I)R^*x}\to0.
\end{aligned}
\]
This proves both strong limits in~\eqref{eq:finite-reference-coordinates}.
\end{proof}

\subsection{Convergence of the optimal couplings}

Fix $\eps>0$ and recall the operators $N_\eps,V_\eps,C_\eps$
of Section~\ref{sec:setting}.

\begin{proposition}[Convergence of the operators and laws]
\label{prop:finite-formula-convergence}
The optimal correlations and cross-covariances satisfy
\begin{equation}\label{eq:finite-limit-operators}
\widetilde V_{\eps,n}\to V_\eps
\quad\text{strongly, together with adjoints},
\qquad
\norm{\widetilde C_{\eps,n}-C_\eps}_{\cS_1}\to0.
\end{equation}
The norms $\norm{V_{\eps,n}}_{\op}$ and $\norm{V_\eps}_{\op}$
are bounded by a common constant strictly below one.
In $\mathsf W_{2,H\times H}$ the lifted optimal couplings converge
to $\pi_\eps$ and the lifted Gaussian cores to $\gamma_R$.
\end{proposition}
\begin{proof}
By Lemma~\ref{lem:finite-data-convergence},
$\norm{(I-\widetilde R_n^*\widetilde R_n)^{-1}}_{\op}
\leq(1-r^2)^{-1}$ uniformly in $n$. The resolvent identity and
the two strong limits in~\eqref{eq:finite-reference-coordinates}
therefore give
\[
\Phi(\widetilde R_n)\to\Phi(R)
\quad\text{strongly, together with adjoints}.
\]
Since $\Phi(0)=0$, we have
$\Phi(\widetilde R_n)=\widetilde{\Phi(R_n)}$.
Using~\eqref{eq:finite-sqrt-limit} in the remaining terms
of~\eqref{eq:finite-N}, we obtain
\begin{equation}\label{eq:finite-N-limit}
\begin{aligned}
\widetilde N_{\eps,n}
&=\widetilde A_n^{1/2}\widetilde B_n^{1/2}
+\eps\Phi(\widetilde R_n)
+\eps\widetilde A_n^{1/2}T\widetilde B_n^{1/2}\\
&\rightarrow K+\eps\Phi(R)+\eps K_T=N_\eps
\end{aligned}
\end{equation}
strongly, together with the adjoints. The norms are uniformly
bounded, and the first and third terms even converge in trace norm
by the ideal inequalities.

On $H$ put
\[
\begin{aligned}
\Lambda_n&:=
\left(\widetilde N_{\eps,n}\widetilde N_{\eps,n}^*
+\frac{\eps^2}{4}I_H\right)^{1/2}+\frac\eps2 I_H,\\
\Lambda&:=
\left(N_\eps N_\eps^*+\frac{\eps^2}{4}I_H\right)^{1/2}
+\frac\eps2 I_H.
\end{aligned}
\]
The operators under the square roots converge strongly and have spectra
in a common compact interval. Uniform polynomial approximation of the
square-root function gives $\Lambda_n\to\Lambda$ strongly.
Both are bounded below by $\eps I_H$, so
\[
\Lambda_n^{-1}-\Lambda^{-1}
=\Lambda_n^{-1}(\Lambda-\Lambda_n)\Lambda^{-1}
\rightarrow0\quad\text{strongly}.
\]
The finite-dimensional formula consequently yields
\[
\widetilde V_{\eps,n}
=\Lambda_n^{-1}\widetilde N_{\eps,n}
\rightarrow\Lambda^{-1}N_\eps=V_\eps.
\]
The product $\Lambda_n^{-1}\widetilde N_{\eps,n}$ is indeed the
zero extension, since its rightmost factor vanishes on $H_n^\perp$.
For the adjoints, strong convergence of the individual factors gives
\[
\widetilde V_{\eps,n}^*=\widetilde N_{\eps,n}^*\Lambda_n^{-1}
\rightarrow N_\eps^*\Lambda^{-1}=V_\eps^*.
\]
The norm formula~\eqref{eq:contraction-bound} gives
\[
\norm{V_{\eps,n}}_{\op}
=\frac{\norm{N_{\eps,n}}_{\op}}
{\sqrt{\norm{N_{\eps,n}}_{\op}^2+\eps^2/4}+\eps/2}
\]
and the same formula holds in the limit. The uniform bound on
$\norm{N_{\eps,n}}_{\op}$ thus gives a common contraction bound
strictly below one.

To pass from strong convergence of the correlations to trace-norm
convergence of the cross-covariances, write
\[
\begin{aligned}
\widetilde C_{\eps,n}-C_\eps
={}&(\widetilde A_n^{1/2}-A^{1/2})
\widetilde V_{\eps,n}\widetilde B_n^{1/2}\\
&+A^{1/2}\widetilde V_{\eps,n}
(\widetilde B_n^{1/2}-B^{1/2})\\
&+A^{1/2}(\widetilde V_{\eps,n}-V_\eps)B^{1/2}.
\end{aligned}
\]
The first two terms tend to zero in trace norm by
\eqref{eq:finite-sqrt-limit}. For the last term, strong convergence gives
$(\widetilde V_{\eps,n}-V_\eps)B^{1/2}e_j\to0$ for each basis vector
$e_j$, while the contraction bounds give the summable majorant
\[
\norm{(\widetilde V_{\eps,n}-V_\eps)B^{1/2}e_j}^2
\le4\norm{B^{1/2}e_j}^2,\qquad
\sum_j4\norm{B^{1/2}e_j}^2=4\Tr B<\infty.
\]
Dominated convergence of the series therefore proves
$\norm{(\widetilde V_{\eps,n}-V_\eps)B^{1/2}}_{\cS_2}\to0$.
The Schatten ideal bound now yields
\[
\norm{A^{1/2}(\widetilde V_{\eps,n}-V_\eps)B^{1/2}}_{\cS_1}
\le\norm{A^{1/2}}_{\cS_2}
\norm{(\widetilde V_{\eps,n}-V_\eps)B^{1/2}}_{\cS_2}\to0.
\]
This proves the trace-norm limit in~\eqref{eq:finite-limit-operators}.

Combining the four covariance blocks now gives
$\widetilde\Sigma_{\eps,n}\to\Sigma_{V_\eps}$ in trace norm.
By the argument of Lemma~\ref{lem:finite-data-convergence}, their
square roots converge in Hilbert--Schmidt norm. To turn this into
a coupling, choose an orthonormal basis $(f_j)$ of $H\times H$ and
independent standard real Gaussian variables $(\xi_j)$. The series
\[
Z_n:=\sum_j\xi_j\widetilde\Sigma_{\eps,n}^{1/2}f_j,
\qquad Z:=\sum_j\xi_j\Sigma_{V_\eps}^{1/2}f_j
\]
converge in mean square, have laws $\widetilde\pi_{\eps,n}$ and
$\gamma_{V_\eps}$, and satisfy
\[
\mathsf W_{2,H\times H}^2(\widetilde\pi_{\eps,n},\pi_\eps)
\leq\mathbb E\norm{Z_n-Z}^2
=\norm{\widetilde\Sigma_{\eps,n}^{1/2}-\Sigma_{V_\eps}^{1/2}}_{\cS_2}^2\to0.
\]
This coupling works for any two centred Gaussian laws on a
separable Hilbert space. Applying it to the reference laws and
using $\widetilde\Sigma_{R,n}\to\Sigma_R$ in trace norm gives the
remaining assertion.
\end{proof}

\subsection{Convergence of the reconstructed grid law}
\label{app:grid-convergence}

\begin{proof}[Proof of Corollary~\ref{thm:trajectory-spatial-convergence}]
Apply Theorem~\ref{thm:finite-limit} to each adjacent pair with $T=0$.
The lifted edge correlations are contractions and converge strongly,
so their finite ordered products in~\eqref{eq:trajectory-full-covariance}
also converge strongly. For $i<k$, the two outer covariance square roots
converge in Hilbert--Schmidt norm by Lemma~\ref{lem:finite-data-convergence}.
As in the proof of Proposition~\ref{prop:finite-formula-convergence},
multiplying the difference of the middle products on the right by $A_k^{1/2}$
gives convergence to zero in Hilbert--Schmidt norm. Hence the $(i,k)$
covariance block converges in trace norm, as does its adjoint.

Lemma~\ref{lem:finite-data-convergence} gives trace-norm convergence of the
diagonal blocks. Since the grid is finite, this proves the first limit
in~\eqref{eq:trajectory-grid-convergence}. The Gaussian coupling estimate
from the proof of Proposition~\ref{prop:finite-formula-convergence},
applied on $H^m$, gives the second limit. Finally, piecewise-linear
interpolation is $1$-Lipschitz from $H^m$ to $C([t_1,t_m];H)$ with the
uniform norm, so the interpolated laws converge in $\mathsf W_2$.
\end{proof}

\subsection{The two-dimensional block calculation}
\label{app:two-mode-calculation}
We return to the covariance calculation in
Example~\ref{ex:one-coordinate-projection}. For $s>0$ put
$W(s)=sD+\Phi(R_\circ)=sD+\operatorname{diag}(0,2/3)$.
On a complete block of scale $s$ the optimal correlation is $\psi(W(s))$
and the cross-covariance is $sS\psi(W(s))S$. With $u=(2,1)^\top$,
the contribution to the measured covariance is $s^2 f(s)$, where
$f(s)=u^\top\psi(W(s))u$. When $n=2m+1$, the extra coordinate
has cross-covariance $5s\psi(5s+10/99)$ at $s=s_{m+1}$, since
$\varphi(1/10)=10/99$. Thus
\[
\begin{aligned}
q&=\sum_{j\ge1}s_j^2f(s_j),\qquad
q_{2m}=\sum_{j=1}^{m}s_j^2f(s_j),\\
q_{2m+1}&=q_{2m}+5s_{m+1}^2\psi(5s_{m+1}+10/99),
\qquad q_0=0 .
\end{aligned}
\]
Since $0<\psi(W(s))<I$ and $\|u\|^2=5$, we have $0<f(s)<5$.
Together with $0<\psi(5s+10/99)<1$, this shows that $q-q_{2m}$ and
$q_{2m+1}-q_{2m}$ lie strictly between $0$ and $5\sum_{j>m}s_j^2$.
The bound in Example~\ref{ex:one-coordinate-projection} follows for
even $n$ directly and for odd $n$ by taking the difference.

To evaluate $f(s)$ explicitly, set
$L=W(s)-(5s+1/3)I$. The matrix $W(s)$ has eigenvalues
$\lambda_\pm=5s+1/3\pm d$, where $d=\sqrt{16s^2+1/9}$.
Indeed,
\[
L=\begin{pmatrix}-1/3&4s\\4s&1/3\end{pmatrix},
\qquad L^2=d^2 I,\qquad u^\top Lu=16s-1.
\]
The spectral projections are $(I\pm L/d)/2$. Since $u^\top u=5$,
applying $\psi$ to the two eigenvalues gives
\[
f(s)=\frac52\bigl\{\psi(\lambda_+)+\psi(\lambda_-)\bigr\}
 +\frac{16s-1}{2d}\bigl\{\psi(\lambda_+)-\psi(\lambda_-)\bigr\}.
\]

\section{Loss of tightness under temporal refinement}
\label{app:temporal-refinement}
The example below concerns the Markov assembly of adjacent pairs
on successively finer grids. Even when the pairs come from a
continuous process, the interpolants of the assembled chains may
fail to be tight.
For fractional Brownian motion with Hurst parameter below $1/2$,
Ley~\cite[Example~1.4]{Ley2026} shows that the Markov transform has
independent values at distinct times. We show that this decorrelation
persists after fitting the adjacent pairs at fixed $\eps>0$.

Let $H=L^2(0,1;\mathbb R)$, $e_k(s)=\sqrt2\sin(k\pi s)$ and
$Ae_k=a_ke_k$ with $a_k=(\pi k)^{-4}$. Prescribe $\N(0,A)$ at the
times $t_j=(j-1)/(m-1)$, $1\leq j\leq m$, and put $\delta=(m-1)^{-1}$.
Take $R_j=r_{1/4}(t_j,t_{j+1})I_H$, where $r_{1/4}$ is the
correlation of fractional Brownian motion with Hurst parameter
$1/4$ at times $1+t$ and $1+t'$, given by
\begin{equation}\label{eq:trajectory-fbm-reference}
r_{1/4}(t,t')=
\frac{(1+t)^{1/2}+(1+t')^{1/2}-|t-t'|^{1/2}}
{2(1+t)^{1/4}(1+t')^{1/4}}.
\end{equation}
Fix $\eps>0$ and on each grid assemble the optimal adjacent
couplings into a Gaussian Markov chain as in~\eqref{eq:trajectory-recursion}.
Its adjacent correlations in mode $e_k$ are
\[
v_{\eps,j,k}=\psi\left(\frac{r_j}{1-r_j^2}+\frac{a_k}{\eps}\right),
\qquad r_j=r_{1/4}(t_j,t_{j+1}),
\]
with $\psi$ as in~\eqref{eq:trajectory-psi}.

\begin{proposition}[Markov assembly of normalised fractional Brownian pairs]
\label{prop:temporal-nontightness}
As $\delta\downarrow0$, the laws of the piecewise-linear interpolants
of these chains fail to be tight in $C([0,1];H)$. The conclusion
holds for every fixed finite spatial truncation retaining a nonzero
mode. Both assertions remain true for the Markov assembly of the
reference pairs themselves, with $v_{\eps,j,k}$ replaced by $r_j$.
\end{proposition}

\begin{proof}
Fix a mode $k$ and put $b_k=a_k/\eps$. In terms of the scalar
cross-precision map $\varphi(r)=r/(1-r^2)$, the optimal correlation
$v=\psi(\varphi(r)+b_k)$ satisfies
$\varphi(v)-\varphi(r)=b_k$. Since
\[
\varphi'(r)=\frac{1+r^2}{(1-r^2)^2}
\]
is increasing on $[0,1)$, the mean value theorem gives
$0<v-r\leq b_k/\varphi'(r)=O((1-r)^2)$.
Thus $1-\xi\sim1-r$ uniformly for $r\leq\xi\leq v$,
and a second application gives
\[
v-r=2b_k(1-r)^2+o((1-r)^2),
\qquad r\uparrow1.
\]
For the reference correlations in~\eqref{eq:trajectory-fbm-reference},
\[
1-r_{1/4}(t,t+\delta)
=\frac{\delta^{1/2}
-\bigl((1+t+\delta)^{1/4}-(1+t)^{1/4}\bigr)^2}
{2(1+t)^{1/4}(1+t+\delta)^{1/4}}
\sim\frac{\delta^{1/2}}{2\sqrt{1+t}},
\]
uniformly for $0\leq t\leq1-\delta$.
Thus the fit leaves the leading term of $1-r$ unchanged.

Consider grid indices $i=i(\delta)<j=j(\delta)$ with
$t_i\to t_-$, $t_j\to t_+$, where $0\leq t_-<t_+\leq1$.
Write $x_{i,k}=\langle\widehat X_{t_i},e_k\rangle$ and use the
superscript $(\delta)$ to indicate the mesh. By the Markov
recursion,
\[
\operatorname{Corr}(x_{i,k},x_{j,k})
=\prod_{q=i}^{j-1}v_{\eps,q,k}^{(\delta)}.
\]
Since $\log v\sim-(1-v)$ as $v\uparrow1$, the uniform expansion
and a Riemann sum give
\[
\begin{aligned}
\log\prod_{q=i}^{j-1}v_{\eps,q,k}^{(\delta)}
&=-\delta^{-1/2}
\left(\int_{t_-}^{t_+}\frac{\dd t}{2\sqrt{1+t}}+o(1)\right)\\
&\rightarrow-\infty.
\end{aligned}
\]
Thus the two readings become asymptotically independent in this
mode, while each retains variance $a_k>0$.

For $t_j\le t\le t_{j+1}$ the mean squared difference between
the interpolated reading and $x_{j,k}$ is at most
$2a_k(1-v_{\eps,j,k})$, which vanishes uniformly in $j$. The
interpolants therefore have the same limiting pairwise laws.
Any weak subsequential limit in $C([0,1];\mathbb R)$ would have
independent $\N(0,a_k)$ readings at each pair of distinct times.
Taking $t_\ell\downarrow t_0$ with $t_\ell>t_0$, the differences
would all have law $\N(0,2a_k)$ and yet converge almost surely to
zero by continuity. This contradiction rules out tightness.

The projection $x(\cdot)\mapsto\langle x(\cdot),e_k\rangle$ is continuous
in the uniform norm. Thus tightness fails in $C([0,1];H)$ and in every
spatial truncation retaining this mode. The same proof applies to the
reference pairs with $v_{\eps,q,k}^{(\delta)}$ replaced by $r_q$.
\end{proof}

\section{Reconstruction on a metric tree under an Ornstein--Uhlenbeck reference}
\label{subsec:ou-tree-reconstruction}\label{subsec:metric-tree-example}

The argument of Section~\ref{subsec:ou-separation} applies on each
edge of a metric tree. We give the construction and examine the
role of a junction when only the leaves are observed.

On the finite metric tree $\mathcal T$ of Section~\ref{subsec:metric-trees},
a point $q$ \emph{separates} the field if, given $X_q$, its restrictions
to the closures of the components of $\mathcal T\setminus\{q\}$ are
independent. Write $d$ for the path distance and $\ell_e$ for the length
of edge $e$. For a positive covariance $A$ on the infinite-dimensional
space $H$ and $\alpha>0$, set
\begin{equation}\label{eq:metric-tree-exponential-kernel}
\mathcal K(s,t)=e^{-\alpha d(s,t)}A,\qquad
r_e=e^{-\alpha\ell_e},\qquad \mu=\N(0,A).
\end{equation}
On an edge oriented from $u$ to $v$, write $e(t)$ for the point at
distance $t$ from $u$, and $X_e(t)=X_{e(t)}$. The OU bridge weights
and residual covariance factor are
\begin{equation}\label{eq:metric-tree-bridge-weights}
w_e^-(t)=\frac{\sinh(\alpha(\ell_e-t))}{\sinh(\alpha\ell_e)},
\qquad
w_e^+(t)=\frac{\sinh(\alpha t)}{\sinh(\alpha\ell_e)},
\end{equation}
\begin{equation}\label{eq:metric-tree-bridge-covariance}
b_e(s,t)=\frac{2\sinh(\alpha\min(s,t))
\sinh(\alpha(\ell_e-\max(s,t)))}{\sinh(\alpha\ell_e)}.
\end{equation}

\begin{theorem}[The OU field on a metric tree]
\label{thm:metric-tree-exponential-reference}
There is a unique centred Gaussian Radon law $\mathsf R_{\mathcal T}$ on
$C(\mathcal T;H)$ with covariance~\eqref{eq:metric-tree-exponential-kernel}.
Its covariance at any finite set of distinct points is injective and
its paths are almost surely H\"older continuous of every order below $1/2$.
\begin{enumerate}
\item\label{itm:metric-tree-field-law}
For any root $o$, orienting the edges away from $o$ gives the vertex law
\begin{equation}\label{eq:metric-tree-reference-factorization}
Q(\mathrm d x)=\mu(\mathrm d x_o)\prod_{u\to v}
\N(r_ex_u,(1-r_e^2)A)(\mathrm d x_v).
\end{equation}
\item\label{itm:metric-tree-separation}
Every point separates the field. Given the vertex values, the edge
paths are independent OU bridges as in~\eqref{eq:metric-tree-product-kernel},
with respective means $w_e^-X_u+w_e^+X_v$ and covariances $b_e(s,t)A$.
Given its endpoints, the interior of each edge is conditionally
independent of its exterior.
\end{enumerate}
\end{theorem}

The normalised edge correlations $R_e=r_e I$ are noncompact, but
on each fixed skeleton
\begin{equation}\label{eq:metric-tree-reference-gap}
\max_e\norm{R_e}_{\op}=e^{-\alpha\min_e\ell_e}<1.
\end{equation}
Writing $Y$ for the vertex vector, we have $X=MY+B$ under the
reference. Here $Y\sim Q$, the residual bridges comprising $B$ are
independent of one another and of $Y$, and
\begin{equation}\label{eq:metric-tree-bounded-regression}
(My)(e(t))=w_e^-(t)y_u+w_e^+(t)y_v.
\end{equation}
Appendix~\ref{supp:metric-tree-exponential-proof} proves the theorem
by extending the scalar construction of Ho and
An\'e~\cite[Section~1.2, Eq.~(1)]{HoAne2013}. Draw $X_o\sim\mu$ and
the $A$-Wiener processes $W_e^A$ independently. Along each edge
$u\to v$ run the OU process
\begin{equation}\label{eq:metric-tree-ou-construction}
X_e(t)=e^{-\alpha t}X_u+
\sqrt{2\alpha}\int_0^t e^{-\alpha(t-s)}\,\mathrm d W_e^A(s),
\qquad X_v=X_e(\ell_e).
\end{equation}

\phantomsection\label{subsec:ou-fit-vertices}
Now prescribe $\mu$ at every vertex and fix $\eps>0$. To minimise
\eqref{eq:metric-tree-field-objective} we need only change the law
of $Y$. Choose an orthonormal eigenbasis $(h_n)$ of $A$, with
$Ah_n=a_nh_n$. With $\psi$ as in~\eqref{eq:trajectory-psi}, the
substitution $R_e=r_eI$, $A_u=A_v=A$ in~\eqref{eq:tree-optimal-edge}
gives
\begin{equation}\label{eq:metric-tree-optimal-correlations}
\begin{gathered}
c_e=\frac{r_e}{1-r_e^2},\qquad
V_{\eps,e}=\psi(c_eI+\eps^{-1}A),\\
V_{\eps,e}h_n=v_{\eps,e,n}h_n,\qquad
v_{\eps,e,n}=\psi(c_e+a_n/\eps).
\end{gathered}
\end{equation}
Draw $Y_o$ and the innovations $(\eta_e)_e$ independently and set
\begin{equation}\label{eq:metric-tree-fitted-recursion}
Y_o\sim\N(0,A),\qquad
Y_v=V_{\eps,e}Y_u+\eta_e,\qquad
\eta_e\sim\N(0,A(I-V_{\eps,e}^2)).
\end{equation}

\begin{corollary}[Separation under the fitted law]
\label{cor:metric-tree-exponential-optimum}
For $Y$ given by~\eqref{eq:metric-tree-fitted-recursion} and $B$
an independent copy of the reference residual, $X=MY+B$ has the
optimal field law $P_*$ of Corollary~\ref{cor:metric-tree-conditional-integrated}.
Its separating points are \emph{precisely the vertices of the chosen
skeleton}.
\end{corollary}

\begin{proof}
Since $V_{\eps,e}$ is self-adjoint and commutes with $A$, the recursion
preserves $\mu$ and gives edge cross-covariance $AV_{\eps,e}$. Thus
$Y$ has the optimal vertex law by Theorem~\ref{thm:tree-global-integrated}.
Retaining the conditional bridges gives its lift $P_*$. By equivalence
to the reference, the fitted field inherits its H\"older regularity.
By~\eqref{eq:bridge-fixed-gap} and Theorem~\ref{thm:tree-global-integrated},
\begin{equation}\label{eq:metric-tree-lift-entropy}
\KL(P_*\|\mathsf R_{\mathcal T})
=\sum_e\KL(\pi_{\eps,e}\|q_e)<\infty.
\end{equation}

Root the tree at any vertex. Given its value, the vertex values on
distinct branches are independent. The edge bridges preserve this
separation, since each depends only on its endpoints and its own
independent residual. On each edge the argument of
Example~\ref{ex:ou-intermediate-time} applies verbatim, so that
conditioning on any interior value leaves the endpoints dependent.
\end{proof}

\phantomsection\label{subsec:ou-interior-separation}
Now fix an edge $e$ of length $\ell$ and write $X_t=X_e(t)$. In each mode
$\varphi(v_{\eps,e,n})-\varphi(r_e)=a_n/\eps$. Since $\varphi'\ge1$
on $[0,1)$,
\begin{equation}\label{eq:metric-tree-perturbation-bound}
\begin{gathered}
0<v_{\eps,e,n}-r_e\le a_n/\eps,\qquad
\norm{V_{\eps,e}}_{\op}\le\psi(c_e+\norm{A}_{\op}/\eps)<1,\\
\norm{V_{\eps,e}-r_eI}_{\cS_1}\le\Tr A/\eps.
\end{gathered}
\end{equation}
For $s\in\mathcal T$ write $w_a(s)$ for the coefficient of $y_a$
in $(My)(s)$. By~\eqref{eq:tree-path-covariance-integrated} and
independence of $Y$ and $B$, the vertex and field covariances are
\begin{equation}\label{eq:metric-tree-fitted-covariance}
\begin{split}
\Gamma_{ab}&=A^{1/2}
\left(\prod_{e\in\operatorname{path}(a,b)}V_{\eps,e}\right)A^{1/2},
\qquad \Gamma_{aa}=A,\\
\mathcal K_\eps(s,t)&=\sum_{a,b\in\mathcal V}w_a(s)w_b(t)\Gamma_{ab}
+\mathcal K_B(s,t).
\end{split}
\end{equation}
Here $\mathcal K_B$ is the covariance of $B$. Replacing $r_eA$ by
$AV_{\eps,e}$ changes only the cross term in the variance of the
bridge mean. Hence, for $0<t<\ell$,
\begin{equation}\label{eq:metric-tree-interior-variance}
\operatorname{Cov}_{P_*}(X_t)
=A+2w_e^-(t)w_e^+(t)A(V_{\eps,e}-r_eI).
\end{equation}
Both weights are positive, so the variance increases in every mode.

Put $p=w_e^-(t)$, $q=w_e^+(t)$ and write $a=a_n$, $r=r_e$,
$v=v_{\eps,e,n}$. Since all covariance blocks are diagonal in $(h_n)$,
the spatial modes are independent. For the endpoint readings in mode
$h_n$ we may therefore condition on $\langle X_t,h_n\rangle$ alone.
Gaussian regression gives
\[
\begin{aligned}
&\frac1a\operatorname{Cov}_{P_*}\bigl(\langle X_0,h_n\rangle,
  \langle X_\ell,h_n\rangle\mid X_t\bigr)\\
&\qquad=v-\frac{(p+qv)(q+pv)}{1+2pq(v-r)}
=\frac{pq(v-r)(1+rv)}{r\{1+2pq(v-r)\}}>0,
\end{aligned}
\]
where $(p+qr)(q+pr)=r$ expresses separation under the reference.
Thus no interior point of an edge separates the fitted field.

At the midpoint, both weights equal
$w=\sqrt r/(1+r)$. Thus the midpoint has variance $ad_m$, where
$d_m=1+2w^2(v-r)$, and covariance $aw(1+v)$ with either endpoint.
Regression gives
\begin{equation}\label{eq:metric-tree-interior-nonmarkov}
\begin{aligned}
&\operatorname{Cov}_{P_*}\bigl(\langle X_0,h_n\rangle,\langle X_\ell,h_n\rangle
     \mid X_{\ell/2}\bigr)\\
&\qquad=a\left(v-\frac{w^2(1+v)^2}{d_m}\right)
=\frac{a(v-r)(1+rv)}{(1+r)^2+2r(v-r)}>0.
\end{aligned}
\end{equation}
Independence of the spatial modes justifies conditioning on the
full midpoint value.

\subsection{Modal entropy and minimum value}
\label{app:tree-minimum-value}
We use the notation of Corollary~\ref{cor:metric-tree-exponential-optimum}.
In mode $h_n$, the optimal and reference edge laws have marginal variance
$a_n$ and correlations $v_{\eps,e,n}$ and $r_e$, respectively.
Applying~\eqref{eq:core-entropy} to each two-dimensional block gives
\begin{equation}\label{eq:metric-tree-modal-entropy}
\begin{gathered}
D_r(v)=-\frac{r(v-r)}{1-r^2}
-\frac12\log\frac{1-v^2}{1-r^2},\\
\KL(\pi_{\eps,e}\|q_e)=\sum_{n\ge1}D_{r_e}(v_{\eps,e,n}).
\end{gathered}
\end{equation}
Since the fitted cross-covariance in mode $h_n$ is $a_n v_{\eps,e,n}$,
the expected squared increment in that mode is $2a_n(1-v_{\eps,e,n})$.
Summing over the modes and using~\eqref{eq:metric-tree-lift-entropy}
for the entropy term, we obtain the minimum
of~\eqref{eq:metric-tree-field-objective},
\begin{equation}\label{eq:metric-tree-optimal-value}
\sum_{e\in\mathcal E}\left\{
2\sum_{n\ge1}a_n(1-v_{\eps,e,n})
+2\eps\sum_{n\ge1}D_{r_e}(v_{\eps,e,n})\right\}.
\end{equation}
The terms are nonnegative. The series is finite because the reference
itself is feasible and has objective value $2\Tr A\sum_e(1-r_e)$.

\subsection{An unobserved junction}
\label{supp:metric-tree-scope-proof}
\label{ex:metric-tree-three-arm}
Consider three arms $e_i$ joining a central vertex $o$ to leaves
$v_i$, and suppose that only the leaf values are observed.
Put $r_i=r_{e_i}$ and $\tau=(1+\sum_{i=1}^3r_i^2/(1-r_i^2))^{-1}$.
Under the reference the covariances between the junction and leaf
$i$ and between distinct leaves $i,j$ are $r_iA$ and $r_ir_jA$,
respectively. Hence
\[
\mathbb E[X_o\mid(X_{v_i})_i]
=\tau\sum_i\frac{r_i}{1-r_i^2}X_{v_i},\qquad
\operatorname{Cov}(X_o\mid(X_{v_i})_i)=\tau A.
\]
Indeed, subtracting the displayed mean from $X_o$ leaves a Gaussian
residual of covariance $\tau A$, uncorrelated with every leaf.
In $X=MY+B$ this residual is shared by the arms. Conditional on the
leaf values, the cross-covariance between $X_{e_i}(s)$ and $X_{e_j}(t)$
for $i\ne j$ is therefore $w_{e_i}^-(s)w_{e_j}^-(t)\tau A$.
Conditioning on any one leaf $v_k$ leaves covariance
$r_ir_j(1-r_k^2)A\ne0$ between the other two. Thus no leaf can
serve as the separating vertex of a three-vertex tree. To sample
the arms independently given the vertices, we must include the
junction in the skeleton. With only the leaves observed,
Theorem~\ref{thm:bridge-lift-integrated} uses the full conditional
reference law.

\section{Gaussian conditioning, tree assembly and stochastic evolution}
\subsection{Borel versions of the Gaussian transition kernels}
\label{app:conditioning}

\begin{proof}[Proof of Lemma~\ref{lem:trajectory-conditioning}]
Fix an oriented edge $u\to v$. For $X\sim\mu_u$, the variables
$\xi_k=\langle X,e_{u,k}\rangle/\sqrt{a_{u,k}}$
are independent standard real Gaussians. Moreover,
\[
\norm{A_v^{1/2}V_{\eps,uv}^*}_{\cS_2}^2
\leq\norm{V_{\eps,uv}}_{\op}^2\Tr A_v<\infty.
\]
Independence and the preceding Hilbert--Schmidt bound give
\[
\norm{
m_{\eps,v|u}^{[N]}-m_{\eps,v|u}^{[M]}
}_{L^2(\mu_u;H)}^2
=
\sum_{k=M+1}^{N}
\norm{A_v^{1/2}V_{\eps,uv}^*e_{u,k}}^2
\rightarrow0
\qquad(N>M\to\infty).
\]
By completeness of $L^2(\mu_u;H)$ there is a unique
$m_{\eps,v|u}\in L^2(\mu_u;H)$ such that
\[
\norm{
m_{\eps,v|u}^{[N]}-m_{\eps,v|u}
}_{L^2(\mu_u;H)}
\rightarrow0.
\]

To obtain a Borel representative, we use the continuity of the
partial sums $m_{\eps,v|u}^{[N]}$, each a finite-rank bounded linear
map. Since the sequence is Cauchy, we can choose an increasing
sequence $(N_r)$ such that
\[
\norm{
m_{\eps,v|u}^{[N_{r+1}]}-m_{\eps,v|u}^{[N_r]}
}_{L^2(\mu_u;H)}
\leq2^{-r},
\qquad r\geq1.
\]
Since $\mu_u$ is a probability measure, Cauchy--Schwarz and
Tonelli's theorem give
\[
\begin{aligned}
&\int_H\sum_{r=1}^{\infty}
\norm{
m_{\eps,v|u}^{[N_{r+1}]}(x)-m_{\eps,v|u}^{[N_r]}(x)
}\,\dd\mu_u(x)\\
&\qquad\leq
\sum_{r=1}^{\infty}
\norm{
m_{\eps,v|u}^{[N_{r+1}]}-m_{\eps,v|u}^{[N_r]}
}_{L^2(\mu_u;H)}
\leq\sum_{r=1}^{\infty}2^{-r}<\infty.
\end{aligned}
\]
The successive differences are therefore absolutely summable for
$\mu_u$-almost every $x$. By completeness of $H$, the subsequence
converges at each such $x$, and its convergence set is
\[
\mathcal C_{v|u}
:=
\bigcap_{\ell=1}^{\infty}
\bigcup_{r_0=1}^{\infty}
\bigcap_{r,s\geq r_0}
\left\{
x\in H:
\norm{
m_{\eps,v|u}^{[N_r]}(x)-m_{\eps,v|u}^{[N_s]}(x)
}<\frac1\ell
\right\},
\]
which is Borel by continuity of the partial sums. Since
$\mu_u(\mathcal C_{v|u})=1$, we may put
\[
m_{\eps,v|u}(x)
:=
\begin{cases}
\displaystyle\lim_{r\to\infty}m_{\eps,v|u}^{[N_r]}(x),
&x\in\mathcal C_{v|u},\\[1ex]
0,&x\notin\mathcal C_{v|u}.
\end{cases}
\]
This is a pointwise limit of Borel maps on $\mathcal C_{v|u}$,
extended by zero on its Borel complement. It represents the
$L^2$ limit, since the same subsequence converges almost surely to
the displayed map and in probability to that limit.

For each $N$, the map
\[
x\longmapsto\bigl(x,m_{\eps,v|u}^{[N]}(x)\bigr)
\]
is continuous and linear from $H$ to $H\times H$. Thus
$(X,m_{\eps,v|u}^{[N]}(X))$ is a centred Gaussian pair.
For any $h,k\in H$, the scalar Gaussian variables
$\langle h,X\rangle+\langle k,m_{\eps,v|u}^{[N]}(X)\rangle$
converge in $L^2$ to $\langle h,X\rangle+\langle k,m_{\eps,v|u}(X)\rangle$.
Their variances converge as well, so the limit is centred Gaussian,
allowing zero variance. Thus $(X,m_{\eps,v|u}(X))$ is jointly Gaussian.

Computing covariances from the same partial sums gives
\[
\begin{aligned}
\operatorname{Cov}(X,m_{\eps,v|u}(X))&=C_{\eps,uv},\\
\operatorname{Cov}(m_{\eps,v|u}(X))
&=A_v^{1/2}V_{\eps,uv}^*V_{\eps,uv}A_v^{1/2}.
\end{aligned}
\]
Moreover,
\[
(1-\norm{V_{\eps,uv}}_{\op}^2)A_v
\leq S_{\eps,v|u}\leq A_v.
\]
Thus $S_{\eps,v|u}$ is a positive covariance. Take
$\eta\sim\N(0,S_{\eps,v|u})$ independently of $X$. The centred
Gaussian pair $(X,m_{\eps,v|u}(X)+\eta)$ has marginal covariances
$A_u,A_v$ and cross-covariance $C_{\eps,uv}$, hence law $\pi_{\eps,uv}$
by~\eqref{eq:tree-optimal-edge}. Conditioning on $X$ gives
\eqref{eq:trajectory-transition-kernel}. The Borel representative
makes $\mathsf K_{\eps,v|u}$ a probability kernel, and changing
the representative on a $\mu_u$-null set leaves the joint law
unchanged.
\end{proof}

\subsection{Markov assembly on a tree}
\label{app:tree-assembly}

\begin{proof}[Proof of Lemma~\ref{lem:tree-assembly-integrated}]
Regular conditional probability kernels exist on the standard Borel spaces $E_v$.

Fix a root $r$, orient every edge away from it, and order the vertices
so that each parent precedes its children. Start with $X_r\sim\mu_r$.
Whenever a vertex $v$ with parent $u$ is added, extend the law already
constructed by the kernel $k_{v|u}(x_u,\mathrm d x_v)$. There are finitely many
vertices, and each kernel has mass one, so successive integration
defines a probability $P^r$ on $\prod_v E_v$.

The prescribed marginals are preserved at each step. Indeed,
if $X_u$ has law $\mu_u$, then on adjoining $v$ the joint law
of $(X_u,X_v)$ is
\[
\mu_u(\mathrm d x_u)k_{v|u}(x_u,\mathrm d x_v)=p_{uv}(\mathrm d x_u,\mathrm d x_v).
\]
Thus $X_v$ has law $\mu_v$. Subsequent kernels integrate to one
and leave all previously constructed marginals unchanged. Induction
gives every prescribed vertex and edge marginal.

Two versions of $k_{v|u}$ agree outside a $\mu_u$-null set.
Since $X_u\sim\mu_u$, either version gives the same extension.
Changing the kernels one at a time proves that the assembled law
is independent of all such choices.

To see why the choice of root is immaterial, it suffices to
compare two adjacent roots $u$ and $v$.
Removing the edge $\{u,v\}$ splits the tree into components with
vertex sets $\mathcal V_u$ and $\mathcal V_v$.
The orientations inside each component are the same for these two
choices of root. Let $\mathsf B_u$ and $\mathsf B_v$ denote their
iterated branch kernels, conditional on $x_u$ and $x_v$, respectively.
The construction rooted at $u$ can thus be written as
\[
\begin{aligned}
P^u(\mathrm d x)
={}&p_{uv}(\mathrm d x_u,\mathrm d x_v)\,
 \mathsf B_u(x_u,\mathrm d x_{\mathcal V_u\setminus\{u\}})\\
&\qquad{}\times
 \mathsf B_v(x_v,\mathrm d x_{\mathcal V_v\setminus\{v\}}).
\end{aligned}
\]
Rooting at $v$ merely replaces the disintegration of $p_{uv}$
given $x_u$ by that given $x_v$. In the same coordinate order,
$\mu_v(\mathrm d x_v)k_{u|v}(x_v,\mathrm d x_u)
=p_{uv}(\mathrm d x_u,\mathrm d x_v)$, so $P^u=P^v$.
The conclusion follows by moving the root along the unique path
between any two vertices.

By construction $P^r$ is tree-Markov. Conversely, for any tree-Markov
law with the prescribed edge marginals, take a root $r$ for which
the factorisation holds. Its root marginal is $\mu_r$, and its
conditional kernels agree with $k_{v|u}$ up to $\mu_u$-null sets.
Since neither the choice of root nor the versions of the kernels
affect the assembled law, uniqueness follows.

Suppose now that all edge laws are Gaussian on $H\times H$, with
possibly degenerate covariances. Subtract the compatible vertex means
and consider first a single edge. Let $(U,Y)\sim p_{uv}$ and write
$A_u=\operatorname{Cov}(U)$.
Choose an orthonormal basis $(e_k)$ of $(\ker A_u)^\perp$
consisting of eigenvectors with positive eigenvalues $(a_k)$.
Put
\[
\xi_k=\frac{\langle U,e_k\rangle}{\sqrt{a_k}},
\qquad b_k=\mathbb E[Y\xi_k],
\qquad
m_{v|u}^{[N]}(x)=\sum_{k=1}^N
 b_k\frac{\langle x,e_k\rangle}{\sqrt{a_k}}.
\]
The $\xi_k$ are independent standard Gaussian variables, and Bessel's inequality
gives $\sum_k\norm{b_k}^2\leq\mathbb E\norm{Y}^2<\infty$.
In the proof of Lemma~\ref{lem:trajectory-conditioning} in
Section~\ref{app:conditioning}, square summability of the coefficients
was all that was needed for convergence and joint Gaussianity.
With $b_k$ in place of $A_v^{1/2}V_{\eps,uv}^*e_{u,k}$, the same
argument yields an $L^2(\mu_u;H)$ limit with a Borel representative
$m_{v|u}$ such that $(U,m_{v|u}(U))$ is jointly Gaussian.
Passing to the limit in the covariances gives
$\operatorname{Cov}(U,m_{v|u}(U))=\operatorname{Cov}(U,Y)$ and
$\operatorname{Cov}(m_{v|u}(U))=\sum_k b_k\otimes b_k
\leq\operatorname{Cov}(Y)$, again by Bessel's inequality.
Thus $S_{v|u}:=\operatorname{Cov}(Y)-\operatorname{Cov}(m_{v|u}(U))$
is a possibly degenerate covariance. For $\eta\sim\N(0,S_{v|u})$
independent of $U$, the centred Gaussian pair $(U,m_{v|u}(U)+\eta)$
has the covariance of $p_{uv}$ and hence law $p_{uv}$. A version
of the conditional law is therefore
\[
k_{v|u}(x,\cdot)=\N\bigl(m_{v|u}(x),S_{v|u}\bigr).
\]
If $A_u$ has finite rank, the sums stop at that rank. For $A_u=0$
they are empty and $m_{v|u}=0$.

We now proceed from the Gaussian root in the same order as before.
Suppose the vector $X_{\prec v}$ of vertices already added is
jointly Gaussian and contains the parent $X_u$. Since $m_{v|u}^{[N]}$
is bounded and linear, $(X_{\prec v},m_{v|u}^{[N]}(X_u))$ is jointly
Gaussian. As $X_u\sim\mu_u$, its last coordinate converges in $L^2$
to $m_{v|u}(X_u)$. Testing against continuous linear functionals
shows that $(X_{\prec v},m_{v|u}(X_u))$ is again jointly Gaussian.
Take $\eta_{v|u}\sim\N(0,S_{v|u})$ independently of $X_{\prec v}$
and set $X_v=m_{v|u}(X_u)+\eta_{v|u}$. This preserves joint
Gaussianity and realises the required kernel. Induction gives
Gaussianity of the entire assembly, which is preserved on
restoring the vertex means.
\end{proof}

\subsection{Strict contractivity for a linear stochastic evolution}
\label{app:sde-reference}

\begin{proof}[Proof of Proposition~\ref{prop:trajectory-sde-reference}]
Condition~\eqref{eq:trajectory-sde-integrability} ensures that the
stochastic convolution in the mild solution
\begin{equation}\label{eq:trajectory-sde-mild}
Z_t=\mathsf S(t)Z_0+
\int_0^t\mathsf S(t-r)\mathsf Q^{1/2}\,\mathrm dW_r
\end{equation}
exists in $L^2(\Omega;H)$. Approximation by stochastic integrals
with deterministic finite-rank integrands gives joint Gaussianity
at any finite collection of times. Since $Z_0$ is Gaussian and
independent of the noise, $Z$ is a centred Gaussian process.
Independence and the It\^o isometry give the marginal covariances
in~\eqref{eq:trajectory-sde-covariances} and the trace identity
\[
\Tr\mathsf Q_t=\int_0^t\norm{\mathsf S(r)\mathsf Q^{1/2}}_{\cS_2}^2\dd r.
\]
For $s<t$, the semigroup property gives
\[
Z_t=\mathsf S(t-s)Z_s+
\int_s^t\mathsf S(t-r)\mathsf Q^{1/2}\,\mathrm dW_r .
\]
The last term is independent of the history up to $s$ and has law
$\N(0,\mathsf Q_{t-s})$. This gives the Markov property, the two
formulae in~\eqref{eq:trajectory-sde-cross-covariance}, and the covariance
recursion in~\eqref{eq:trajectory-sde-pair}.

For each adjacent pair, positivity of the marginal covariances
ensures uniqueness of $R_j$ in~\eqref{eq:factorization}. Taking
adjoints in the first identity of~\eqref{eq:trajectory-sde-pair}
and using the density of $\Ran(A_j^{1/2})$, we obtain
$\mathsf S(\Delta_j)A_j^{1/2}=A_{j+1}^{1/2}R_j^*$.
Substitution into the covariance recursion yields
\begin{equation}\label{eq:trajectory-sde-relative-innovation-main}
\mathsf Q_{\Delta_j}
=A_{j+1}^{1/2}(I-R_j^*R_j)A_{j+1}^{1/2}.
\end{equation}
For $\norm{R_j}_{\op}<1$ one may thus take
$c=1-\norm{R_j}_{\op}^2$ in~\eqref{eq:trajectory-sde-gap}.
Conversely, the lower bound gives
$\langle(I-R_j^*R_j)y,y\rangle\geq c\norm y^2$ on
$\Ran A_{j+1}^{1/2}$. This range is dense and both quadratic forms are
continuous, so $I-R_j^*R_j\geq cI$ on $H$ and $\norm{R_j}_{\op}^2\leq1-c$.
\end{proof}

For a centred stationary reference with covariance $A$ we require
\begin{equation}\label{eq:trajectory-sde-invariant-covariance}
\mathsf S(t)A\mathsf S(t)^*+\mathsf Q_t=A.
\end{equation}
If $\int_0^\infty\norm{\mathsf S(r)\mathsf Q^{1/2}}_{\cS_2}^2\dd r<\infty$,
then $A=\int_0^\infty\mathsf S(r)\mathsf Q\mathsf S(r)^*\dd r$ exists
in trace norm. Splitting this integral at $t$ proves
\eqref{eq:trajectory-sde-invariant-covariance}. Starting independently
of the noise with law $\N(0,A)$ gives a stationary Gaussian process,
with the required positive covariance when $A$ is injective.

To see why injectivity of the innovation covariance alone is
insufficient, take $Ae_k=a_ke_k$ with $a_k>0$, $\sum_k a_k<\infty$,
and consider independent stationary modes
\[
\mathrm dz_k(t)=-k^{-1}z_k(t)\dd t+\sqrt{2a_k/k}\,\mathrm d\beta_k(t).
\]
At lag $\Delta>0$, the $k$th innovation variance is
$a_k(1-e^{-2\Delta/k})>0$, but its ratio to $a_k$ tends to zero.
The normalised correlation at lag $\Delta$ thus satisfies
$R_\Delta e_k=e^{-\Delta/k}e_k$ and $\norm{R_\Delta}_{\op}=1$.

\subsection{Gaussian regression for a prescribed observation law}
\label{app:bridge-regression}
For Theorem~\ref{thm:bridge-lift-integrated} we need a version of
the conditional mean in~\eqref{eq:bridge-conditional-regression}
that remains Gaussian when evaluated at an observation drawn from
a Gaussian law $\pi\ll\rho$.

Take $X\sim\mathsf R$ and $Y=LX\sim\rho$, with means $m_{\mathsf R}$
and $m_\rho=Lm_{\mathsf R}$. Write $\Gamma_Y$ for the covariance
of $Y$ and choose an orthonormal eigenbasis $(e_n)$ of
$(\ker\Gamma_Y)^\perp$ with eigenvalues $\lambda_n>0$.
Then $Y-m_\rho\in(\ker\Gamma_Y)^\perp$ almost surely.
The coordinates $\xi_n=\langle Y-m_\rho,e_n\rangle/\sqrt{\lambda_n}$
are independent standard Gaussians and generate $\sigma(Y)$ up to null
sets. Since $X$ is square integrable,
$b_n=\mathbb E[(X-m_{\mathsf R})\xi_n]$ is well defined in $E$.
Regression on the first $N$ coordinates gives the continuous affine map
\[
M_N(y)=m_{\mathsf R}+\sum_{n=1}^N
   b_n\,\frac{\langle y-m_\rho,e_n\rangle}{\sqrt{\lambda_n}}.
\]
Indeed, scalar Gaussian regression gives, for each $\ell\in E^*$,
\[
\ell(M_N(Y))=\mathbb E[\ell(X)\mid\xi_1,\ldots,\xi_N].
\]
Since $E$ is separable, a countable separating family of functionals
suffices to conclude that $M_N(Y)=\mathbb E[X\mid\xi_1,\ldots,\xi_N]$
almost surely. In infinite rank these conditional expectations
converge in $L^2(\mathsf R;E)$ to $\mathbb E[X\mid Y]$. To see this,
approximate $X$ in $L^2$ by simple $E$-valued random variables,
apply scalar martingale convergence to their coefficients and use
the $L^2$ contraction property of conditional expectation.

Pass to a subsequence $(N_k)$ with summable successive differences
in $L^2$. By Cauchy--Schwarz and Tonelli the norms of the pointwise
differences are summable $\rho$-almost surely. Thus the set
\[
D=\{y\in m_\rho+(\ker\Gamma_Y)^\perp:
      (M_{N_k}(y))_{k\ge1}\text{ converges in }E\}
\]
has full $\rho$-measure. It is a Borel affine subspace by the Cauchy
criterion and the affine form of the regressions. Define $M(y)$ to be
the limit on $D$, and $m_{\mathsf R}$ elsewhere. This gives a Borel
map, affine on $D$, and $M(Y)=\mathbb E[X\mid Y]$ almost surely.
In finite rank take $D=m_\rho+(\ker\Gamma_Y)^\perp$ and the full
finite regression on $D$. In rank zero $D=\{m_\rho\}$ and
$M(m_\rho)=m_{\mathsf R}$. In both cases use the same constant
extension off $D$. Since $Lb_n=\sqrt{\lambda_n}e_n$, applying $L$
to the regressions recovers the orthogonal projections of $y-m_\rho$
plus $m_\rho$. Consequently $LM(y)=y$ for every $y\in D$.

The residual $B=X-M(Y)$ is centred and satisfies $LB=0$ almost
surely. The pair $(B,Y)$ is jointly Gaussian, as is seen by taking
$L^2$ limits of continuous linear functionals of $(X-M_N(Y),Y)$,
or by using the full sum in finite rank. The conditional expectation
identity gives $\mathbb E[\ell(B)\langle Y-m_\rho,h\rangle]=0$
for every $\ell\in E^*$ and $h\in G$. Joint Gaussianity and
separability therefore yield independence of $B$ and $Y$.
Conditioning in $X=M(Y)+B$ proves~\eqref{eq:bridge-conditional-regression}.

Finally, take $Y_\pi\sim\pi$ independently of $B$, with $\pi$
Gaussian and $\pi\ll\rho$. The point of fixing a single subsequence
is that its convergence set $D$ also has full $\pi$-measure.
Thus in infinite rank, for every $\ell\in E^*$, the scalar Gaussians
$\ell(M_{N_k}(Y_\pi))$ converge almost surely to $\ell(M(Y_\pi))$.
The limit is Gaussian, possibly degenerate. In finite rank the
conclusion follows directly from the affine regression on $D$.
In either case $M(Y_\pi)$ is Gaussian, and its sum with the
independent residual $B$ has the required Gaussian lift as its law.

\section{The Hilbert-valued Ornstein--Uhlenbeck field on a tree}
\label{supp:metric-tree-exponential-proof}
\begin{proof}[Proof of Theorem~\ref{thm:metric-tree-exponential-reference}]
We construct the $H$-valued analogue of the scalar tree model
of Ho and An\'e~\cite[\S1.2]{HoAne2013}. Write $Ah_n=a_nh_n$,
where $a_n>0$ and $\sum_n a_n<\infty$. Let $(\beta_{e,n})$ be
mutually independent real Brownian motions and set
\[
W_e^A(t)=\sum_n\sqrt{a_n}\beta_{e,n}(t)h_n.
\]
The maximal inequality for Hilbert-valued martingales gives
\[
\mathbb E\sup_{t\le\ell_e}
\left\|\sum_{n=N+1}^M\sqrt{a_n}\beta_{e,n}(t)h_n\right\|^2
\le4\ell_e\sum_{n=N+1}^M a_n\rightarrow0.
\]
Consequently the series converges in
$L^2(\Omega;C([0,\ell_e];H))$. The stochastic convolution in
\eqref{eq:metric-tree-ou-construction} is continuous, since integration
by parts gives
\[
\int_0^t e^{-\alpha(t-s)}\,\mathrm d W_e^A(s)
=W_e^A(t)-\alpha\int_0^t e^{-\alpha(t-s)}W_e^A(s)\,\mathrm d s.
\]
Independently of the Brownian motions, construct the root value
in $L^2(\Omega;H)$ as $\sum_n\sqrt{a_n}g_nh_n$, where the $g_n$
are independent standard Gaussians. The recursion and the gluing
of finitely many compatible edge paths are continuous linear
operations and yield a measurable $C(\mathcal T;H)$-valued
random element. Its evaluations at any finite set of points are
jointly Gaussian. Piecewise-linear interpolation on subdivisions
of vanishing mesh converges uniformly to each continuous path.
Every continuous linear functional on $C(\mathcal T;H)$ is therefore
Gaussian on the interpolants and hence also in the limit. The
resulting Gaussian law is Radon by separability and completeness.

Over a length $t$ the innovation is independent of the starting
value and has covariance $(1-e^{-2\alpha t})A$. Thus every point
has covariance $A$. For $s,t\in\mathcal T$, let $z$ be the last
common point on the paths from the root to $s$ and $t$. The
innovations beyond $z$ are independent, one being zero if $z=s$
or $z=t$. Hence
\[
\operatorname{Cov}(X_s,X_t)
=e^{-\alpha(d(z,s)+d(z,t))}A=e^{-\alpha d(s,t)}A.
\]
Subdivide the tree at any finite collection of distinct points.
The resulting vertex vector is a bounded invertible triangular
transform of the root value and the independent edge innovations.
Their covariances $A$ and $(1-r_e^2)A$ are injective. Hence so
are the joint covariance and its compression to the chosen points.
Evaluations on a countable dense set generate the Borel $\sigma$-field
of $C(\mathcal T;H)$, so the covariance determines the centred
Gaussian law uniquely. In particular, the law is independent of the
choice of root.

For a centred Gaussian $Z$ with trace-class covariance $C$, the
triangle inequality in $L^{p/2}$ applied to its squared spectral
coordinates gives
$\mathbb E\norm{Z}^p\le c_p(\Tr C)^{p/2}$ for even $p\ge2$.
Consequently
\[
\mathbb E\norm{X_s-X_t}^p
\le c_p(2\alpha\Tr A)^{p/2}d(s,t)^{p/2}.
\]
On each edge, Kolmogorov's theorem gives H\"older continuity of
every order $\theta<1/2-1/p$. The continuous modifications agree
almost surely with the constructed field on a countable dense set
and hence everywhere. Intersecting these events over the finitely
many edges and a sequence of even $p$ tending to infinity gives
every order below $1/2$. For a path crossing $j\le|\mathcal E|$
edge segments of lengths $d_i$, the bound
$\sum_i d_i^\theta\le j^{1-\theta}(\sum_i d_i)^\theta$ extends the
estimate to points on different branches.

To prove separation, fix $q\in\mathcal T$. On the closure of
each component $\mathcal C_i$ of $\mathcal T\setminus\{q\}$ put
$U_i(s)=X_s-e^{-\alpha d(s,q)}X_q$.
Its cross-covariance with $X_q$ vanishes. For $i\ne j$,
\[
\operatorname{Cov}(U_i(s),U_j(t))
=\bigl(e^{-\alpha d(s,t)}
-e^{-\alpha(d(s,q)+d(t,q))}\bigr)A=0,
\]
since the path from $s$ to $t$ passes through $q$. Joint Gaussianity
therefore gives mutual independence of $X_q$ and all the $U_i$.
Indeed, this holds first for finite collections of evaluations and
scalar coordinates, and then for their Borel $\sigma$-fields by
using a countable dense set of points and a countable Hilbert basis.
Conditional separation at $q$ follows.

At vertices, the rooted recursion is precisely
\eqref{eq:metric-tree-reference-factorization}, which identifies the
joint tree-Markov reference. Its edge cross-covariance is $r_eA$,
so uniqueness in~\eqref{eq:factorization} gives $R_e=r_eI$ and
\eqref{eq:metric-tree-reference-gap}. Since $r_e>0$ and $H$ is
infinite dimensional, $R_e$ is noncompact.

For the bridge assertion, orient $e$ from $u$ to $v$ and set
$B_e(t)=X_e(t)-w_e^-(t)X_u-w_e^+(t)X_v$.
This continuous Gaussian process vanishes at both endpoints. Its
covariances with $X_u,X_v$ vanish because the weights
in~\eqref{eq:metric-tree-bridge-weights} satisfy
\[
w_e^-(t)+r_ew_e^+(t)=e^{-\alpha t},\qquad
r_ew_e^-(t)+w_e^+(t)=e^{-\alpha(\ell_e-t)}.
\]
If $z$ lies outside the interior $e^\circ$ of $e$ and the path from $e(t)$
to $z$ exits at $u$, then
\[
\mathcal K(e(t),z)=e^{-\alpha t}\mathcal K(u,z),\qquad
\mathcal K(v,z)=r_e\mathcal K(u,z),
\]
so $\operatorname{Cov}(B_e(t),X_z)=0$. If the path exits at $v$,
the second weight identity gives the same conclusion. As above,
countably many evaluations suffice to deduce that $B_e$ is
independent of the entire exterior field. In particular, it is
independent of the vertex vector and all the other bridges taken
together. Thus the residual bridges are mutually independent and
jointly independent of the vertex values.

It remains to compute the covariance of $B_e$. Since $B_e(s)$
is uncorrelated with both endpoints, its covariance with $B_e(t)$
is the same as with $X_e(t)$, namely $b_e(s,t)A$ with
\[
b_e(s,t)=e^{-\alpha|s-t|}
-w_e^-(s)e^{-\alpha t}
-w_e^+(s)e^{-\alpha(\ell_e-t)}.
\]
For $s\le t$ it equals
\[
\frac{e^{-\alpha(t-s)}(1-e^{-2\alpha s})
(1-e^{-2\alpha(\ell_e-t)})}{1-e^{-2\alpha\ell_e}}
=\frac{2\sinh(\alpha s)\sinh(\alpha(\ell_e-t))}
{\sinh(\alpha\ell_e)}.
\]
Symmetry now gives~\eqref{eq:metric-tree-bridge-covariance}.
The identity
\[
w_e^-(t)+w_e^+(t)
=\frac{\cosh(\alpha(t-\ell_e/2))}{\cosh(\alpha\ell_e/2)}\le1
\]
gives $\|M\|\le1$, and the endpoint values of the weights give
$L_{\mathcal T}M=I$. Joining the independent residuals at their
zero endpoints gives a field $B$ independent of $L_{\mathcal T}X$,
with $L_{\mathcal T}B=0$. Thus $X=M(L_{\mathcal T}X)+B$ yields
the disintegration $\mathsf R_{\mathcal T}^y=\operatorname{Law}(My+B)$
for $Q$-almost every $y$. This formula defines a kernel supported
on $L_{\mathcal T}^{-1}\{y\}$ for every $y\in H^{\mathcal V}$.

Translation of the fixed residual law by the continuous map $M$
gives weak continuity of the kernel, and likewise for each edge
kernel. Continuity in total variation fails, since distinct endpoint
values give disjoint fibres. Finally, independence of $B_e$ from the
exterior field gives conditional independence of the edge interior
and its exterior given the two endpoints.
\end{proof}

\end{document}